\pdfoutput=1
\documentclass[11pt,reqno]{amsart}

\usepackage[T1]{fontenc}
\usepackage[utf8]{inputenc}
\usepackage[letterpaper,margin=1.2in]{geometry}
\usepackage{amsmath,amssymb,amsthm,mathtools}
\usepackage{booktabs}
\usepackage{array}
\usepackage{longtable}
\usepackage{float}
\usepackage{enumitem}
\setlist{beginpenalty=10000}
\usepackage{microtype}
\usepackage{tikz}
\usepackage[hyphens]{url}
\usepackage{hyperref}

\usetikzlibrary{arrows.meta}

\hypersetup{
  colorlinks=true,
  linkcolor=blue,
  citecolor=blue,
  urlcolor=blue,
  pdftitle={Every planar grid graph admits a prime labeling},
  pdfauthor={Karim Serraj}
}

\newtheorem{theorem}{Theorem}[section]
\newtheorem{lemma}[theorem]{Lemma}
\newtheorem{proposition}[theorem]{Proposition}
\newtheorem{corollary}[theorem]{Corollary}
\newtheorem{conjecture}[theorem]{Conjecture}

\theoremstyle{definition}
\newtheorem{definition}[theorem]{Definition}
\newtheorem{question}[theorem]{Question}

\theoremstyle{remark}
\newtheorem{remark}[theorem]{Remark}

\numberwithin{equation}{section}
\numberwithin{table}{section}
\numberwithin{figure}{section}

\newcommand{\N}{\mathbb{N}}
\newcommand{\Z}{\mathbb{Z}}

\newcommand{\E}{\mathbb{E}}
\newcommand{\Prob}{\mathbb{P}}
\newcommand{\col}{\operatorname{col}}
\newcommand{\Int}{\operatorname{Int}}
\newcommand{\mask}{\operatorname{mask}}
\newcommand{\Var}{\operatorname{Var}}
\newcommand{\concat}{\mathbin{+\!\!+}}
\newcommand{\grid}[2]{P_{#1}\nonscript\mskip4mu\square\nonscript\mskip4mu P_{#2}}
\newcommand{\cB}{\mathcal{B}}
\newcommand{\cC}{\mathcal{C}}
\newcommand{\cO}{\mathcal{O}}
\newcommand{\cE}{\mathcal{E}}
\newcommand{\cM}{\mathcal{M}}
\newcommand{\cP}{\mathcal{P}}
\newcommand{\cQ}{\mathcal{Q}}
\newcommand{\cW}{\mathcal{W}}
\newcommand{\cD}{\mathcal{D}}
\newcommand{\cL}{\mathcal{L}}
\newcommand{\cF}{\mathcal{F}}
\newcommand{\WQ}{w_{\cQ}}

\newcommand{\tcl}[1]{\lceil #1 \rceil}
\newcommand{\tfl}[1]{\lfloor #1 \rfloor}
\DeclareRobustCommand{\lean}[1]{{\ttfamily\renewcommand{\_}{\textunderscore\penalty300\relax}#1}}
\newcommand{\file}[1]{{\def\UrlBreaks{\do\/}\def\UrlBigBreaks{}\path{#1}}}
\newcommand{\code}[1]{\mbox{\path{#1}}}
\newcommand{\Nlo}{N_{\mathrm{lo}}}
\newcommand{\Nhi}{N_{\mathrm{hi}}}
\newcommand{\slo}{s_{\mathrm{lo}}}

\newcommand{\ttsym}[1]{\makebox[0.525em][c]{\ensuremath{#1}}}
\DeclareUnicodeCharacter{2115}{\ttsym{\mathbb{N}}}
\DeclareUnicodeCharacter{00D7}{\ttsym{\times}}
\DeclareUnicodeCharacter{2227}{\ttsym{\wedge}}
\DeclareUnicodeCharacter{2228}{\ttsym{\vee}}
\DeclareUnicodeCharacter{2243}{\ttsym{\simeq}}
\DeclareUnicodeCharacter{2200}{\ttsym{\forall}}
\DeclareUnicodeCharacter{2203}{\ttsym{\exists}}
\DeclareUnicodeCharacter{2192}{\makebox[0.525em][l]{\ensuremath{\rightarrow}}}

\newcommand{\LeanVersion}{4.33.1}
\newcommand{\MathlibRev}{0df444a360eaa60ab8c11dca51a86af692955474}
\newcommand{\MathlibRevShort}{0df444a}

\newcommand{\StatementBytes}{1{,}388}

\newcommand{\StatementSHAa}{5bec17a0cf1547e3cb128e7e7fbd9d7f}
\newcommand{\StatementSHAb}{d0232a2d220414fd1c32a51229652e03}

\newcommand{\ProofBytes}{672{,}100}
\newcommand{\ProofLines}{6{,}268}

\newcommand{\ProofSHAa}{79d43f25b719d81630d0de948ff2f70a}
\newcommand{\ProofSHAb}{b5f3fa2c023c81d1cc69e9f8eb4aeb94}
\newcommand{\DecideKernelCount}{74}
\newcommand{\CheckMachine}{Apple~M3}
\newcommand{\CheckMemoryGB}{16}
\newcommand{\CheckSeconds}{311}
\newcommand{\CheckProofSeconds}{238}
\newcommand{\CheckMemGB}{5.2}
\newcommand{\PythonCheckTime}{less than one minute}

\makeatletter
\renewcommand{\pod}[1]{\if@display\mkern18mu\else\mkern8mu\fi(#1)}

\let\GPL@makecaption\@makecaption
\long\def\@makecaption#1#2{%
  \def\reserved@a{table}%
  \ifx\@captype\reserved@a \@tempcnta=64 \else \@tempcnta=32 \fi
  \GPL@makecaption{#1}{#2}}
\def\LT@makecaption#1#2#3{%
  \LT@mcol\LT@cols c{\hbox to\z@{\hss\parbox[t]\LTcapwidth{%
    \normalsize
    \sbox\@tempboxa{#1{{\scshape #2.}\enspace}#3}%
    \ifdim\wd\@tempboxa>\hsize
      #1{{\scshape #2.}\enspace}#3%
    \else
      \hbox to\hsize{\hfil\box\@tempboxa\hfil}%
    \fi
    \endgraf\vskip\baselineskip}%
  \hss}}}
\makeatother

\title[Every planar grid graph admits a prime labeling]{Every planar grid graph admits a prime labeling}

\author{Karim Serraj}


\begin{document}

\begin{abstract}
A prime labeling of a graph with $N$ vertices is a bijection from its vertex set onto $\{1,\dots,N\}$ under which adjacent vertices receive coprime labels. In 2006 Sundaram, Ponraj and Somasundaram conjectured that every grid graph $\grid{m}{n}$ has a prime labeling. We prove this conjecture for all $m$ and $n$. Ladders ($m=2$) are labeled by an explicit construction. For $3\le m\le n$ we distinguish three ranges of $N=mn$. For $N<25{,}000$ we give explicit labelings, almost all of them arranged so that horizontally adjacent labels sum to a prime. In the other two ranges we place the even labels on one color class of the grid and obtain the odd labels from Hall's theorem. For $25{,}000\le N\le 2^{84}$ the even labels are placed deterministically and Hall's condition is reduced to finitely many numerical inequalities, which are verified by exact integer arithmetic. For $N\ge 10^{25}$ the even labels are placed at random inside residue classes modulo $210$, and Hall's condition is established by a truncated sieve, a moment bound and a second-moment estimate. The complete proof has been formalized in Lean~4 with Mathlib; the formal statement, the formal proof and independent checkers for all finite computations accompany the paper.
\end{abstract}

\maketitle

\setcounter{tocdepth}{1}
\tableofcontents

\section{Introduction}\label{sec:intro}

A \emph{prime labeling} of a graph $G$ with $N$ vertices is a bijection $f\colon V(G)\to\{1,\dots,N\}$ such that $\gcd(f(u),f(v))=1$ for every edge $uv$ of $G$. A graph that has a prime labeling is called \emph{prime}. The notion is due to Entringer, who conjectured around 1980 that all trees are prime; it first appeared in print in a paper of Tout, Dabboucy and Howalla~\cite{ToutDabboucyHowalla1982}. Prime labelings have since been studied for many families of graphs, and we refer to Gallian's survey~\cite[Section~7.2]{GallianDS6} for an account of the literature. Entringer's conjecture was proved for all sufficiently large trees by Haxell, Pikhurko and Taraz~\cite{HaxellPikhurkoTaraz2011} (see also~\cite{Pikhurko2007}), and a proof for all trees has recently been announced by Ho~\cite{Ho2026}.

This paper is about grids. For positive integers $m$ and $n$, the \emph{grid} $\grid mn$ is the Cartesian product of the paths with $m$ and with $n$ vertices: its vertices are the pairs $(i,j)$ with $0\le i<m$ and $0\le j<n$, and $(i,j)$ is adjacent to $(i',j')$ if $|i-i'|+|j-j'|=1$. In the literature on prime labelings this graph is usually denoted by $P_m\times P_n$ and called a planar grid. Vilfred, Somasundaram and Nicholas~\cite{VilfredSomasundaramNicholas2002} proved that $\grid mn$ is prime if $n$ is a prime and $m\le3$, and Sundaram, Ponraj and Somasundaram~\cite{SundaramPonrajSomasundaram2006} extended this to all $m\le n$. The latter authors conjectured that no restriction on $m$ and $n$ is necessary.

\begin{conjecture}[Sundaram, Ponraj and Somasundaram~\cite{SundaramPonrajSomasundaram2006}]\label{conj:sps}
For all positive integers $m$ and $n$, the grid $\grid mn$ is prime.
\end{conjecture}

Several further cases have been settled since. Kanetkar~\cite{Kanetkar2009} treated certain grids $\grid{n+1}{n+1}$ and $\grid n{n+2}$ with $n$ prime. Curran~\cite{Curran2022} proved that $\grid pn$ is prime for every prime $p\ge5$ and all $n$ with $p<n\le p^2$. For $m=3$, Curran and Ollis~\cite{CurranOllis2025} showed that $\grid3n$ is prime for all $n\le10^7$, and for all $n$ if Goldbach's conjecture and a strengthened form of Lemoine's conjecture are true. Even the \emph{ladders} $\grid2n$ are not easy. Berliner et al.~\cite{BerlinerEtAl2016} found prime labelings of $\grid2n$ under the assumption that one of several numbers attached to $n$, such as $n+1$ or $2n+1$, is prime. A proof for all $n$ was published by Dean~\cite{Dean2017}, but Curran and Ollis~\cite{CurranOllis2023} discovered that the construction fails for certain $n$, for example for $n=87$; another proof is contained in an unpublished preprint of Ghorbani and Kamali~\cite{GhorbaniKamali2016}. All these results rest on explicit constructions, which need primes in prescribed positions; this is why they are restricted to special values of $m$ and $n$ or depend on unproved hypotheses.

For large grids, on the other hand, the conjecture follows from a result of a different kind. Haxell, Pikhurko and Taraz proved, more generally than the statement about trees quoted above, that for every $h$ all sufficiently large bipartite graphs without a $K_h$-minor are prime~\cite[Corollary~3]{HaxellPikhurkoTaraz2011}. Grids are bipartite and planar, so there is a number $N_0$ such that $\grid mn$ is prime whenever $mn\ge N_0$. No value of $N_0$ is given in~\cite{HaxellPikhurkoTaraz2011}, and Conjecture~\ref{conj:sps} has remained open, even for $m=3$. In this paper we prove it.

\begin{theorem}\label{thm:main}
For all positive integers $m$ and $n$, the grid $\grid mn$ has a prime labeling.
\end{theorem}

In particular, $\grid3n$ is prime for every $n$ without any hypothesis, and the theorem includes a complete proof that all ladders are prime. Our treatment of large grids is self-contained and does not use the results of~\cite{HaxellPikhurkoTaraz2011}: it is a probabilistic argument with explicit constants, and it applies to all grids with at least $10^{25}$ vertices. The main difficulty lies below this bound. Explicit constructions settle the grids with fewer than $25{,}000$ vertices, and between these and the grids reached by the probabilistic argument lie more than twenty orders of magnitude, far too many cases for any enumeration. We treat this range, up to $2^{84}$ vertices, by a deterministic method that reduces Hall's condition to finitely many explicit inequalities, which are verified by computer.

\subsection{Outline of the proof}\label{sec:outline}

Since $\grid mn\cong\grid nm$, we may assume that $m\le n$. For $m=1$ the grid is a path, and labeling its vertices $1,2,\dots,n$ in order gives a prime labeling, because consecutive integers are coprime. For $2\le m\le n$ we distinguish the four cases of Table~\ref{tab:regimes}, where $N=mn$ denotes the number of vertices. The cases cover all pairs $(m,n)$ because $10^{25}<2^{84}$.

\begin{table}[ht]
\centering
\caption{The four parts of the proof of Theorem~\ref{thm:main} for $2\le m\le n$ and $N=mn$.}
\label{tab:regimes}
\renewcommand{\arraystretch}{1.15}
\small
\begin{tabular}{@{}lll@{}}
\toprule
Range & Method & Result\\
\midrule
$m=2$ & explicit labeling, periodic modulo $210$ & Theorem~\ref{thm:ladders}\\
$m\ge3$,\ \ $N<25{,}000$ & explicit labelings from Hamiltonian paths & Theorem~\ref{thm:small}\\
$m\ge3$,\ \ $25{,}000\le N\le2^{84}$ & Hall's theorem, deterministic placement modulo $30$ & Theorem~\ref{thm:intermediate}\\
$m\ge3$,\ \ $N\ge10^{25}$ & Hall's theorem, random placement modulo $210$ & Theorem~\ref{thm:asymptotic}\\
\bottomrule
\end{tabular}
\end{table}

\smallskip\noindent\emph{Hall's theorem.} The cases with $m\ge3$ and $N\ge25{,}000$ are the core of the paper, and here the labeling is not constructed explicitly. Color the grid as a checkerboard, with color classes $U$ and $V$ of cardinalities $\tcl{N/2}$ and $\tfl{N/2}$. We first place the even labels on $V$ by a bijection $\sigma$, and then look for a bijection from $U$ onto the odd labels under which every odd label is coprime to the at most four even labels around it. By Hall's theorem such a bijection exists if and only if
\begin{equation}\label{eq:intro-hall}
|N_\sigma(T)|\ \ge\ |T|\qquad\text{for every set $T$ of odd labels,}
\end{equation}
where $N_\sigma(T)$ denotes the set of all vertices of $U$ that can receive at least one label from $T$ (Lemma~\ref{lem:hall}). Hall's theorem has been used in this way to obtain coprime bijections since the work of Pomerance and Selfridge~\cite{PomeranceSelfridge1980} on Newman's coprime mapping conjecture; see also~\cite{BohmanPeng2022,RobertsonSmall2009}.

\smallskip\noindent\emph{The flow reduction.} Condition~\eqref{eq:intro-hall} concerns all sets of odd labels at once. Our main tool, Theorem~\ref{thm:flow-hall}, reduces it to statements about single residue classes. Let $\cP_0$ be $\{3,5\}$ or $\{3,5,7\}$, and call the set of primes of $\cP_0$ that divide an integer its \emph{mask}. We cut $V$ into strips, one for each mask $D$ (Figure~\ref{fig:strips}), and put the even labels of mask $D$ on the strip of $D$; let $U_D$ be the set of vertices of $U$ in the interior of this strip. A vertex of $U_D$ can only receive odd labels whose mask $A$ is disjoint from $D$. Theorem~\ref{thm:flow-hall} asserts that~\eqref{eq:intro-hall} holds if, for every pair of disjoint masks $A$, $D$ and for every set $T$ of odd labels of mask $A$,
\begin{equation}\label{eq:intro-strip}
|N_\sigma(T)\cap U_D|\ \ge\ \bigl(\alpha-\varepsilon(A,D)\bigr)\,|U_D| ,
\end{equation}
where $\alpha$ is the density of $T$ among the odd labels of mask $A$, and if the losses $\varepsilon(A,D)$ are small compared with a \emph{reserve} that is set aside beforehand. The reserve consists of $W$ odd labels, which are large primes or $1$, and of $W$ even labels of the form $2p$ with a prime $p>\sqrt N$. A set $T$ that contains a reserved odd label satisfies~\eqref{eq:intro-hall} for trivial reasons, and the vertices whose neighbors all carry reserved even labels accept almost every odd label, which compensates for the losses. In the proof, the odd labels of mask $A$ are distributed over the strips in proportion to an explicit product measure $\mu(A,D)$, which plays the role of a fractional perfect matching between the classes of odd labels and the strips.

It remains to place the even labels within the strips so that~\eqref{eq:intro-strip} holds, and this is done in two different ways.

\smallskip\noindent\emph{Large grids.} For $N\ge10^{25}$ we take $\cP_0=\{3,5,7\}$ and strips that follow the anti-diagonals of the grid, and we place the even labels of each mask on their strip by a bijection chosen uniformly at random. Whether a vertex accepts a given odd label $y$ then depends only on the primes $q\ge11$ dividing $y$, and each of its neighbors carries a label coprime to $y$ with probability about $\Phi(y)=\prod_{q\mid y,\,q\ge11}(1-1/q)$. A truncated inclusion--exclusion sieve makes this precise with explicit constants (Lemma~\ref{lem:t2-sieve}), and labels with small $\Phi(y)$ are rare, because the sixteenth moment of $1/\Phi$ over a residue class is bounded (Lemma~\ref{lem:t2-moment}). A second-moment estimate and a union bound over a geometric sequence of densities then show that some placement satisfies~\eqref{eq:intro-strip} with $\varepsilon(A,D)=W/N$ for all sets $T$ of density less than $\frac12$ simultaneously (Lemma~\ref{lem:t2-exists}). Sets of density at least $\frac12$ are handled by a deterministic argument that applies to every placement (Lemma~\ref{lem:t2-dense}). All estimates are explicit. With the constants used here the argument does not reach much below $10^{25}$: the numerical requirements of the sieve already fail for $N=10^{23}$ (Remark~\ref{rem:t2-threshold}).

\smallskip\noindent\emph{Intermediate grids.} For $25{,}000\le N\le2^{84}$ we use a deterministic method, with $\cP_0=\{3,5\}$ and strips that consist of consecutive columns. The placement of the even labels within the strips obeys a few simple rules (in each strip the multiples of $7$ come first, and labels with few small prime factors are put next to the boundary between two strips), but is otherwise arbitrary, and the bounds that we prove hold for every such placement. They are expressed through the weight $\WQ(x)=\sum1/q$, the sum being over the primes $q$ with $11\le q\le997$ that divide $x$: the number of labels in a class that have a common factor with $x$ is essentially at most $\WQ(x)$ times the size of the class, and the power sums $\sum_x\WQ(x)^k$ over a residue class are bounded by explicit rational numbers (Lemma~\ref{lem:t3-moments}). From this we obtain lower bounds of the form $|N_\sigma(T)\cap U_D|\ge H(a)\,|U_D|$, valid for all sets $T$ of density at least $a$ (Proposition~\ref{prop:t3-hits}), and a chain of such bounds with levels $a$ increasing from $\varepsilon(A,D)$ to $1$ implies~\eqref{eq:intro-strip} (Proposition~\ref{prop:t3-chain}). We divide the range into fifteen intervals and exhibit a chain for each interval and each of the nine pairs $(A,D)$. These \emph{certificates}, which comprise $1{,}831$ steps, were found by a computer search; to check them one evaluates explicit expressions in integer arithmetic. The only facts about the distribution of primes that are needed are two elementary bounds of Chebyshev for $\pi(x)$, which we prove in Lemma~\ref{lem:chebyshev}. They guarantee that the reserve exists, and their weakness is the reason why this method stops at $2^{84}$; below $25{,}000$ the boundary effects are too large for the available reserve (Remark~\ref{rem:t3-range}).

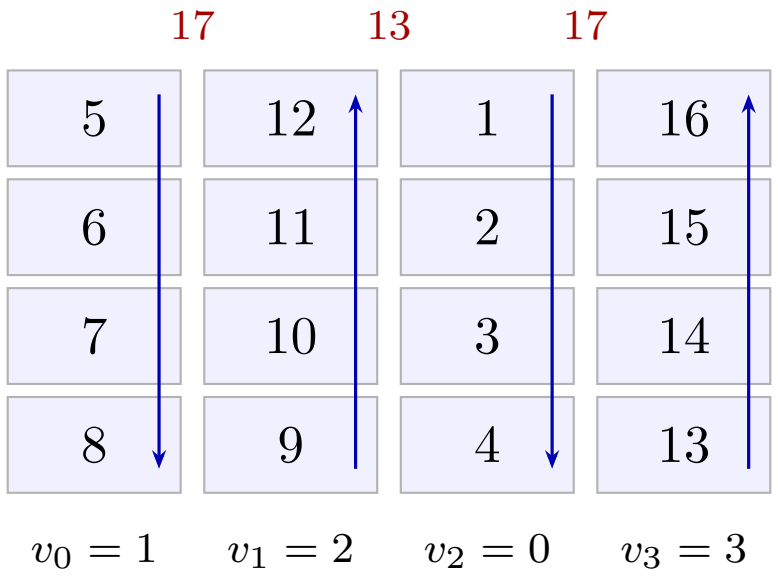
\begin{figure}[ht]
\centering
\begin{tikzpicture}[x=1.3cm, y=0.72cm, every node/.style={font=\small}]
  \foreach \x in {0,1,2,3} {
    \foreach \y in {0,1,2,3} {
      \fill[blue!6!white, draw=gray!60] (\x-0.44,\y-0.44) rectangle (\x+0.44,\y+0.44);
    }
  }
  \node at (0,3) {$5$}; \node at (0,2) {$6$}; \node at (0,1) {$7$}; \node at (0,0) {$8$};
  \node at (1,3) {$12$}; \node at (1,2) {$11$}; \node at (1,1) {$10$}; \node at (1,0) {$9$};
  \node at (2,3) {$1$}; \node at (2,2) {$2$}; \node at (2,1) {$3$}; \node at (2,0) {$4$};
  \node at (3,3) {$16$}; \node at (3,2) {$15$}; \node at (3,1) {$14$}; \node at (3,0) {$13$};
  \draw[-{Stealth[length=3.5pt]}, blue!70!black, semithick] (0.33,3.22) -- (0.33,-0.22);
  \draw[-{Stealth[length=3.5pt]}, blue!70!black, semithick] (1.33,-0.22) -- (1.33,3.22);
  \draw[-{Stealth[length=3.5pt]}, blue!70!black, semithick] (2.33,3.22) -- (2.33,-0.22);
  \draw[-{Stealth[length=3.5pt]}, blue!70!black, semithick] (3.33,-0.22) -- (3.33,3.22);
  \node[below=4pt, font=\scriptsize] at (0,-0.44) {$v_0=1$};
  \node[below=4pt, font=\scriptsize] at (1,-0.44) {$v_1=2$};
  \node[below=4pt, font=\scriptsize] at (2,-0.44) {$v_2=0$};
  \node[below=4pt, font=\scriptsize] at (3,-0.44) {$v_3=3$};
  \node[above=2pt, red!65!black, font=\scriptsize] at (0.5,3.44) {$17$};
  \node[above=2pt, red!65!black, font=\scriptsize] at (1.5,3.44) {$13$};
  \node[above=2pt, red!65!black, font=\scriptsize] at (2.5,3.44) {$17$};
\end{tikzpicture}
\caption{The labeling of $\grid44$ given by Theorem~\ref{thm:snake} for the Hamiltonian path $(1,2,0,3)$ of $\Gamma_4$. The labels of column $j$ are $4v_j+1,\dots,4v_j+4$, running downward in even columns and upward in odd columns; the two labels on every horizontal edge between columns $j$ and $j+1$ add up to the prime shown above.}
\label{fig:snake-4x4}
\end{figure}

\smallskip\noindent\emph{Small grids.} For $N<25{,}000$ we return to explicit labelings. Give each column a block of $m$ consecutive integers, running downward in the even columns and upward in the odd columns (Figure~\ref{fig:snake-4x4}). Vertically adjacent labels are then consecutive, and the two labels on a horizontal edge between two given columns always have the same sum; if all these sums are prime, the labeling is prime (Theorem~\ref{thm:snake}). The admissible orders of the blocks are the Hamiltonian paths of a graph $\Gamma_m$ that is defined in terms of the primes of the form $km+1$. For $91{,}049$ of the $91{,}088$ pairs $(m,n)$ in question, a Hamiltonian path is provided by one of six rules, which are based on three arithmetic constructions (Proposition~\ref{prop:rules}). For $37$ pairs we list a path found by computer, and for the grids $\grid45$ and $\grid{11}{11}$, which have no labeling of this form, we give a prime labeling directly.

\smallskip\noindent\emph{Ladders.} For $m=2$ we describe a prime labeling of $\grid2n$ explicitly for every $n$ (Section~\ref{sec:ladders}). Most columns receive two consecutive integers $2k-1$ and $2k$, and the order of the columns is periodic modulo $210$ in the labels, except near the multiples of $105$, where the pairs have to be rearranged. The rearrangement involves the prime $11$: if the multiple of $105$ is divisible by $11$, the two labels next to it are moved to another place, where they form a pair of a so-called chain. The proof that the construction works is a finite case analysis, which is carried out in Section~\ref{sec:ladders} and Appendix~\ref{app:ladders}.

\subsection{Formal verification}\label{sec:intro-formal}

The proof of Theorem~\ref{thm:main} is long, and it relies on finite verifications that cannot be carried out by hand: the $91{,}088$ small grids and the $1{,}831$ steps of the certificates. We have therefore formalized the complete proof in the proof assistant Lean~4~\cite{deMouraUllrich2021}, using the library Mathlib~\cite{Mathlib2020}. The formal statement, which is reproduced in Section~\ref{sec:lean}, is a direct transcription of Theorem~\ref{thm:main}. Its proof is accepted by the Lean kernel and uses no axioms beyond the three standard axioms of Lean's classical logic. In particular, all finite verifications are performed by the kernel itself, and no external computation has to be trusted. Section~\ref{sec:lean} describes the formalization and explains how the check can be repeated.

The paper and the formal proof follow the same route, but the paper does not depend on the formalization. Every statement is proved here in the usual sense, and the finite verifications are specified completely: the data are printed in the appendices or contained in the ancillary files (available at \url{https://github.com/passhatk/grid-prime-labeling} and archived permanently at \url{https://doi.org/10.5281/zenodo.24826967}), and short Python programs, which implement the definitions of the paper and are independent of the formal proof, repeat the verifications in \PythonCheckTime{} on a laptop.

\subsection{AI statement}\label{sec:ai}

The proof in this paper was found and formalized between 30~November and 1~December 2026 by Gemini~4 Neon and Gemini~4 Hydrogen (Google), run in Antigravity. The author initiated the pursuit of Conjecture~\ref{conj:sps} in full, designed the agent workflow and directed the iterations through to a complete kernel-checked proof; the mathematical arguments, parameter searches and Lean~4 code are the work of the models, as is a first version of the manuscript.

For an independent audit, the author enlisted a second model family: on 1 and 2~December 2026, Claude Fable~5.2 (Anthropic), run in Claude Code, refereed the first version against the formal proof, rewrote the paper from the formal proof and wrote the independent programs of Section~\ref{sec:lean-python}. The author orchestrated several rounds of cross-review between the two model families, made the editorial decisions and determined what the paper claims.

No step of the proof rests on the authority of these systems: the complete argument is checked by the kernel of Lean~4, and the finite computations are checked a second time by independent programs. The author takes full responsibility for the content of the paper.

\subsection{Notation and organization}\label{sec:notation}

We write $\N=\{0,1,2,\dots\}$ and $[1,N]=\{1,\dots,N\}$, and we let $\cO_N$ and $\cE_N$ denote the sets of odd and of even elements of $[1,N]$; thus $|\cO_N|=\tcl{N/2}$ and $|\cE_N|=\tfl{N/2}$. Two integers \emph{have a common factor} if their greatest common divisor is larger than~$1$. We write $\pi(x)$ for the number of primes not exceeding $x$, $\log$ for the natural logarithm and $\log_2$ for the logarithm to base~$2$. For a statement $S$, the number $\mathbf 1_S$ is $1$ if $S$ holds and $0$ otherwise. Lists are written in square brackets, and $L\concat L'$ is the concatenation of the lists $L$ and $L'$.

Section~\ref{sec:framework} contains the reduction to Hall's condition, two lemmas on strips, and the flow reduction. Sections~\ref{sec:ladders}, \ref{sec:small}, \ref{sec:intermediate} and~\ref{sec:asymptotic} deal with the four cases of Table~\ref{tab:regimes}. The first two of them are independent of the rest of the paper; Sections~\ref{sec:intermediate} and~\ref{sec:asymptotic} depend on Section~\ref{sec:framework}, and Section~\ref{sec:asymptotic} uses in addition the bounds for $\pi(x)$ of Lemma~\ref{lem:chebyshev}. The proof of Theorem~\ref{thm:main} is completed at the end of Section~\ref{sec:asymptotic}. Section~\ref{sec:lean} describes the formalization, and Section~\ref{sec:concluding} contains some remarks and open problems. The three appendices contain the tables and data for Sections~\ref{sec:ladders}, \ref{sec:small} and~\ref{sec:intermediate}.

\section{The checkerboard, Hall's theorem and the flow reduction}\label{sec:framework}

This section sets up the machinery shared by Sections~\ref{sec:intermediate} and~\ref{sec:asymptotic}. Throughout it, $m,n\ge 1$ are integers with $N=mn\ge 2$, and $G=\grid{m}{n}$ has vertex set $V_{m,n}=\{0,\dots,m-1\}\times\{0,\dots,n-1\}$, with $(i,j)$ adjacent to $(i',j')$ when $|i-i'|+|j-j'|=1$. We call $i$ the \emph{row} and $j$ the \emph{column} of the vertex $(i,j)$.

\subsection{Reduction to Hall's condition}\label{sec:hall}

Color the grid as a checkerboard:
\[
U=\{(i,j)\in V_{m,n}: i+j \text{ even}\},\qquad V=\{(i,j)\in V_{m,n}: i+j \text{ odd}\}.
\]
Every edge of $G$ joins $U$ to $V$. Counting column by column gives $|U|=\tcl{N/2}=|\cO_N|$ and $|V|=\tfl{N/2}=|\cE_N|$. For $u\in U$ let $N_G(u)\subseteq V$ be its set of neighbors; then $1\le |N_G(u)|\le 4$, and likewise every $v\in V$ has at most four neighbors in $U$. Consequently, for every $u_1\in U$,
\begin{equation}\label{eq:two-hop}
\bigl|\{u_2\in U: N_G(u_1)\cap N_G(u_2)\neq\emptyset\}\bigr|\le 16 .
\end{equation}
(This bound will be used only in the proof of Lemma~\ref{lem:t2-random}.)

Suppose the even labels have already been placed on $V$ by a bijection $\sigma\colon V\to\cE_N$. An odd label $y$ may be put on $u\in U$ exactly when it is coprime to the labels of all neighbors of $u$. For $T\subseteq\cO_N$ let
\[
N_\sigma(T)=\bigl\{u\in U:\ \text{there is } y\in T \text{ with } \gcd(y,\sigma(v))=1 \text{ for all } v\in N_G(u)\bigr\}
\]
be the set of vertices that can receive at least one label from $T$.

\begin{lemma}[Hall reduction]\label{lem:hall}
Let $\sigma\colon V\to\cE_N$ be a bijection such that $|N_\sigma(T)|\ge|T|$ for every $T\subseteq\cO_N$. Then $\grid{m}{n}$ has a prime labeling.
\end{lemma}

\begin{proof}
Consider the bipartite graph on $\cO_N\sqcup U$ in which $y\in\cO_N$ is joined to $u\in U$ when $\gcd(y,\sigma(v))=1$ for all $v\in N_G(u)$. The neighborhood of $T\subseteq\cO_N$ in this graph is $N_\sigma(T)$, so by Hall's theorem~\cite{Hall1935} there is a matching that saturates $\cO_N$. Since $|\cO_N|=|U|$, the matching is a bijection $\tau\colon U\to\cO_N$. Define $f=\sigma$ on $V$ and $f=\tau$ on $U$. Then $f$ is a bijection onto $\cE_N\sqcup\cO_N=[1,N]$, and for every edge $uv$ with $u\in U$, $v\in V$ we have $\gcd(f(u),f(v))=\gcd(\tau(u),\sigma(v))=1$.
\end{proof}

\subsection{Two orderings of the grid}\label{sec:slices}

The bijection $\sigma$ will always be built in the same way: $V$ is cut into intervals of a linear order, which we call \emph{strips}, and each strip is mapped onto a prescribed set of even labels. We use two linear orders.

\smallskip\noindent\emph{Column-major order} (Section~\ref{sec:intermediate}). Put $\col(i,j)=i+mj\in\{0,\dots,N-1\}$; this is a bijection $V_{m,n}\to\{0,\dots,N-1\}$. For integers $0\le a\le b\le N$ write
\[
U_{[a,b)}=\{u\in U: a\le\col(u)<b\},\qquad V_{[a,b)}=\{v\in V: a\le\col(v)<b\}.
\]

\smallskip\noindent\emph{Diagonal order} (Section~\ref{sec:asymptotic}). Order $V$ by the key $(i+j)m+i$, that is, by the anti-diagonal $i+j$ first and by the row $i$ second, and let $\iota\colon\{0,\dots,|V|-1\}\to V$ be the increasing enumeration. For integers $0\le\ell\le r\le|V|$ put $V_{\diagup}[\ell,r)=\{\iota(k):\ell\le k<r\}$. For $B\subseteq V$ define its \emph{interior} $\Int(B)=\{u\in U: N_G(u)\subseteq B\}$. Since every $u\in U$ has a neighbor, $\Int(B)\cap\Int(B')=\emptyset$ whenever $B\cap B'=\emptyset$.

\begin{lemma}[Column-major intervals]\label{lem:col-slices}
Let $a$ and $b$ be integers with $0\le a\le b\le N$.
\begin{enumerate}[label=\textup{(\alph*)}, leftmargin=2em]
\item Adjacent vertices $w,w'$ of $G$ satisfy $|\col(w)-\col(w')|\le m$.
\item $|U_{[a,b)}|+|V_{[a,b)}|=b-a$ and $\bigl||U_{[a,b)}|-|V_{[a,b)}|\bigr|\le 2$. In particular, each of $|U_{[a,b)}|$ and $|V_{[a,b)}|$ is at most $\tfl{(b-a)/2}+1$.
\item For every integer $c$ with $0\le c\le N$ and every $u\in U$, at most two neighbors of $u$ lie on the other side of $c$, that is, satisfy $\col(v)\ge c$ if $\col(u)<c$, or $\col(v)<c$ if $\col(u)\ge c$.
\item If $a+m\le b$, then $|V_{[a,b)}|\le|U_{[a,b-m)}|+\tfl{m/2}+3$.
\end{enumerate}
\end{lemma}

\begin{proof}
(a) Changing $i$ by one changes $\col$ by one, and changing $j$ by one changes it by $m$.

(b) The first identity is clear. For the second, put $\delta(k)=|U_{[0,k)}|-|V_{[0,k)}|$ for $0\le k\le N$; as $|U_{[a,b)}|-|V_{[a,b)}|=\delta(b)-\delta(a)$, it suffices to show that $\delta(k)\in\{-1,0,1\}$. Write $k=hm+t$ with integers $h\ge0$ and $0\le t<m$. The vertices with $\col<k$ are those of the complete columns $0,\dots,h-1$ and the first $t$ vertices of column $h$. Along a column the two colors alternate, and column $j$ begins with a vertex of $U$ if $j$ is even and with a vertex of $V$ if $j$ is odd. Hence a complete column $j$ contributes $0$ to $\delta(k)$ if $m$ is even and $(-1)^j$ if $m$ is odd, so that the complete columns contribute $0$ or $1$ in total, and $1$ only if $h$ is odd; and the first $t$ vertices of column $h$ contribute $0$ or $(-1)^h$. In all cases $\delta(k)\in\{-1,0,1\}$. The last assertion of~(b) follows from the two relations, because the cardinalities are integers.

(c) Among the four possible neighbors $(i\pm1,j)$, $(i,j\pm1)$ of $u=(i,j)$, only $(i+1,j)$ and $(i,j+1)$ have a larger value of $\col$ and only $(i-1,j)$ and $(i,j-1)$ a smaller one.

(d) Split $V_{[a,b)}=V_{[a,b-m)}\sqcup V_{[b-m,b)}$ and apply (b) to both pieces: $|V_{[a,b-m)}|\le|U_{[a,b-m)}|+2$ and $|V_{[b-m,b)}|\le\tfl{m/2}+1$.
\end{proof}

\begin{lemma}[Diagonal strips]\label{lem:diag-slices}
Let $\ell$ and $r$ be integers with $0\le\ell\le r\le|V|$, and let $B=V_{\diagup}[\ell,r)$. Then
\[
|B|-4m\le|\Int(B)|\le|B|+m .
\]
\end{lemma}

\begin{proof}
If $B=\emptyset$ then $\Int(B)=\emptyset$, because every vertex of $U$ has a neighbor, and both inequalities hold. Assume $B\ne\emptyset$ and let $d_{\min}$ and $d_{\max}$ be the anti-diagonals of the first and of the last element of $B$; both are odd. Each anti-diagonal and each column contains at most $m$ vertices.

\emph{Upper bound.} The map $(i,j)\mapsto(i,j-1)$ sends each $u\in\Int(B)$ with $j>0$ to one of its neighbors, hence into $B$, and it is injective. At most $m$ vertices of $\Int(B)$ lie in column~$0$.

\emph{Lower bound.} The map $(i,j)\mapsto(i,j+1)$ sends $\{(i,j)\in B: j<n-1\}$ injectively into $U$ and omits at most $m$ elements of $B$ (those in the last column). Let $v=(i,j)\in B$ with $j<n-1$, put $d=i+j$, and suppose that $u=(i,j+1)\notin\Int(B)$, so that $u$ has a neighbor $w\notin B$. The neighbors of $u$ are $v$ and $(i-1,j+1)$ on the anti-diagonal $d$, and $(i+1,j+1)$ and $(i,j+2)$ on the anti-diagonal $d+2$. If $w=(i-1,j+1)$, then $w$ precedes $v$ in the diagonal order; as $B$ is an interval of that order containing $v$ but not $w$, its first element lies between $w$ and $v$, hence on the anti-diagonal $d$, and $d=d_{\min}$. If $w$ lies on the anti-diagonal $d+2$, then $w$ follows $v$, so the last element of $B$ lies between $v$ and $w$; since no vertex of $V$ lies on the even anti-diagonal $d+1$, this gives $d_{\max}\in\{d,d+2\}$. Thus $v$ lies on one of the three anti-diagonals $d_{\min}$, $d_{\max}-2$, $d_{\max}$. Altogether at most $3m+m$ elements of $B$ are not mapped into $\Int(B)$.
\end{proof}

\subsection{The flow reduction}\label{sec:flow-hall}

Hall's condition will be verified separately on residue classes. Let $\cP_0$ be a finite set of odd primes and put $M_0=2\prod_{p\in\cP_0}p$. The \emph{mask} of an integer $x$ is
\[
\mask(x)=(\mathbf 1_{p\mid x})_{p\in\cP_0}\in\cM:=\{0,1\}^{\cP_0},
\]
and we write $0$ for the zero mask. Two masks $A,D$ are \emph{compatible}, written $A\perp D$, if $A_pD_p=0$ for all $p\in\cP_0$, that is, if the two sets of primes that they record are disjoint; an odd label and an even label with incompatible masks have a common prime factor in $\cP_0$ and cannot be put on adjacent vertices. For $M\in\cM$ let
\[
\cO_N(M)=\{y\in\cO_N:\mask(y)=M\},\qquad \cE_N(M)=\{e\in\cE_N:\mask(e)=M\},
\]
and let
\[
c(M)=\prod_{p\in\cP_0}\bigl((p-1)\mathbf 1_{M_p=0}+\mathbf 1_{M_p=1}\bigr)
\]
be the number of odd (equivalently, of even) residue classes modulo $M_0$ with mask $M$; thus $\sum_{M}c(M)=M_0/2$. For $p\in\cP_0$ define $\mu_p(0,0)=1-2/p$, $\mu_p(0,1)=\mu_p(1,0)=1/p$, $\mu_p(1,1)=0$, and
\[
\mu(A,D)=\prod_{p\in\cP_0}\mu_p(A_p,D_p)\qquad(A,D\in\cM).
\]
Then $\mu(A,D)=0$ unless $A\perp D$, and, since $\mu_p(0,0)+\mu_p(0,1)=(p-1)/p$ and $\mu_p(1,0)+\mu_p(1,1)=1/p$,
\begin{equation}\label{eq:general-marginals}
\sum_{D\in\cM}\mu(A,D)=\frac{2c(A)}{M_0},\qquad \sum_{A\in\cM}\mu(A,D)=\frac{2c(D)}{M_0} .
\end{equation}
One should think of $\tfrac N2\mu(A,D)$ as the number of odd labels of mask $A$ that are destined for vertices whose neighbors carry even labels of mask $D$. By~\eqref{eq:general-marginals} these numbers add up to $c(A)N/M_0$, which is approximately $|\cO_N(A)|$, for each $A$, and to $c(D)N/M_0$, which is approximately $|\cE_N(D)|$, for each $D$; in this sense $\tfrac N2\mu$ is a \emph{flow} from the odd labels to the vertices of $U$, and Theorem~\ref{thm:flow-hall} below is named after it.

\smallskip\noindent\emph{Reserves.} Besides $\cP_0$ we fix an integer $W$, the \emph{reserve size}, with
\[
0\ \le\ W\ \le\ \frac N2\prod_{p\in\cP_0}\Bigl(1-\frac2p\Bigr),
\]
and two sets $\cW_O\subseteq\cO_N(0)$ and $\cW_E\subseteq\cE_N(0)$ of cardinality $W$, the \emph{reserves}. For $A,D\in\cM$ we put
\[
\cO'(A)=\cO_N(A)\setminus\cW_O,\qquad \cE'(D)=\cE_N(D)\setminus\cW_E,\qquad
\widetilde\mu(A,D)=\frac N2\,\mu(A,D)-W\,\mathbf 1_{A=D=0} .
\]
The upper bound for $W$ says that $\widetilde\mu(0,0)\ge0$. Hence $\widetilde\mu(A,D)\ge0$ for all $A$ and $D$, and $\widetilde\mu(A,D)=0$ unless $A\perp D$. By~\eqref{eq:general-marginals},
\[
\sum_{D\in\cM}\widetilde\mu(M,D)\ =\ \sum_{A\in\cM}\widetilde\mu(A,M)\ =\ \frac{c(M)N}{M_0}-W\,\mathbf 1_{M=0}\qquad(M\in\cM).
\]
By the Chinese remainder theorem, among any $M_0$ consecutive integers exactly $c(M)$ are odd with mask $M$ and exactly $c(M)$ are even with mask $M$. The interval $[1,N]$ consists of $\tfl{N/M_0}$ blocks of $M_0$ consecutive integers and of fewer than $M_0$ further consecutive integers; so both $|\cO_N(M)|$ and $|\cE_N(M)|$ differ from $c(M)N/M_0$ by at most $c(M)$. As each reserve consists of $W$ elements of mask $0$, we obtain for every $M\in\cM$
\begin{equation}\label{eq:general-crt}
\Bigl||\cO'(M)|-\sum_{D\in\cM}\widetilde\mu(M,D)\Bigr|\le c(M),\qquad
\Bigl||\cE'(M)|-\sum_{A\in\cM}\widetilde\mu(A,M)\Bigr|\le c(M).
\end{equation}
In sums and maxima, the condition $A\perp D$ alone means that $(A,D)$ runs through all pairs of compatible masks; if $D$ is fixed and only $A$ varies, we write $A:A\perp D$.

\begin{theorem}[Flow reduction]\label{thm:flow-hall}
Let $\cP_0$, $W$, $\cW_O$ and $\cW_E$ be as above, and let $b\ge0$ be an integer with $W\ge4b+5$. Assume that $\cO'(A)\ne\emptyset$ for all $A\in\cM$, that every element of $\cW_E$ is twice a prime larger than $\sqrt N$, and that
\begin{enumerate}[label=\textup{(\roman*)}, leftmargin=2em]
\item for every $q\in\cW_O$, at most $b$ elements of $\cE_N$ are not coprime to $q$;
\item for every $e\in\cE_N$, at most one element of $\cW_O$ is not coprime to $e$.
\end{enumerate}
Let $\sigma\colon V\to\cE_N$ be a bijection, let $U_{\mathrm{safe}}$ and $U_D$ $(D\in\cM)$ be pairwise disjoint subsets of $U$, and let $\Delta_{\mathrm{safe}}\ge0$, $\Delta_D\ge0$ $(D\in\cM)$ and $\varepsilon(A,D)\in[0,1]$ $(A\perp D)$ be real numbers such that:
\begin{enumerate}[label=\textup{(H\arabic*)}, leftmargin=2.9em]
\item $\sigma(N_G(u))\subseteq\cW_E$ for every $u\in U_{\mathrm{safe}}$, and $|U_{\mathrm{safe}}|\ge W-\Delta_{\mathrm{safe}}$;
\item $|\cE'(D)|-|U_D|\le\Delta_D$ for every $D\in\cM$;
\item for all $A\perp D$ and all $T_A\subseteq\cO'(A)$,
\begin{equation}\label{eq:general-strip-hall}
|N_\sigma(T_A)\cap U_D|\ \ge\ \Bigl(\frac{|T_A|}{|\cO'(A)|}-\varepsilon(A,D)\Bigr)|U_D| ;
\end{equation}
\item the following budget inequality holds:
\begin{equation}\label{eq:general-budget}
\sum_{A\perp D}\varepsilon(A,D)\,\widetilde\mu(A,D)+\Delta_{\mathrm{safe}}+4+\sum_{D\in\cM}\Delta_D+M_0\ \le\ W .
\end{equation}
\end{enumerate}
Then $|N_\sigma(T)|\ge|T|$ for all $T\subseteq\cO_N$, and hence $\grid mn$ has a prime labeling.
\end{theorem}

\begin{proof}
Let $T\subseteq\cO_N$ be non-empty; we must show $|N_\sigma(T)|\ge|T|$.

\smallskip\noindent\emph{Case 1: $T\cap\cW_O\ne\emptyset$.} Pick $q\in T\cap\cW_O$. By~(i) at most $b$ vertices of $V$ carry a label that is not coprime to $q$, and each of them has at most four neighbors; so all but at most $4b$ vertices of $U$ lie in $N_\sigma(\{q\})\subseteq N_\sigma(T)$. If $N_\sigma(T)=U$ we are done, since $|U|=|\cO_N|\ge|T|$. Otherwise fix $u\in U\setminus N_\sigma(T)$. By~(ii) each of the at most four labels $\sigma(v)$, $v\in N_G(u)$, fails to be coprime to at most one element of $\cW_O$, so at least $W-4$ elements of $\cW_O$ are coprime to all of them; none of these belongs to $T$, because $u\notin N_\sigma(T)$. Therefore
\[
|\cO_N\setminus T|\ \ge\ W-4\ >\ 4b\ \ge\ |U\setminus N_\sigma(T)| ,
\]
and $|N_\sigma(T)|>|T|$ follows from $|U|=|\cO_N|$.

\smallskip\noindent\emph{Case 2: $T\cap\cW_O=\emptyset$.} Then $T$ is the disjoint union of the sets $T_A=T\cap\cO'(A)$ $(A\in\cM)$; put $\alpha_A=|T_A|/|\cO'(A)|\in[0,1]$. Choose $y_0\in T$. At most one prime $p>\sqrt N$ divides $y_0\le N$, so $y_0$ is coprime to all elements of $\cW_E$ except possibly one, which sits on a single vertex of $V$ with at most four neighbors. By~(H1),
\[
|N_\sigma(T)\cap U_{\mathrm{safe}}|\ \ge\ |U_{\mathrm{safe}}|-4\ \ge\ W-\Delta_{\mathrm{safe}}-4 .
\]
Now let $D\in\cM$ and put
\[
\beta_D=\max\Bigl(0,\ \max_{A:\,A\perp D}\bigl(\alpha_A-\varepsilon(A,D)\bigr)\Bigr)\in[0,1] .
\]
By~(H3) and since $N_\sigma(T)\supseteq N_\sigma(T_A)$, we have $|N_\sigma(T)\cap U_D|\ge\beta_D|U_D|$. By~(H2) and~\eqref{eq:general-crt}, $|U_D|\ge\sum_A\widetilde\mu(A,D)-c(D)-\Delta_D$, and because $0\le\beta_D\le1$,
\[
\beta_D\,|U_D|\ \ge\ \beta_D\sum_{A\in\cM}\widetilde\mu(A,D)-c(D)-\Delta_D\ \ge\ \sum_{A:\,A\perp D}\bigl(\alpha_A-\varepsilon(A,D)\bigr)\widetilde\mu(A,D)-c(D)-\Delta_D .
\]
The second step uses that $\widetilde\mu(A,D)\ge0$, that $\widetilde\mu(A,D)=0$ if $A\not\perp D$, and that $\beta_D\ge\alpha_A-\varepsilon(A,D)$ if $A\perp D$. We add these inequalities for all $D$ and the bound for $U_{\mathrm{safe}}$, which is permitted because the sets $U_{\mathrm{safe}}$ and $U_D$ are pairwise disjoint:
\[
|N_\sigma(T)|\ \ge\ W-\Delta_{\mathrm{safe}}-4+\sum_{A\perp D}\bigl(\alpha_A-\varepsilon(A,D)\bigr)\widetilde\mu(A,D)-\sum_{D\in\cM}\bigl(c(D)+\Delta_D\bigr) .
\]
Since $\widetilde\mu$ vanishes on incompatible pairs, \eqref{eq:general-crt} and $0\le\alpha_A\le1$ give
\[
\sum_{A\perp D}\alpha_A\,\widetilde\mu(A,D)\ =\ \sum_{A\in\cM}\alpha_A\sum_{D\in\cM}\widetilde\mu(A,D)\ \ge\ \sum_{A\in\cM}\alpha_A\bigl(|\cO'(A)|-c(A)\bigr)\ \ge\ |T|-\sum_{A\in\cM}c(A) .
\]
Together with $2\sum_Mc(M)=M_0$ this yields
\[
|N_\sigma(T)|\ \ge\ |T|+W-\Delta_{\mathrm{safe}}-4-\sum_{A\perp D}\varepsilon(A,D)\,\widetilde\mu(A,D)-\sum_{D\in\cM}\Delta_D-M_0 ,
\]
and the budget inequality~\eqref{eq:general-budget} gives $|N_\sigma(T)|\ge|T|$. The last assertion of the theorem is Lemma~\ref{lem:hall}.
\end{proof}

The reserves play two roles. The labels of $\cW_O$ are so easy to place that a set $T$ containing one of them satisfies Hall's condition for trivial reasons (Case~1); and the vertices of $U_{\mathrm{safe}}$, all of whose neighbors carry labels from $\cW_E$, accept almost every odd label, which compensates for the losses $\varepsilon(A,D)$, $\Delta_D$ and the rounding errors in Case~2.

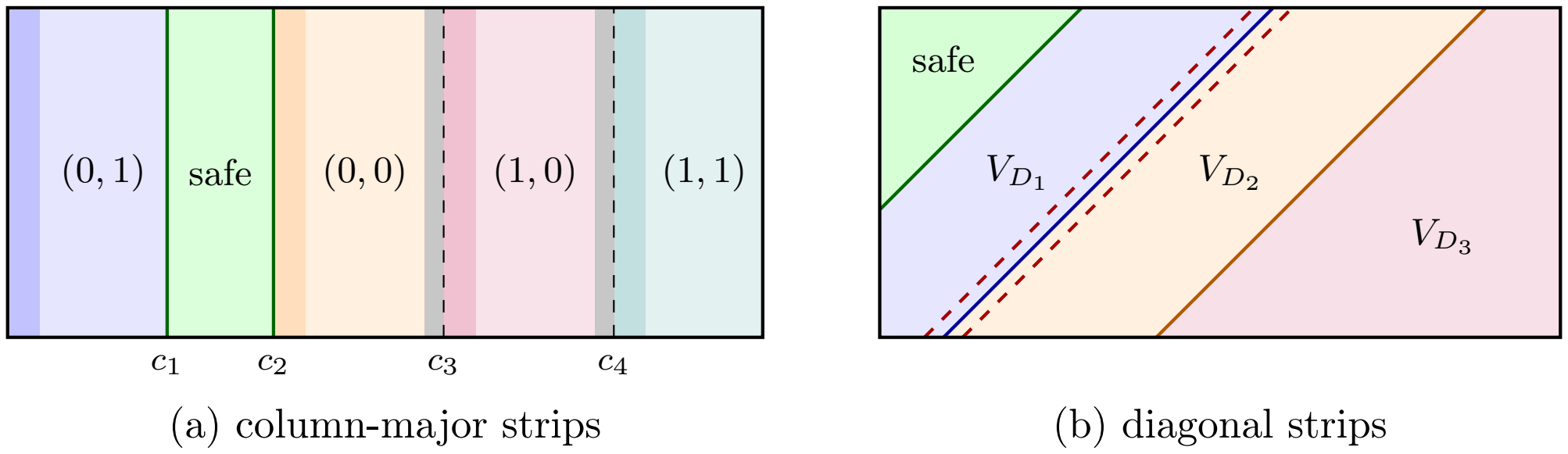
\begin{figure}[t]
\centering
\begin{tikzpicture}[scale=0.9, every node/.style={font=\small}]
  \begin{scope}
    \fill[blue!10] (0,0) rectangle (1.5,3.1);
    \fill[green!14] (1.5,0) rectangle (2.5,3.1);
    \fill[orange!12] (2.5,0) rectangle (4.1,3.1);
    \fill[purple!11] (4.1,0) rectangle (5.7,3.1);
    \fill[teal!11] (5.7,0) rectangle (7.1,3.1);
    \fill[blue!24] (0,0) rectangle (0.3,3.1);
    \fill[orange!26] (2.5,0) rectangle (2.8,3.1);
    \fill[purple!24] (4.1,0) rectangle (4.4,3.1);
    \fill[teal!24] (5.7,0) rectangle (6.0,3.1);
    \fill[black!22] (3.92,0) rectangle (4.1,3.1);
    \fill[black!22] (5.52,0) rectangle (5.7,3.1);
    \draw[thick, green!40!black] (1.5,0) -- (1.5,3.1);
    \draw[thick, green!40!black] (2.5,0) -- (2.5,3.1);
    \draw[dashed] (4.1,0) -- (4.1,3.1);
    \draw[dashed] (5.7,0) -- (5.7,3.1);
    \draw[thick] (0,0) rectangle (7.1,3.1);
    \node[below, font=\scriptsize] at (1.5,-0.02) {$c_1$};
    \node[below, font=\scriptsize] at (2.5,-0.02) {$c_2$};
    \node[below, font=\scriptsize] at (4.1,-0.02) {$c_3$};
    \node[below, font=\scriptsize] at (5.7,-0.02) {$c_4$};
    \node[font=\footnotesize] at (0.9,1.55) {$(0,1)$};
    \node[font=\footnotesize] at (2.0,1.55) {safe};
    \node[font=\footnotesize] at (3.36,1.55) {$(0,0)$};
    \node[font=\footnotesize] at (4.96,1.55) {$(1,0)$};
    \node[font=\footnotesize] at (6.55,1.55) {$(1,1)$};
    \node[below] at (3.55,-0.5) {(a) column-major strips};
  \end{scope}

  \begin{scope}[xshift=8.2cm]
    \begin{scope}
      \clip (0,0) rectangle (6.4,3.1);
      \fill[green!16] (0,3.1) -- (0,1.2) -- (1.9,3.1) -- cycle;
      \fill[blue!10] (0,1.2) -- (1.9,3.1) -- (3.7,3.1) -- (0.6,0) -- (0,0) -- cycle;
      \fill[orange!12] (0.6,0) -- (3.7,3.1) -- (5.7,3.1) -- (2.6,0) -- cycle;
      \fill[purple!12] (2.6,0) -- (5.7,3.1) -- (6.4,3.1) -- (6.4,0) -- cycle;
      \draw[thick, green!40!black] (0,1.2) -- (1.9,3.1);
      \draw[thick, blue!60!black] (0.6,0) -- (3.7,3.1);
      \draw[dashed, red!65!black, thick] (0.42,0) -- (3.52,3.1);
      \draw[dashed, red!65!black, thick] (0.78,0) -- (3.88,3.1);
      \draw[thick, orange!70!black] (2.6,0) -- (5.7,3.1);
    \end{scope}
    \draw[thick] (0,0) rectangle (6.4,3.1);
    \node[font=\footnotesize] at (0.6,2.62) {safe};
    \node[font=\footnotesize] at (1.3,1.55) {$V_{D_1}$};
    \node[font=\footnotesize] at (3.3,1.55) {$V_{D_2}$};
    \node[font=\footnotesize] at (5.3,0.95) {$V_{D_3}$};
    \node[below] at (3.2,-0.5) {(b) diagonal strips};
  \end{scope}
\end{tikzpicture}
\caption{The two decompositions of $V$ into strips. (a)~Corollary~\ref{cor:flow-mod30}, for $25{,}000\le N\le2^{84}$: the cuts $c_1,\dots,c_4$ of the column-major order bound the safe strip and four further strips, which are marked with the masks $(M_3,M_5)$ of the labels that they receive in Section~\ref{sec:intermediate}. The darker regions concern the placement of the labels within a strip (Section~\ref{sec:t3-bijection}): the first positions receive the multiples of~$7$, and the last $m$ positions of the strips $(0,0)$ and $(1,0)$ receive labels of smallest weight. (b)~Corollary~\ref{cor:flow-mod210}, for $N\ge10^{25}$: the strips follow the anti-diagonals; only three of the eight strips $V_D$ are shown. A vertex of $U$ between the dashed lines has neighbors in two strips and lies in the interior of neither; by Lemma~\ref{lem:diag-slices}, $|\Int(V_D)|\ge|V_D|-4m$.}
\label{fig:strips}
\end{figure}

We use Theorem~\ref{thm:flow-hall} in the two situations shown in Figure~\ref{fig:strips}. In both of them $3\le m\le n$, which is the range needed in Sections~\ref{sec:intermediate} and~\ref{sec:asymptotic}; the proofs of the two corollaries do not use these inequalities.

\begin{corollary}[Modulus $30$, column-major strips]\label{cor:flow-mod30}
Let $3\le m\le n$ and $N=mn\ge25{,}000$, take $\cP_0=\{3,5\}$, and write masks as pairs $(M_3,M_5)$. Let $W$ be an integer with $65\le W\le N/10$, and let
\[
\cW_O\subseteq\{q\le N: q \text{ prime},\ 32q>N\},\qquad \cW_E\subseteq\{2p\le N: p \text{ prime},\ p>\sqrt N\}
\]
have cardinality $W$. Then all elements of $\cW_O\cup\cW_E$ have mask $(0,0)$, so that $\cW_O$ and $\cW_E$ are reserves in the sense defined above. Let $0\le c_1\le c_2\le c_3\le c_4\le N$ be integers that satisfy $c_1+2m\le c_2$, $c_2+m\le c_3$, $c_3+m\le c_4$ and
\begin{equation}\label{eq:cut-sizes}
|V_{[0,c_1)}|=|\cE'(0,1)|,\quad |V_{[c_1,c_2)}|=W,\quad |V_{[c_2,c_3)}|=|\cE'(0,0)|,\quad |V_{[c_3,c_4)}|=|\cE'(1,0)| ;
\end{equation}
then also $|V_{[c_4,N)}|=|\cE'(1,1)|$, because $|V|=|\cE_N|=W+\sum_D|\cE'(D)|$. Let $\sigma\colon V\to\cE_N$ be a bijection that maps $V_{[c_1,c_2)}$ onto $\cW_E$, and put
\[
U_{(0,1)}=U_{[0,c_1)},\quad U_{(0,0)}=U_{[c_2,c_3-m)},\quad U_{(1,0)}=U_{[c_3,c_4-m)},\quad U_{(1,1)}=U_{[c_4,N)} .
\]
Then
\begin{equation}\label{eq:strip-deficit}
|\cE'(D)|-|U_D|\ \le\
\begin{cases}
2 & \text{if } D\in\{(0,1),(1,1)\},\\
\tfl{m/2}+3 & \text{if } D\in\{(0,0),(1,0)\}.
\end{cases}
\end{equation}
If, moreover, \eqref{eq:general-strip-hall} holds for all $A\perp D$ and all $T_A\subseteq\cO'(A)$, with numbers $\varepsilon(A,D)\in[0,1]$ that satisfy
\begin{equation}\label{eq:budget-mod30}
\sum_{A\perp D}\varepsilon(A,D)\,\widetilde\mu(A,D)+2m+48\ \le\ W ,
\end{equation}
then $\grid mn$ has a prime labeling.
\end{corollary}

\begin{proof}
Here $M_0=30$, $c(0,0)=8$, $c(1,0)=4$, $c(0,1)=2$, $c(1,1)=1$, and $\frac N2(1-\frac23)(1-\frac25)=N/10\ge W$. The elements of $\cW_O$ are primes larger than $N/32>5$ and those of $\cW_E$ are twice a prime larger than $\sqrt N>5$, so all of them have mask $(0,0)$. Inequality~\eqref{eq:strip-deficit} follows from~\eqref{eq:cut-sizes} and Lemma~\ref{lem:col-slices}: from part~(b) of the lemma if $D$ is $(0,1)$ or $(1,1)$, and from part~(d) if $D$ is $(0,0)$ or $(1,0)$.

We now verify the hypotheses of Theorem~\ref{thm:flow-hall} with $b=15$; note that $W\ge65=4b+5$. A prime $q>N/32$ has fewer than $16$ even multiples up to $N$, which gives~(i); and no $e\le N$ is divisible by two distinct primes exceeding $N/32$, because $(N/32)^2>N$, which gives~(ii). By~\eqref{eq:general-crt}, $|\cO'(A)|\ge c(A)(N/30-1)\ge N/30-1>0$ if $A\ne(0,0)$, and $|\cO'(0,0)|\ge8(N/30-1)-W\ge N/6-8>0$.

Put $U_{\mathrm{safe}}=U_{[c_1+m,c_2-m)}$; the five sets $U_{\mathrm{safe}}$ and $U_D$ are pairwise disjoint. By Lemma~\ref{lem:col-slices}(a) every neighbor of a vertex of $U_{\mathrm{safe}}$ lies in $V_{[c_1,c_2)}$ and therefore carries a label from $\cW_E$. By Lemma~\ref{lem:col-slices}(b),
\[
|U_{\mathrm{safe}}|\ \ge\ |V_{[c_1+m,c_2-m)}|-2\ =\ W-|V_{[c_1,c_1+m)}|-|V_{[c_2-m,c_2)}|-2\ \ge\ W-m-4 ,
\]
so (H1) holds with $\Delta_{\mathrm{safe}}=m+4$. By~\eqref{eq:strip-deficit}, (H2) holds with $\Delta_{(0,1)}=\Delta_{(1,1)}=2$ and $\Delta_{(0,0)}=\Delta_{(1,0)}=\tfl{m/2}+3$. With these values,
\[
\Delta_{\mathrm{safe}}+4+\sum_{D\in\cM}\Delta_D+M_0\ \le\ (m+4)+4+(m+10)+30\ =\ 2m+48 ,
\]
so that (H4) follows from~\eqref{eq:budget-mod30}; and (H3) is the assumption of the corollary.
\end{proof}

The sets $U_{(0,0)}$ and $U_{(1,0)}$ do not contain the vertices at the last $m$ positions of their strips, for the following reason. In Section~\ref{sec:intermediate} each of the four strips is mapped onto the set $\cE'(D)$ of its mask $D$. A vertex of $U$ at one of the last $m$ positions of the strip of $(0,0)$ or of $(1,0)$ may have a neighbor in the next strip, and the labels there are divisible by $3$, respectively by $5$, unlike the labels of its own strip. At the other strip boundaries this does not happen.

\begin{corollary}[Modulus $210$, diagonal strips]\label{cor:flow-mod210}
Let $3\le m\le n$ and $N=mn\ge10^{25}$, take $\cP_0=\{3,5,7\}$, and let $W$ be an integer with $80m+4000\le W\le N/14$. Let
\[
\cW_O\subseteq\{1\}\cup\{q\le N: q \text{ prime},\ 8q>N\},\qquad \cW_E\subseteq\{2p\le N: p \text{ prime},\ p>\sqrt N\}
\]
have cardinality $W$. Then all elements of $\cW_O\cup\cW_E$ have mask $0$. Cut $V$ in the diagonal order into consecutive strips: first $V_{\mathrm{safe}}=V_{\diagup}[0,W)$ and then, in any fixed order of the eight masks $D$, a strip $V_D$ of cardinality $|\cE'(D)|$. Let $\sigma\colon V\to\cE_N$ be a bijection that maps $V_{\mathrm{safe}}$ onto $\cW_E$ and each $V_D$ onto $\cE'(D)$, and put $U_D=\Int(V_D)$. If~\eqref{eq:general-strip-hall} holds with $\varepsilon(A,D)=W/N$ for all $A\perp D$ and all $T_A\subseteq\cO'(A)$, then $\grid mn$ has a prime labeling.
\end{corollary}

\begin{proof}
Here $M_0=210$ and $\frac N2\cdot\frac13\cdot\frac35\cdot\frac57=N/14\ge W$. The elements of $\cW_O$ other than $1$ are primes larger than $N/8>7$, and those of $\cW_E$ are twice a prime larger than $\sqrt N>7$; so all elements of $\cW_O\cup\cW_E$ have mask $0$. The nine strips exhaust $V$, because $|V|=|\cE_N|=W+\sum_D|\cE'(D)|$.

We verify the hypotheses of Theorem~\ref{thm:flow-hall} with $b=3$; note that $W\ge17=4b+5$. A prime $q>N/8$ has at most three even multiples up to $N$, namely $2q$, $4q$ and $6q$, and the label $1$ is coprime to every integer, which gives~(i); and $(N/8)^2>N$ gives~(ii). By~\eqref{eq:general-crt}, $|\cO'(A)|\ge c(A)(N/210-1)>0$ if $A\ne0$, and, as $c(0)=48$,
\[
|\cO'(0)|\ \ge\ 48\Bigl(\frac N{210}-1\Bigr)-\frac N{14}\ =\ \frac{11N}{70}-48\ >\ 0 .
\]

Let $U_{\mathrm{safe}}=\Int(V_{\mathrm{safe}})$. The nine strips are pairwise disjoint, hence so are their interiors (Section~\ref{sec:slices}). If $u\in U_{\mathrm{safe}}$, then $N_G(u)\subseteq V_{\mathrm{safe}}$ and therefore $\sigma(N_G(u))\subseteq\cW_E$. By Lemma~\ref{lem:diag-slices}, $|U_{\mathrm{safe}}|\ge W-4m$ and $|U_D|\ge|V_D|-4m=|\cE'(D)|-4m$. Thus (H1) and~(H2) hold with $\Delta_{\mathrm{safe}}=4m$ and $\Delta_D=4m$ for all $D$. As $\widetilde\mu$ vanishes on incompatible pairs, \eqref{eq:general-marginals} gives $\sum_{A\perp D}\widetilde\mu(A,D)=\sum_{A,D\in\cM}\widetilde\mu(A,D)=N/2-W$. Hence, with $\varepsilon(A,D)=W/N$, the left-hand side of~\eqref{eq:general-budget} is equal to
\[
\frac WN\Bigl(\frac N2-W\Bigr)+4m+4+8\cdot4m+210\ \le\ \frac W2+36m+214\ \le\ W ,
\]
where the last step holds because $W\ge80m+4000\ge72m+428$. This is~(H4), and (H3) is the assumption of the corollary.

The requirement that $\sigma$ maps each $V_D$ onto $\cE'(D)$ was not used in this proof. It ensures that all neighbors of a vertex of $U_D$ carry labels of mask $D$, which is how~\eqref{eq:general-strip-hall} will be verified in Section~\ref{sec:asymptotic}.
\end{proof}

\section{Ladders}\label{sec:ladders}

In this section $m=2$. That all ladders $\grid 2n$ are prime was conjectured by Varkey and by Vilfred, Somasundaram and Nicholas (see~\cite{GallianDS6,GhorbaniKamali2016}). A proof was published by Dean~\cite{Dean2017}, but Curran and Ollis~\cite{CurranOllis2023} found that the construction fails for certain $n$, for example for $n=87$; a different proof is contained in an unpublished preprint of Ghorbani and Kamali~\cite{GhorbaniKamali2016}. We give a self-contained proof by an explicit construction, which is also the one that has been formalized (Section~\ref{sec:lean}). The notation of this section is local: $c$, $s$, $k$ and $N=2n$ have the meanings introduced below.

\subsection{Cross lists}

\begin{definition}\label{def:cross-list}
Two pairs of positive integers $(a,b)$ and $(a',b')$ \emph{cross} if $\gcd(a,b')=\gcd(b,a')=1$; this relation is symmetric. A list $[(a_0,b_0),\dots,(a_{n-1},b_{n-1})]$ of pairs is a \emph{valid cross list of length $n$} if
\begin{enumerate}[label=\textup{(\roman*)}, leftmargin=2em]
\item every element of $\{1,\dots,2n\}$ occurs exactly once among $a_0,b_0,\dots,a_{n-1},b_{n-1}$;
\item $\gcd(a_j,b_j)=1$ for $0\le j<n$;
\item $(a_j,b_j)$ and $(a_{j+1},b_{j+1})$ cross for $0\le j<n-1$.
\end{enumerate}
\end{definition}

\begin{lemma}\label{lem:cross-to-ladder}
If there is a valid cross list of length $n$, then $\grid 2n$ has a prime labeling.
\end{lemma}

\begin{proof}
Put $f(i,j)=a_j$ if $i+j$ is even and $f(i,j)=b_j$ if $i+j$ is odd $(i\in\{0,1\},\ 0\le j<n)$. Column $j$ receives the labels $a_j$ and $b_j$, so $f$ is a bijection onto $\{1,\dots,2n\}$ by~(i), and the two labels in a column are coprime by~(ii). The vertices $(i,j)$ and $(i,j+1)$ carry $a_j$ and $b_{j+1}$, or $b_j$ and $a_{j+1}$, which are coprime by~(iii).
\end{proof}

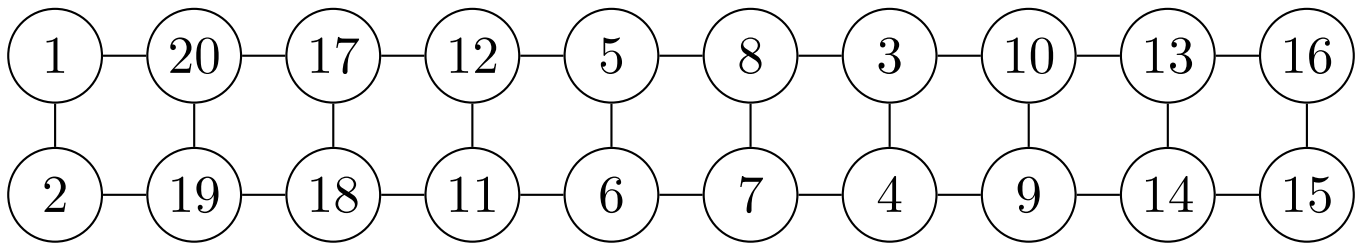
\begin{figure}[ht]
\centering
\begin{tikzpicture}[x=0.92cm,y=0.92cm, every node/.style={font=\small}]
  \foreach \j/\t/\b in {0/1/2, 1/20/19, 2/17/18, 3/12/11, 4/5/6, 5/8/7, 6/3/4, 7/10/9, 8/13/14, 9/16/15} {
    \node[draw, circle, inner sep=0pt, minimum size=0.62cm] (t\j) at (\j,1) {$\t$};
    \node[draw, circle, inner sep=0pt, minimum size=0.62cm] (b\j) at (\j,0) {$\b$};
    \draw (t\j) -- (b\j);
  }
  \foreach \j [evaluate=\j as \jj using int(\j+1)] in {0,...,8} {
    \draw (t\j) -- (t\jj);
    \draw (b\j) -- (b\jj);
  }
\end{tikzpicture}
\caption{The prime labeling of $\grid{2}{10}$ obtained from the cross list $L(10)$ of Section~\ref{sec:ladder-construction} by Lemma~\ref{lem:cross-to-ladder}: column $j$ carries the $j$th pair of the list, with its two entries exchanged in every second column.}
\label{fig:ladder10}
\end{figure}

\subsection{The construction}\label{sec:ladder-construction}

Every pair $(a,b)$ that occurs below has $a$ odd and $b$ even. For $k\ge1$ we call
\[
\alpha_k=(6k-5,\,6k-4),\qquad \beta_k=(6k-3,\,6k-2),\qquad \gamma_k=(6k-1,\,6k)
\]
the \emph{dominoes}; every positive integer lies in exactly one domino. The idea is to list the dominoes $\beta_k$ in increasing order and the dominoes $\gamma_k$ in decreasing order, to join the two lists at their small ends, and to insert each $\alpha_k$ into one of the two lists at a place where it fits. Consecutive dominoes $\beta_k,\beta_{k+1}$ (or $\gamma_{k+1},\gamma_k$) fail to cross only because of the primes $5$ and $7$, so the pattern has period $35$ in $k$, that is, period $210$ in the labels. Near the odd multiples of $105$ in the first list and near the multiples of $210$ in the second list no insertion of dominoes works, and up to four dominoes are re-paired there. The new pairs have differences up to $11$, so the prime $11$ enters: if such a multiple of $105$ is divisible by $11$, two labels next to it are taken out and placed, as a pair of a \emph{chain}, in another place.

\smallskip\noindent\emph{The sets $\mathsf W$ and $\mathsf J$.} Let
\begin{align*}
\mathsf W&=\{k\ge1: k\bmod 35\in\{25,27\}\},\\
\mathsf J&=\{k\ge1: k\bmod35\in\{2,4,7,9,11,12,14,17,19,22,24,29,32,34\}\}.
\end{align*}
Thus $\mathsf W\cap\mathsf J=\emptyset$, and $\mathsf W$ contains no two consecutive integers. These sets arise as follows (see Lemma~\ref{lem:seams} below). The dominoes $\beta_k,\beta_{k+1}$ fail to cross exactly when $k\equiv4\pmod7$ or $k\equiv2\pmod5$; the dominoes $\gamma_{k+1},\gamma_k$ fail to cross exactly when $5\mid k$ or $k\equiv6\pmod7$; and $\gamma_{k+1},\alpha_{k+1}$ fail to cross exactly when $k\equiv4\pmod5$. The set $\mathsf W$ consists of the $k$ for which neither $\beta_k,\beta_{k+1}$ nor $\gamma_{k+1},\gamma_k$ cross, and $\mathsf J$ consists of the $k\notin\mathsf W$ with $k\not\equiv18\pmod{35}$ for which $\beta_k,\beta_{k+1}$ or $\gamma_{k+1},\alpha_{k+1}$ do not cross.

\smallskip\noindent\emph{Chains.} Let $N$ be an even positive integer and let $c$ be a positive integer with $11\nmid c$. Put
\[
\mathcal A(N,c)=\bigl[(11^tc,\,11^tc-1)\bigr]_{t\ge1,\ 11^tc<N},\qquad
\mathcal B(N,c)=\bigl[(11^tc+1,\,11^tc)\bigr]_{t\ge1,\ 11^tc<N},
\]
listed in order of increasing $t$; $\mathcal A$ will be used for odd $c$ and $\mathcal B$ for even $c$. We write $\mathcal A^{\mathrm{rev}}$ and $\mathcal B^{\mathrm{rev}}$ for the reversed lists.

\smallskip\noindent\emph{Transition blocks.} For $s\ge1$ and even $N$, the lists $\mathcal S_A(N,s)$ and $\mathcal S_B(N,s)$ are defined by Tables~\ref{tab:SA} and~\ref{tab:SB}. In Table~\ref{tab:SA} the \emph{center} is $c=210s-105$, an odd multiple of $105$; in Table~\ref{tab:SB} it is $c=210s$. Since $N$ is even, exactly one row of each table applies to given $N$ and $s$: the values $N=c$, $c+6$, $c+10$ and $11c$, which the ranges of Table~\ref{tab:SA} omit, are odd, and so are the values $N=c-7$ and $c-1$, which the ranges of Table~\ref{tab:SB} omit.

\begin{table}[ht]
\centering
\caption{The block $\mathcal S_A(N,s)$, where $c=210s-105$, $N$ is even, and $\mathcal A$ stands for the chain $\mathcal A(N,c)$.}
\label{tab:SA}
\renewcommand{\arraystretch}{1.22}
\footnotesize
\setlength{\tabcolsep}{4.5pt}
\begin{tabular}{@{}llll@{}}
\toprule
Row & Range of $N$ & Condition & $\mathcal S_A(N,s)$\\
\midrule
A0 & $N<c-1$ & & $[\,]$\\
A1 & $N=c-1$ & & $[(c-2,c-1)]$\\
A2 & $c+1\le N\le c+5$ & $11\mid c$ & $[(c-2,c+1)]$\\
A3 & $c+1\le N\le c+5$ & $11\nmid c$ & $[(c-2,c-1),(c,c+1)]$\\
A4 & $c+7\le N\le c+9$ & $11\mid c$ & $[(c-2,c+1),(c+6,c+7)]$\\
A5 & $c+7\le N\le c+9$ & $11\nmid c$ & $[(c-2,c-1),(c,c+1),(1,2),(c+6,c+7)]$\\
A6 & $N\ge c+11$ & $11\mid c$ & $[(c-2,c+1),(c+6,c+7),(c+10,c+11)]$\\
A7 & $c+11\le N<11c$ & $11\nmid c$ & $[(c-2,c-1),(c,c+1),(c+6,c+11),(c+10,c+7)]$\\
A8 & $N>11c$ & $11\nmid c(c-1)$ & $[(c-2,c-1)]\concat\mathcal A\concat[(c,c+11),(c+6,c+1),(c+10,c+7)]$\\
A9 & $N>11c$ & $11\mid c-1$ & $[(c+6,c-1),(c,c+11)]\concat\mathcal A^{\mathrm{rev}}\concat[(c-2,c+1),(c+10,c+7)]$\\
\bottomrule
\end{tabular}
\end{table}

\begin{table}[ht]
\centering
\caption{The block $\mathcal S_B(N,s)$, where $c=210s$, $N$ is even, and $\mathcal B$ stands for the chain $\mathcal B(N,c)$.}
\label{tab:SB}
\renewcommand{\arraystretch}{1.22}
\footnotesize
\setlength{\tabcolsep}{4.5pt}
\begin{tabular}{@{}llll@{}}
\toprule
Row & Range of $N$ & Condition & $\mathcal S_B(N,s)$\\
\midrule
B0 & $N<c-10$ & & $[\,]$\\
B1 & $c-10\le N\le c-8$ & & $[(c-11,c-10)]$\\
B2 & $c-6\le N\le c-2$ & & $[(c-7,c-6),(c-11,c-10)]$\\
B3 & $N=c$ & $11\mid c$ & $[(c-1,c),(1,2),(c-7,c-6),(c-11,c-10)]$\\
B4 & $N=c$ & $11\nmid c$ & $[(c-1,c),(c-11,c-6),(c-7,c-10)]$\\
B5 & $N>c$ & $11\mid c$ & $[(c-1,c+2),(c-7,c-6),(c-11,c-10)]$\\
B6 & $c<N\le11c$ & $11\nmid c$ & $[(c+1,c+2),(c-1,c),(c-11,c-6),(c-7,c-10)]$\\
B7 & $N>11c$ & $11\nmid c(c+1)$ & $[(c+1,c+2)]\concat\mathcal B\concat[(c-11,c),(c-1,c-6),(c-7,c-10)]$\\
B8 & $N>11c$ & $11\mid c+1$ & $[(c+1,c-6),(c-11,c)]\concat\mathcal B^{\mathrm{rev}}\concat[(c-1,c+2),(c-7,c-10)]$\\
\bottomrule
\end{tabular}
\end{table}

\smallskip\noindent\emph{The two branches.} Let $N\ge8$ be even. A domino is \emph{admissible} if both its entries are at most $N$. The \emph{ascending branch} $L_A(N)$ is the concatenation, for $k=1,2,3,\dots$ in increasing order, of the following lists:
\begin{itemize}[leftmargin=2em]
\item if $k\equiv18\pmod{35}$: the block $\mathcal S_A(N,s)$ with $s=(k+17)/35$, so that $6k-3=c$;
\item if $k\equiv19\pmod{35}$: the empty list;
\item otherwise: $\beta_k$, followed by $\alpha_k$ if $k\in\mathsf W$, or by $\alpha_{k+1}$ if $k\in\mathsf J$, $k+1\notin\mathsf W$ and $k\not\equiv17\pmod{35}$; here inadmissible dominoes are omitted.
\end{itemize}
The \emph{descending branch} $L_B(N)$ is the concatenation, for $k=\dots,3,2,1$ in decreasing order, of:
\begin{itemize}[leftmargin=2em]
\item if $k\equiv0\pmod{35}$: the block $\mathcal S_B(N,s)$ with $s=k/35$, so that $6k=c$;
\item if $k\equiv34\pmod{35}$: the empty list;
\item otherwise: $\alpha_{k+1}$ if $k\ge2$, $k\notin\mathsf J$, $k+1\notin\mathsf W$ and $k\not\equiv33\pmod{35}$, followed by $\gamma_k$; again inadmissible dominoes are omitted.
\end{itemize}
Only finitely many values of $k$ contribute: the dominoes of step $k$ are inadmissible if $6k-5>N$, and the blocks are empty if $N<c-10$. Table~\ref{tab:period} shows what the steps contribute as a function of $k\bmod35$.

\begin{table}[ht]
\centering
\caption{The contribution of step $k$ to the ascending branch (A) and to the descending branch (B), according to $r=k\bmod 35$, before inadmissible dominoes are omitted. For $k=1$ the descending branch contributes only $\gamma_1$.}
\label{tab:period}
\renewcommand{\arraystretch}{1.02}
\small
\begin{tabular}{@{}rll@{\hskip 3em}rll@{}}
\toprule
$r$ & A & B & $r$ & A & B\\
\midrule
$0$ & $\beta_k$ & $\mathcal S_B$ & $18$ & $\mathcal S_A$ & $\alpha_{k+1},\ \gamma_k$ \\
$1$ & $\beta_k$ & $\alpha_{k+1},\ \gamma_k$ & $19$ & --- & $\gamma_k$ \\
$2$ & $\beta_k,\ \alpha_{k+1}$ & $\gamma_k$ & $20$ & $\beta_k$ & $\alpha_{k+1},\ \gamma_k$ \\
$3$ & $\beta_k$ & $\alpha_{k+1},\ \gamma_k$ & $21$ & $\beta_k$ & $\alpha_{k+1},\ \gamma_k$ \\
$4$ & $\beta_k,\ \alpha_{k+1}$ & $\gamma_k$ & $22$ & $\beta_k,\ \alpha_{k+1}$ & $\gamma_k$ \\
$5$ & $\beta_k$ & $\alpha_{k+1},\ \gamma_k$ & $23$ & $\beta_k$ & $\alpha_{k+1},\ \gamma_k$ \\
$6$ & $\beta_k$ & $\alpha_{k+1},\ \gamma_k$ & $24$ & $\beta_k$ & $\gamma_k$ \\
$7$ & $\beta_k,\ \alpha_{k+1}$ & $\gamma_k$ & $25$ & $\beta_k,\ \alpha_k$ & $\alpha_{k+1},\ \gamma_k$ \\
$8$ & $\beta_k$ & $\alpha_{k+1},\ \gamma_k$ & $26$ & $\beta_k$ & $\gamma_k$ \\
$9$ & $\beta_k,\ \alpha_{k+1}$ & $\gamma_k$ & $27$ & $\beta_k,\ \alpha_k$ & $\alpha_{k+1},\ \gamma_k$ \\
$10$ & $\beta_k$ & $\alpha_{k+1},\ \gamma_k$ & $28$ & $\beta_k$ & $\alpha_{k+1},\ \gamma_k$ \\
$11$ & $\beta_k,\ \alpha_{k+1}$ & $\gamma_k$ & $29$ & $\beta_k,\ \alpha_{k+1}$ & $\gamma_k$ \\
$12$ & $\beta_k,\ \alpha_{k+1}$ & $\gamma_k$ & $30$ & $\beta_k$ & $\alpha_{k+1},\ \gamma_k$ \\
$13$ & $\beta_k$ & $\alpha_{k+1},\ \gamma_k$ & $31$ & $\beta_k$ & $\alpha_{k+1},\ \gamma_k$ \\
$14$ & $\beta_k,\ \alpha_{k+1}$ & $\gamma_k$ & $32$ & $\beta_k,\ \alpha_{k+1}$ & $\gamma_k$ \\
$15$ & $\beta_k$ & $\alpha_{k+1},\ \gamma_k$ & $33$ & $\beta_k$ & $\gamma_k$ \\
$16$ & $\beta_k$ & $\alpha_{k+1},\ \gamma_k$ & $34$ & $\beta_k,\ \alpha_{k+1}$ & --- \\
$17$ & $\beta_k$ & $\gamma_k$ &  &  &  \\
 
\bottomrule
\end{tabular}
\end{table}

\smallskip\noindent\emph{The list.} For $n\ge4$ and $N=2n$ put
\[
L(n)=H\concat L_B(N)\concat[(7,8)]\concat L_A(N),
\]
where $H=[\,]$ if the pair $(1,2)$ occurs in one of the blocks (rows A5 and B3) and $H=[(1,2)]$ otherwise. For example,
\[
L(10)=[(1,2),(19,20),(17,18),(11,12),(5,6),(7,8),(3,4),(9,10),(13,14),(15,16)],
\]
which consists of $H$, the dominoes $\alpha_4,\gamma_3,\gamma_2,\gamma_1$ of the descending branch, the pair $(7,8)=\alpha_2$, and the dominoes $\beta_1,\beta_2,\alpha_3,\beta_3$ of the ascending branch; see Figure~\ref{fig:ladder10}.

\subsection{Proof of validity}

\begin{lemma}[Offsets]\label{lem:offsets}
Let $c$ be a multiple of $105$ and let $a,b$ be integers such that $a-b$ is odd, $|a-b|\le11$ and no prime $p\in\{3,5,7\}$ divides both $a$ and $b$. If $c+a$ and $c+b$ are positive, then $\gcd(c+a,c+b)=1$, unless $|a-b|=11$ and $11\mid c+a$.
\end{lemma}

\begin{proof}
A common prime divisor $p$ of $c+a$ and $c+b$ divides $a-b$, so $p\in\{3,5,7,11\}$. If $p\le7$, then $p\mid c$, hence $p$ divides both $a$ and $b$, which is excluded. So $p=11$, and then $|a-b|=11$ and $11\mid c+a$.
\end{proof}

\begin{lemma}[Regular seams]\label{lem:seams}
For every $k\ge1$:
\begin{enumerate}[label=\textup{(S\arabic*)}, leftmargin=3em]
\item $\beta_k$ and $\beta_{k+1}$ cross if and only if $k\not\equiv4\pmod7$ and $k\not\equiv2\pmod5$;
\item $\beta_k$ and $\alpha_k$ cross; $\alpha_k$ and $\beta_{k+1}$ cross if and only if $k\not\equiv3\pmod7$;
\item $\beta_k$ and $\alpha_{k+1}$ cross if and only if $k\not\equiv3\pmod5$; $\alpha_{k+1}$ and $\beta_{k+1}$ cross;
\item $\gamma_{k+1}$ and $\gamma_k$ cross if and only if $5\nmid k$ and $k\not\equiv6\pmod7$;
\item $\gamma_{k+1}$ and $\alpha_{k+1}$ cross if and only if $k\not\equiv4\pmod5$; $\alpha_{k+1}$ and $\gamma_k$ cross.
\end{enumerate}
\end{lemma}

\begin{proof}
In each case the two greatest common divisors in question divide the difference of their arguments, which is one of $1,3,5,7,9$. An integer of the form $6k+j$ is divisible by $3$ only if $3\mid j$, and in every pair below with difference $3$ or $9$ one of the two numbers is not divisible by $3$. This leaves the following cases.

(S1) $\gcd(6k-3,6k+4)$ divides $7$ and equals $7$ exactly when $7\mid 6k-3$, that is, when $k\equiv4\pmod7$; $\gcd(6k-2,6k+3)$ divides $5$ and equals $5$ exactly when $5\mid 6k-2$, that is, when $k\equiv2\pmod5$.

(S2) $\gcd(6k-3,6k-4)=1$ and $\gcd(6k-2,6k-5)\mid3$; $\gcd(6k-5,6k+4)\mid9$, and $\gcd(6k-4,6k+3)$ divides $7$ and equals $7$ exactly when $7\mid6k+3$, that is, when $k\equiv3\pmod7$.

(S3) $\gcd(6k-3,6k+2)$ divides $5$ and equals $5$ exactly when $5\mid6k+2$, that is, when $k\equiv3\pmod5$; $\gcd(6k-2,6k+1)\mid3$; $\gcd(6k+1,6k+4)\mid3$ and $\gcd(6k+2,6k+3)=1$.

(S4) $\gcd(6k+5,6k)$ divides $5$ and equals $5$ exactly when $5\mid k$; $\gcd(6k+6,6k-1)$ divides $7$ and equals $7$ exactly when $7\mid6k-1$, that is, when $k\equiv6\pmod7$.

(S5) $\gcd(6k+5,6k+2)\mid3$, and $\gcd(6k+6,6k+1)$ divides $5$ and equals $5$ exactly when $5\mid 6k+1$, that is, when $k\equiv4\pmod5$; $\gcd(6k+1,6k)=1$ and $\gcd(6k+2,6k-1)\mid3$.
\end{proof}

\begin{lemma}[Chains]\label{lem:chains}
Let $c\ge105$ be a multiple of $105$ with $11\nmid c$, and let $x=11^tc$ with $t\ge1$.
\begin{enumerate}[label=\textup{(\alph*)}, leftmargin=2em]
\item $(x,x-1)$ and $(11x,11x-1)$ cross; $(x+1,x)$ and $(11x+1,11x)$ cross.
\item $(x,x-1)$ and $(c,c+11)$ cross; $(x+1,x)$ and $(c-11,c)$ cross.
\item $(c-2,c-1)$ and $(11c,11c-1)$ cross if $11\nmid c-1$; $(11c,11c-1)$ and $(c-2,c+1)$ cross if $11\nmid c+1$.
\item $(c+1,c+2)$ and $(11c+1,11c)$ cross if $11\nmid c+1$; $(11c+1,11c)$ and $(c-1,c+2)$ cross if $11\nmid c-1$.
\end{enumerate}
\end{lemma}

\begin{proof}
(a) $\gcd(x,11x-1)=1$, and $\gcd(x-1,11x)=\gcd(x-1,11)=1$ because $11\mid x$. Likewise $\gcd(x,11x+1)=1$ and $\gcd(x+1,11x)=\gcd(x+1,11)=1$.

(b) Since $c\mid x$, we have $\gcd(x-1,c)=\gcd(x+1,c)=1$. Every prime divisor of $x$ divides $11c$; a prime dividing $c$ and $c\pm11$ divides $11$, and $11\nmid c$; and $11\nmid c\pm11$. Hence $\gcd(x,c+11)=\gcd(x,c-11)=1$.

(c) From $11c-1=11(c-2)+21$ we get $\gcd(c-2,11c-1)=\gcd(c-2,21)=1$, because $3$ and $7$ divide $c$. Moreover $\gcd(c-1,11c)=\gcd(c-1,11)$ and $\gcd(c+1,11c)=\gcd(c+1,11)$.

(d) From $11c+1=11(c+2)-21$ we get $\gcd(c+2,11c+1)=\gcd(c+2,21)=1$. Moreover $\gcd(c+1,11c)=\gcd(c+1,11)$ and $\gcd(c-1,11c)=\gcd(c-1,11)$.
\end{proof}

\begin{lemma}[Transition blocks]\label{lem:blocks}
Let $s\ge1$ and let $N\ge8$ be even.
\begin{enumerate}[label=\textup{(\alph*)}, leftmargin=2em]
\item In $\mathcal S_A(N,s)$ and in $\mathcal S_B(N,s)$ every pair $(a,b)$ has $a$ odd, $b$ even and $\gcd(a,b)=1$, all entries are at most $N$, and consecutive pairs cross.
\item Let $c=210s-105$. If $\mathcal S_A(N,s)$ is non-empty, its first pair crosses $\beta_{35s-18}=(c-6,c-5)$. If $N\ge c+13$, its last pair crosses $\beta_{35s-15}=(c+12,c+13)$.
\item Let $c=210s$. If $\mathcal S_B(N,s)$ is non-empty, its last pair crosses $\gamma_{35s-2}=(c-13,c-12)$. If $N\ge c+6$, its first pair crosses $\gamma_{35s+1}=(c+5,c+6)$.
\item The entries of $\mathcal S_A(N,s)$, $c=210s-105$, are: the entries of the admissible dominoes among
\begin{gather*}
\alpha_{35s-17}=(c-2,c-1),\qquad \beta_{35s-17}=(c,c+1),\\
\beta_{35s-16}=(c+6,c+7),\qquad \alpha_{35s-15}=(c+10,c+11),
\end{gather*}
except that $c-1$ and $c$ are missing if $11\mid c$ and $c<N$; the entries of $\mathcal A(N,c)$ if $11\nmid c$; and $1,2$ in row \textup{A5}. Each of them occurs once.
\item The entries of $\mathcal S_B(N,s)$, $c=210s$, are: the entries of the admissible dominoes among
\begin{gather*}
\alpha_{35s-1}=(c-11,c-10),\qquad \gamma_{35s-1}=(c-7,c-6),\\
\gamma_{35s}=(c-1,c),\qquad \alpha_{35s+1}=(c+1,c+2),
\end{gather*}
except that $c$ and $c+1$ are missing if $11\mid c$ and $c<N$; the entries of $\mathcal B(N,c)$ if $11\nmid c$; and $1,2$ in row \textup{B3}. Each of them occurs once.
\end{enumerate}
\end{lemma}

\begin{proof}
Parts~(d) and~(e) and the assertions of~(a) on parities and on the size of the entries are read off from Tables~\ref{tab:SA} and~\ref{tab:SB}; note that $\mathcal A(N,c)$ is empty for $N<11c$ and $\mathcal B(N,c)$ is empty for $N\le11c$, and that a chain pair consists of two consecutive integers below $N$, the odd one first. The pair $(1,2)$ crosses every pair $(a,b)$ with $a$ odd. Pairs that do not involve a chain are of the form $(c+a,c+b)$; for these, the coprimality in~(a) and all crossings in~(a)--(c) follow from Lemma~\ref{lem:offsets}, and Appendix~\ref{app:ladders} lists every instance together with the offsets to be compared. The crossings that involve a chain are exactly those of Lemma~\ref{lem:chains}: inside a chain by~(a); between the last chain pair and $(c,c+11)$ or $(c-11,c)$ by~(b); and between the first chain pair and its other neighbor by~(c) in rows A8 and A9 and by~(d) in rows B7 and B8, where in row A9 we use that $11\mid c-1$ implies $11\nmid c+1$, and in row B8 that $11\mid c+1$ implies $11\nmid c-1$.
\end{proof}

\begin{proposition}\label{prop:ladder-valid}
For every $n\ge4$ the list $L(n)$ is a valid cross list of length $n$.
\end{proposition}

\begin{proof}
Let $N=2n\ge8$. We refer to the five parts of Lemma~\ref{lem:seams} as (S1)--(S5), and we use the following facts about residues modulo $35$, each of which is checked by inspecting the definitions of $\mathsf W$ and $\mathsf J$.
\begin{enumerate}[label=\textup{(R\arabic*)}, leftmargin=3em]
\item If $k\in\mathsf W$, then $k\not\equiv3\pmod7$ and $k\not\equiv4\pmod5$.
\item If $k\in\mathsf J$, then $k\not\equiv3\pmod5$.
\item If $k\notin\mathsf J$, then $k\not\equiv4\pmod5$.
\item If $k\notin\mathsf W\cup\mathsf J$ or $k+1\in\mathsf W$, and $k\not\equiv18\pmod{35}$, then $k\not\equiv4\pmod7$ and $k\not\equiv2\pmod5$.
\item If $k\in\mathsf J$ or $k+1\in\mathsf W$, and $k\not\equiv34\pmod{35}$, then $5\nmid k$ and $k\not\equiv6\pmod7$.
\end{enumerate}
Indeed, the residues $25$ and $27$ are congruent to $4$ and $6$ modulo $7$ and to $0$ and $2$ modulo $5$, which gives (R1). The fourteen residues defining $\mathsf J$ are congruent to $1$, $2$ or $4$ modulo $5$, and they include all seven residues modulo $35$ that are congruent to $4$ modulo $5$; this gives (R2) and (R3). The residues $k\bmod35$ with $k\equiv4\pmod7$ or $k\equiv2\pmod5$ are $2,4,7,11,12,17,18,22,25,27,32$, all of which except $18$ lie in $\mathsf W\cup\mathsf J$; the residues with $5\mid k$ or $k\equiv6\pmod7$ are $0,5,6,10,13,15,20,25,27,30,34$, of which only $34$ lies in $\mathsf J$; and $k+1\in\mathsf W$ means $k\bmod35\in\{24,26\}$. This gives (R4) and (R5).

\smallskip\noindent\emph{Coprimality within pairs and parities.} Dominoes consist of two consecutive integers, the first of which is odd; for the blocks see Lemma~\ref{lem:blocks}(a). Hence every pair $(a,b)$ of $L(n)$ has $a$ odd, $b$ even and $\gcd(a,b)=1$, and therefore crosses $(1,2)$.

\smallskip\noindent\emph{Consecutive pairs of the ascending branch.} Call a step \emph{regular} if $k\not\equiv18,19\pmod{35}$. Before omissions, a regular step $k$ contributes $\beta_k,X_k$, where $X_k$ is empty, $\alpha_k$ or $\alpha_{k+1}$. If $X_k$ is not empty, then step $k+1$ is regular as well, because $k\in\mathsf W$, or $k\in\mathsf J$ and $k\not\equiv17\pmod{35}$, and $18\notin\mathsf J$. We claim that for any two consecutive regular steps $k$ and $k+1$ the terms $\beta_k,X_k,\beta_{k+1}$ cross consecutively. If $X_k=\alpha_k$, this holds by (S2) and (R1), and if $X_k=\alpha_{k+1}$, by (S3) and (R2). If $X_k$ is empty, then $k\notin\mathsf W\cup\mathsf J$ or $k+1\in\mathsf W$ (the case $k\equiv17\pmod{35}$ does not arise, because step $k+1$ is then not regular), so $\beta_k$ and $\beta_{k+1}$ cross by (S1) and (R4).

The smaller entries of $\beta_k,\alpha_{k+1},\beta_{k+1}$ are $6k-3<6k+1<6k+3$, so omitting the inadmissible dominoes removes a final segment of the sequence, with one exception: if $k\in\mathsf W$ and $N=6k-4$, then $\beta_k$ is omitted while $\alpha_k$ is kept. In that case $k-1\notin\mathsf W$ and $X_{k-1}$ is empty, so the branch ends with $\beta_{k-1},\alpha_k$, which cross by (S3), applied to $k-1$, and (R1).

Now consider a block $\mathcal S_A(N,s)$ with center $c=210s-105$. It replaces the contributions of the steps $35s-17$ and $35s-16$, the preceding step contributes only $\beta_{35s-18}=(c-6,c-5)$, and the following step contributes only $\beta_{35s-15}=(c+12,c+13)$, because $20\notin\mathsf W\cup\mathsf J$ modulo $35$. If the block is non-empty, then $N\ge c-1$ and all dominoes of earlier steps are admissible; and the dominoes of later steps are admissible only if $N\ge c+13$. Hence the pairs next to the block are as in Lemma~\ref{lem:blocks}(b), and all consecutive pairs of $L_A(N)$ cross.

\smallskip\noindent\emph{Consecutive pairs of the descending branch.} Call a step regular if $k\not\equiv34,0\pmod{35}$. Before omissions the regular steps contribute, in decreasing order of $k$, the sequence
\[
\dots,\ Y_k,\ \gamma_k,\ Y_{k-1},\ \gamma_{k-1},\ \dots,\ \gamma_1,
\]
where $Y_k$ is empty or $\alpha_{k+1}$. If $Y_k=\alpha_{k+1}$, then step $k+1$ is regular, because $k\not\equiv33\pmod{35}$ and $34\in\mathsf J$, and $\gamma_{k+1},\alpha_{k+1},\gamma_k$ cross consecutively by (S5) and (R3). If $Y_k$ is empty and step $k+1$ is regular, then $k=1$, or $k\in\mathsf J$, or $k+1\in\mathsf W$ (the case $k\equiv33\pmod{35}$ does not arise), and $\gamma_{k+1},\gamma_k$ cross by (S4), using (R5) when $k\ge2$. The entries decrease along the sequence, so omitting inadmissible dominoes removes an initial segment. A block $\mathcal S_B(N,s)$ with center $c=210s$ replaces the steps $35s$ and $35s-1$; it is preceded by $\gamma_{35s+1}=(c+5,c+6)$, which is admissible exactly when $N\ge c+6$, and followed by $\gamma_{35s-2}=(c-13,c-12)$, since step $35s-2$ contributes only this domino. By Lemma~\ref{lem:blocks}(c) all consecutive pairs of $L_B(N)$ cross.

\smallskip\noindent\emph{The joints.} The branch $L_B(N)$ ends with $\gamma_1=(5,6)$ and $L_A(N)$ begins with $\beta_1=(3,4)$; both are admissible, and $(5,6)$, $(7,8)$, $(3,4)$ cross consecutively. If $H=[(1,2)]$, it crosses the first pair of $L_B(N)$.

\smallskip\noindent\emph{Every label occurs exactly once.} It remains to show that the entries of $L(n)$ are the numbers $1,\dots,N$, each occurring once; then the list has length $n$. No entry exceeds $N$. We go through the admissible dominoes and show that the entries of each are accounted for exactly once.

The domino $\beta_k$ is contributed by step $k$ of the ascending branch, unless $k\equiv18,19\pmod{35}$, when it is one of the two dominoes $\beta$ of Lemma~\ref{lem:blocks}(d). The domino $\gamma_k$ is contributed by step $k$ of the descending branch, unless $k\equiv34,0\pmod{35}$, when it is one of the two dominoes $\gamma$ of Lemma~\ref{lem:blocks}(e). The domino $\alpha_1=(1,2)$ occurs in $H$ or in a block; rows A5 and B3 require $N\equiv112,114\pmod{210}$ and $N\equiv0\pmod{210}$ respectively, and for a given $N$ each applies to at most one $s$, so $(1,2)$ occurs once. The domino $\alpha_2=(7,8)$ is the middle pair and is contributed by no step: not by step $1$ of the ascending branch, because $1\notin\mathsf J$, and not by step $1$ of the descending branch, because of the condition $k\ge2$ there. By Lemma~\ref{lem:blocks}(d),(e), the dominoes $\alpha_j$ that occur in the blocks are those with $j\equiv18$ or $20\pmod{35}$ and those with $j\equiv34$ or $1\pmod{35}$, $j\ge34$. Let $j\ge3$ and $k=j-1$. If $j\in\mathsf W$, then $\alpha_j$ is contributed by step $j$ of the ascending branch; it is contributed by no other step, as all other rules require $k+1\notin\mathsf W$, and it does not occur in a block. If $j\notin\mathsf W$ and $k\in\mathsf J$, then $\alpha_j$ is contributed by step $k$ of the ascending branch, unless $k\equiv17$ or $19\pmod{35}$ (recall $18\notin\mathsf J$), when $\alpha_j$ is one of the two dominoes $\alpha$ of Lemma~\ref{lem:blocks}(d). If $j\notin\mathsf W$ and $k\notin\mathsf J$, then $\alpha_j$ is contributed by step $k$ of the descending branch, unless $k\equiv33$ or $0\pmod{35}$ (recall $34\in\mathsf J$), when $\alpha_j$ is one of the two dominoes $\alpha$ of Lemma~\ref{lem:blocks}(e).

By Lemma~\ref{lem:blocks}(d),(e), the blocks contain the entries of their admissible dominoes with the following exception: for a center $c'<N$ divisible by $11$, the numbers $c'-1,c'$ (in $\mathcal S_A$) or $c',c'+1$ (in $\mathcal S_B$) are missing. Write $c'=11^tc$ with $t\ge1$ and $11\nmid c$. Then $c$ is again an odd multiple of $105$, respectively a multiple of $210$, and $11c\le c'<N$; so the block with center $c$ is in row A8 or A9, respectively B7 or B8, and contains the chain $\mathcal A(N,c)$, respectively $\mathcal B(N,c)$, one of whose pairs is $(c',c'-1)$, respectively $(c'+1,c')$. Conversely, every chain pair arises in this way from exactly one center $c'<N$ divisible by $11$. Hence every element of $\{1,\dots,N\}$ occurs exactly once in $L(n)$.
\end{proof}

\begin{theorem}[Ladders]\label{thm:ladders}
For every $n\ge1$ the ladder $\grid 2n$ has a prime labeling.
\end{theorem}

\begin{proof}
For $n\le3$ the lists $[(1,2)]$, $[(1,2),(3,4)]$ and $[(5,6),(1,2),(3,4)]$ are valid cross lists. For $n\ge4$ use Proposition~\ref{prop:ladder-valid}. In both cases Lemma~\ref{lem:cross-to-ladder} applies.
\end{proof}

\section{Small grids}\label{sec:small}

In this section $3\le m\le n$ and $N=mn<25{,}000$. Then $m\le158$, and there are $91{,}088$ such pairs $(m,n)$. For all but two of them we find a prime labeling of $\grid mn$, or of the isomorphic grid $\grid nm$, that has a special form: the labels of each column are consecutive, and the two labels on every horizontal edge add up to a prime. Such labelings correspond to Hamiltonian paths in an auxiliary graph, and almost all of the required paths come from three simple arithmetic constructions.

\subsection{Columns in snake order}\label{sec:snake}

\begin{definition}\label{def:gamma}
For $m\ge1$ let $\Gamma_m$ be the graph with vertex set $\N$ in which two distinct vertices $u,v$ are adjacent if and only if $(u+v+1)m+1$ is prime. For a finite set $X\subseteq\N$, a \emph{Hamiltonian path} (\emph{cycle}) \emph{of $\Gamma_m$ on $X$} is a Hamiltonian path (cycle) of the subgraph of $\Gamma_m$ induced by $X$.
\end{definition}

\begin{theorem}[Snake labeling]\label{thm:snake}
Let $m,n\ge1$ and let $(v_0,\dots,v_{n-1})$ be a Hamiltonian path of $\Gamma_m$ on $\{0,\dots,n-1\}$. Put $z(i,j)=i$ if $j$ is even and $z(i,j)=m-1-i$ if $j$ is odd. Then
\[
f(i,j)=v_jm+z(i,j)+1\qquad(0\le i<m,\ 0\le j<n)
\]
is a prime labeling of $\grid mn$.
\end{theorem}

\begin{proof}
For fixed $j$ the map $i\mapsto z(i,j)$ is a permutation of $\{0,\dots,m-1\}$, and $(v_j)$ is a permutation of $\{0,\dots,n-1\}$; so $f-1$ takes every value in $\{0,\dots,mn-1\}$ exactly once. On a vertical edge, $z(i+1,j)=z(i,j)\pm1$, so the two labels are consecutive integers. On a horizontal edge between $(i,j)$ and $(i,j+1)$ we have $z(i,j)+z(i,j+1)=m-1$, hence
\[
f(i,j)+f(i,j+1)=(v_j+v_{j+1}+1)m+1=:p_j ,
\]
which is prime. Both labels are positive and smaller than $p_j$, so $\gcd(f(i,j),f(i,j+1))=\gcd(f(i,j),p_j)=1$.
\end{proof}

Since $\grid mn\cong\grid nm$, a Hamiltonian path of $\Gamma_n$ on $\{0,\dots,m-1\}$ serves equally well; we then say that the path is used for the \emph{transposed} grid.

\subsection{Three families of paths}\label{sec:shifts}

The paths that we use arise in three ways: from a Hamiltonian cycle on an interval of even length, by removing an edge (Corollary~\ref{cor:even-cycle}(a)) or a vertex (Corollary~\ref{cor:even-cycle}(b)), and from a direct construction on an interval of odd length (Lemma~\ref{lem:odd-path}).

For integers $m\ge1$, $s\ge0$, $k\ge2$ and $a,b$ we say that $\mathsf E(m;s,k;a,b)$ holds if $0\le a<b<k$, $\gcd(b-a,k)=1$, and for each $c\in\{a,b\}$:
\begin{itemize}[leftmargin=2em]
\item if $c=0$, then $(2s+2k)m+1$ is prime;
\item if $c>0$, then $(2s+2c)m+1$ and $(2s+2k+2c)m+1$ are prime.
\end{itemize}
For $k=1$ we let $\mathsf E(m;s,1;a,b)$ mean that $(2s+2)m+1$ is prime, whatever $a$ and $b$ are.

\begin{lemma}[Even cycles]\label{lem:even-cycle}
Suppose that $\mathsf E(m;s,k;a,b)$ holds with $k\ge2$. Then $\Gamma_m$ has a Hamiltonian cycle on $I=\{s,s+1,\dots,s+2k-1\}$ in which the two neighbors of $s+2k-1$ are $s+2a$ and $s+2b$.
\end{lemma}

\begin{proof}
For $c\in\{a,b\}$ define $\psi_c\colon\Z/2k\Z\to\Z/2k\Z$ by $\psi_c(y)=2c-1-y$. This is an involution without fixed points, since $2y=2c-1$ has no solution modulo $2k$. Identify $\Z/2k\Z$ with $\{0,\dots,2k-1\}$. For every $y$ the integer $y+\psi_c(y)+1$ is congruent to $2c$ modulo $2k$ and lies between $2$ and $4k-2$, so it equals $2k$ if $c=0$ and belongs to $\{2c,2c+2k\}$ if $c>0$. Consequently the number
\[
\bigl((s+y)+(s+\psi_c(y))+1\bigr)m+1
\]
is $(2s+2k)m+1$ if $c=0$, and one of $(2s+2c)m+1$, $(2s+2k+2c)m+1$ if $c>0$. In both cases it is prime by hypothesis, that is, $s+y$ and $s+\psi_c(y)$ are adjacent in $\Gamma_m$.

Let $y_0=0$ and $y_{j+1}=\psi_a(y_j)$ for even $j$, $y_{j+1}=\psi_b(y_j)$ for odd $j$. By induction,
\[
y_{2t}=2t(b-a),\qquad y_{2t+1}=2a-1-2t(b-a)\qquad\text{in }\Z/2k\Z .
\]
As $\gcd(b-a,k)=1$, the elements $y_0,y_2,\dots,y_{2k-2}$ are the $k$ even residues and $y_1,y_3,\dots,y_{2k-1}$ are the $k$ odd residues, and $y_{2k}=y_0$. Hence $(s+y_0,s+y_1,\dots,s+y_{2k-1})$ is a Hamiltonian cycle of $\Gamma_m$ on $I$. The neighbors of $y=2k-1$ in the cycle are $\psi_a(2k-1)=2a$ and $\psi_b(2k-1)=2b$.
\end{proof}

\begin{corollary}\label{cor:even-cycle}
Suppose that $\mathsf E(m;s,k;a,b)$ holds, and let $I=\{s,\dots,s+2k-1\}$.
\begin{enumerate}[label=\textup{(\alph*)}, leftmargin=2em]
\item For every $x\in I$ there is a Hamiltonian path of $\Gamma_m$ on $I$ that ends at $x$, and one that starts at $x$.
\item If $k\ge2$, there is a Hamiltonian path of $\Gamma_m$ on $I\setminus\{s+2k-1\}$ whose ends are $s+2a$ and $s+2b$.
\end{enumerate}
\end{corollary}

\begin{proof}
For $k\ge2$, remove from the cycle of Lemma~\ref{lem:even-cycle} an edge at $x$ for~(a), and the vertex $s+2k-1$ for~(b). For $k=1$ the two elements of $I$ are adjacent, because $(s+(s+1)+1)m+1=(2s+2)m+1$ is prime.
\end{proof}

For odd $n\ge3$ and $0\le c<n$ put
\[
V_n(c)=\begin{cases}(c-1)/2&\text{if $c$ is odd},\\ (n+c-1)/2&\text{if $c$ is even},\end{cases}
\]
so that $0\le V_n(c)<n$ and $2V_n(c)\equiv c-1\pmod n$. We say that $\mathsf O(m;n;a,b)$ holds if $n\ge3$ is odd, $0\le a<b<n$, $\gcd(b-a,n)=1$, and for each $c\in\{a,b\}$:
\begin{itemize}[leftmargin=2em]
\item if $c=0$, then $nm+1$ is prime;
\item if $c>0$, then $cm+1$ and $(n+c)m+1$ are prime.
\end{itemize}
For odd $m\ge3$ these conditions cannot hold: if $c=0$, then $nm+1$ is even; and if $c>0$, then one of $c$ and $n+c$ is odd, so that one of $cm+1$ and $(n+c)m+1$ is an even number greater than~$2$. Thus $\mathsf O$ is of use only for even $m$.

\begin{lemma}[Odd paths]\label{lem:odd-path}
If $\mathsf O(m;n;a,b)$ holds, then $\Gamma_m$ has a Hamiltonian path from $V_n(a)$ to $V_n(b)$ on $\{0,\dots,n-1\}$.
\end{lemma}

\begin{proof}
For $0\le j<n$ let $v_j\in\{0,\dots,n-1\}$ be defined by
\[
v_{2t}\equiv V_n(a)-t(b-a),\qquad v_{2t+1}\equiv V_n(a)+(t+1)(b-a)\pmod n .
\]
The multiples of $b-a$ that occur are those by $0,1,-1,2,-2,\dots,\frac{n-1}2,-\frac{n-1}2$, a complete system of residues modulo $n$; as $\gcd(b-a,n)=1$, the sequence $(v_0,\dots,v_{n-1})$ is a permutation of $\{0,\dots,n-1\}$. Using $2V_n(a)\equiv a-1$ we get
\[
v_{2t}+v_{2t+1}+1\equiv b,\qquad v_{2t+1}+v_{2t+2}+1\equiv a\pmod n .
\]
Since $2\le v_j+v_{j+1}+1\le2n-2$, the sum $v_j+v_{j+1}+1$ equals $n$ if the residue $c\in\{a,b\}$ is $0$ and belongs to $\{c,n+c\}$ otherwise; so consecutive elements are adjacent in $\Gamma_m$. Finally $v_0=V_n(a)$, and $2v_{n-1}\equiv(a-1)-(n-1)(b-a)\equiv b-1\equiv2V_n(b)$, whence $v_{n-1}=V_n(b)$ because $n$ is odd.
\end{proof}

\subsection{Six rules}

\begin{proposition}\label{prop:rules}
Let $m\ge1$ and $n\ge3$. If one of the following conditions holds for some integers $a,b,a',b',u,v,w$, then $\Gamma_m$ has a Hamiltonian path on $\{0,\dots,n-1\}$.
\begin{enumerate}[label=\textup{Rule \arabic*.}, leftmargin=4.2em]
\item $\mathsf E(m;0,k;a,b)$ holds for $k=\tfl{(n+1)/2}$.
\item $n$ is odd and $\mathsf O(m;n;a,b)$ holds.
\item $n$ is even, $\mathsf O(m;n-1;a,b)$ holds, and $(e+n)m+1$ is prime for $e=V_{n-1}(a)$ or for $e=V_{n-1}(b)$.
\item $n$ is odd, $\mathsf E(m;0,(n-1)/2;a,b)$ holds, $0\le u\le n-2$, and $(u+n)m+1$ is prime.
\item $n$ is even, $1\le w<n/2$, both $\mathsf E(m;0,w;a,b)$ and $\mathsf E(m;2w,n/2-w;a',b')$ hold, $0\le u<2w\le v<n$, and $(u+v+1)m+1$ is prime.
\item $n$ is odd, $w\ge1$, $w'=(n+1)/2-w\ge2$, both $\mathsf E(m;0,w;a,b)$ and $\mathsf E(m;2w,w';a',b')$ hold, $0\le u<2w$, $v\in\{2w+2a',2w+2b'\}$, and $(u+v+1)m+1$ is prime.
\end{enumerate}
\end{proposition}

\begin{proof}
Rule~1: here $k\ge2$. If $n=2k$, remove an edge from the Hamiltonian cycle of Lemma~\ref{lem:even-cycle} with $s=0$; if $n=2k-1$, use Corollary~\ref{cor:even-cycle}(b). Rule~2 is Lemma~\ref{lem:odd-path}. Rule~3: Lemma~\ref{lem:odd-path} gives a Hamiltonian path on $\{0,\dots,n-2\}$ with ends $V_{n-1}(a)$ and $V_{n-1}(b)$, and the vertex $n-1$ is adjacent to the end $e$ because $(e+(n-1)+1)m+1$ is prime. Rule~4: Corollary~\ref{cor:even-cycle}(a) gives a Hamiltonian path on $\{0,\dots,n-2\}$ that ends at $u$, and $u$ is adjacent to $n-1$. Rule~5: join a Hamiltonian path on $\{0,\dots,2w-1\}$ that ends at $u$ to a Hamiltonian path on $\{2w,\dots,n-1\}$ that starts at $v$, both from Corollary~\ref{cor:even-cycle}(a). Rule~6: join a Hamiltonian path on $\{0,\dots,2w-1\}$ that ends at $u$ to the Hamiltonian path on $\{2w,\dots,2w+2w'-2\}=\{2w,\dots,n-1\}$ of Corollary~\ref{cor:even-cycle}(b), one of whose ends is $v$.
\end{proof}

\subsection{The theorem}

\begin{theorem}[Small grids]\label{thm:small}
For all integers $3\le m\le n$ with $mn<25{,}000$ the grid $\grid mn$ has a prime labeling.
\end{theorem}

\begin{proof}
The proof is a finite verification, which we organize as follows.
\begin{itemize}[leftmargin=2em]
\item For $91{,}049$ of the $91{,}088$ pairs, one of the rules of Proposition~\ref{prop:rules} applies to $(m,n)$ or to $(n,m)$; Table~\ref{tab:small-counts} shows how many pairs are assigned to each rule. By Theorem~\ref{thm:snake} this gives a prime labeling of $\grid mn$ or of $\grid nm\cong\grid mn$.
\item For $37$ pairs, Table~\ref{tab:paths} in Appendix~\ref{app:small} lists a Hamiltonian path of $\Gamma_m$ on $\{0,\dots,n-1\}$, or of $\Gamma_n$ on $\{0,\dots,m-1\}$, and Theorem~\ref{thm:snake} applies again.
\item For the two pairs $(4,5)$ and $(11,11)$, Table~\ref{tab:grids} in Appendix~\ref{app:small} gives a prime labeling directly.
\end{itemize}
Every number whose primality is used here is at most $2mn+1\le49{,}999$.

The assignment of the pairs to the three items, and of the pairs of the first item to the rules, is the one of the formal proof (Section~\ref{sec:lean}). It is recorded in the file \file{data/small_grid_certificates.json} of the ancillary material. This file lists $2{,}590$ pairs: the $39$ pairs of the last two items, and $2{,}551$ pairs of the first item, each with a rule, an orientation and the parameters of the rule. To each of the $88{,}498$ pairs that are not listed, Rule~1 applies in the orientation $(m,n)$, and suitable parameters $a<b<k$ are found by an immediate search.

The script \file{checkers/check_small.py} constructs, for each of the $91{,}049$ pairs of the first item, the Hamiltonian path from the formulas in the proofs of Lemmas~\ref{lem:even-cycle} and~\ref{lem:odd-path}, and checks directly that it is a permutation with the required prime sums. It checks the $37$ paths of Table~\ref{tab:paths} in the same way and the two labelings of Table~\ref{tab:grids} edge by edge. This takes less than a minute. The same finite verification is part of the formal proof.
\end{proof}

\begin{table}[ht]
\centering
\caption{The number of pairs $(m,n)$ with $3\le m\le n$, $mn<25{,}000$ that are assigned to each method in the proof of Theorem~\ref{thm:small}. ``Transposed'' means that the method is applied to $\grid nm$.}
\label{tab:small-counts}
\renewcommand{\arraystretch}{1.1}
\small
\begin{tabular}{@{}lrrr@{}}
\toprule
Method & Applied to $(m,n)$ & Transposed & Pairs\\
\midrule
Rule 1 & $88{,}498$ & $55$ & $88{,}553$ \\
Rule 2 & $653$ & $27$ & $680$ \\
Rule 3 & $473$ & $20$ & $493$ \\
Rule 4 & $489$ & $6$ & $495$ \\
Rule 5 & $729$ & $5$ & $734$ \\
Rule 6 & $93$ & $1$ & $94$ \\
Explicit path (Table~\ref{tab:paths}) & $31$ & $6$ & $37$ \\
Explicit labeling (Table~\ref{tab:grids}) & $2$ & $0$ & $2$ \\
\midrule
Total & $90{,}968$ & $120$ & $91{,}088$ \\
 
\bottomrule
\end{tabular}
\end{table}

\begin{remark}\label{rem:exceptions}
Many pairs can be handled in several ways, and the numbers in Table~\ref{tab:small-counts} only describe the assignment that we use. For example, Rule~1 applies in the orientation $(m,n)$ to $88{,}707$ pairs, and in at least one of the two orientations to $89{,}920$ pairs. For the $39$ pairs of the last two lines of the table, however, none of the six rules applies, in either orientation; \file{checkers/check_small.py} confirms this by an exhaustive search over the parameters of the rules. For $(4,5)$ and $(11,11)$ no labeling of the form of Theorem~\ref{thm:snake} exists at all: in $\Gamma_4$ the vertices $1$, $3$ and $4$ each have a single neighbor in $\{0,\dots,4\}$; the subgraph of $\Gamma_5$ induced by $\{0,1,2,3\}$ has only the edges $\{0,1\}$ and $\{2,3\}$; and in the subgraph of $\Gamma_{11}$ induced by $\{0,\dots,10\}$ the vertices $8$ and $9$ are adjacent only to each other.
\end{remark}

\section{Intermediate grids}\label{sec:intermediate}

Throughout this section $3\le m\le n$ and $N=mn$. We prove the following.

\begin{theorem}[Intermediate grids]\label{thm:intermediate}
If $3\le m\le n$ and $25{,}000\le mn\le 2^{84}$, then $\grid mn$ has a prime labeling.
\end{theorem}

The proof applies Corollary~\ref{cor:flow-mod30}, whose notation we keep: masks are pairs $M=(M_3,M_5)\in\{0,1\}^2$, with $c(0,0)=8$, $c(1,0)=4$, $c(0,1)=2$, $c(1,1)=1$. The range $[25{,}000,2^{84}]$ is divided into the fifteen intervals $[\Nlo,\Nhi]$ of Table~\ref{tab:intervals}; consecutive intervals share an endpoint. On each interval the argument uses $N$ only through the inequalities $\Nlo\le N\le\Nhi$. We choose the reserves (Section~\ref{sec:t3-reserves}), construct the bijection $\sigma$ (Section~\ref{sec:t3-bijection}), and then prove the inequality~\eqref{eq:general-strip-hall} with explicit numbers $\varepsilon(A,D)$ (Sections~\ref{sec:t3-common}--\ref{sec:t3-chain}). The last part proceeds in steps: each step uses a lower bound for $|N_\sigma(T)\cap U_D|$ that is valid for all sets $T$ of at least a given density, and thereby extends the range of densities for which~\eqref{eq:general-strip-hall} is known. For every interval and every compatible pair of masks, the steps are recorded in a \emph{certificate}. Checking a certificate means evaluating finitely many explicit expressions and comparing them; the lemmas of this section show that certificates that pass these checks imply the hypotheses of Corollary~\ref{cor:flow-mod30}.

\begin{table}[ht]
\centering
\caption{The fifteen intervals and their parameters: the reserve density $\omega$; upper bounds $b_{\cQ}$ and $b_\infty$ for the number of distinct prime factors of an integer $x\le\Nhi$ in $\cQ$ and in $[1009,\infty)$, respectively; the number of cover thresholds (Section~\ref{sec:t3-cover}); the total number of steps for the nine pairs of masks; and the left-hand side of the budget inequality~\eqref{eq:t3-budget}, rounded up, which has to be at most $\omega$.}
\label{tab:intervals}
\small
\setlength{\tabcolsep}{5pt}
\begin{tabular}{@{}rrrcccccc@{}}
\toprule
 & $\Nlo$ & $\Nhi$ & $\omega$ & $b_{\cQ}$ & $b_\infty$ & thresholds & steps & budget \\
\midrule
$1$ & $25{,}000$ & $28{,}500$ & $0.0655$ & $3$ & $1$ & $14$ & $187$ & $0.064971$ \\
$2$ & $28{,}500$ & $32{,}000$ & $0.0653$ & $3$ & $1$ & $13$ & $182$ & $0.058465$ \\
$3$ & $32{,}000$ & $46{,}000$ & $0.0632$ & $3$ & $1$ & $16$ & $155$ & $0.053031$ \\
$4$ & $46{,}000$ & $75{,}000$ & $0.0608$ & $4$ & $1$ & $11$ & $127$ & $0.043633$ \\
$5$ & $75{,}000$ & $140{,}000$ & $0.0583$ & $4$ & $1$ & $11$ & $106$ & $0.039127$ \\
$6$ & $140{,}000$ & $300{,}000$ & $0.0552$ & $4$ & $1$ & $0$ & $118$ & $0.043576$ \\
$7$ & $300{,}000$ & $1{,}000{,}000$ & $0.0507$ & $4$ & $1$ & $0$ & $111$ & $0.036639$ \\
$8$ & $1{,}000{,}000$ & $2{,}100{,}000$ & $0.0486$ & $5$ & $2$ & $0$ & $111$ & $0.031935$ \\
$9$ & $2{,}100{,}000$ & $4{,}000{,}000$ & $0.0469$ & $5$ & $2$ & $0$ & $107$ & $0.029738$ \\
$10$ & $4{,}000{,}000$ & $2^{24}$ & $0.0429$ & $5$ & $2$ & $0$ & $107$ & $0.027799$ \\
$11$ & $2^{24}$ & $2^{32}$ & $0.0320$ & $7$ & $3$ & $0$ & $104$ & $0.024749$ \\
$12$ & $2^{32}$ & $2^{44}$ & $0.0232$ & $9$ & $4$ & $0$ & $103$ & $0.013208$ \\
$13$ & $2^{44}$ & $2^{60}$ & $0.0169$ & $12$ & $6$ & $0$ & $104$ & $0.010766$ \\
$14$ & $2^{60}$ & $2^{74}$ & $0.0136$ & $14$ & $7$ & $0$ & $104$ & $0.010588$ \\
$15$ & $2^{74}$ & $2^{84}$ & $0.0120$ & $16$ & $8$ & $0$ & $105$ & $0.010735$ \\
 
\bottomrule
\end{tabular}
\end{table}

\subsection{Parameters and conventions}\label{sec:t3-params}

Fix one of the intervals $[\Nlo,\Nhi]$ of Table~\ref{tab:intervals} with its parameters $\omega$, $b_{\cQ}$, $b_\infty$, and let $\Nlo\le N\le\Nhi$. We write
\[
\slo=\tfl{\sqrt{\Nlo}},\qquad h=\tfl{N/2},\qquad h_{\mathrm{lo}}=\tfl{\Nlo/2},\qquad W=\tfl{\omega h}.
\]
Since $m\le n$ we have $m\le\sqrt N$, and therefore
\begin{equation}\label{eq:t3-m}
\frac mN\le\frac1{\sqrt N}\le\frac1\slo .
\end{equation}
Let $\cQ$ be the set of the $164$ primes $q$ with $11\le q\le997$. The next prime after $997$ is $1009$, so every prime $p\ge11$ either belongs to $\cQ$ or satisfies $p\ge1009$. The parameters of Table~\ref{tab:intervals} satisfy
\begin{equation}\label{eq:t3-P}
\Nhi<1009^{\,b_\infty+1},\qquad \Nhi<\text{the product of the $b_{\cQ}+1$ smallest elements of $\cQ$},
\end{equation}
so that every positive integer $x\le\Nhi$ has at most $b_\infty$ distinct prime factors $p\ge1009$ and at most $b_{\cQ}$ distinct prime factors in $\cQ$. Moreover, in all fifteen intervals
\begin{equation}\label{eq:t3-R0}
\omega\le0.1999,\qquad \omega\slo\ge5,\qquad \omega h_{\mathrm{lo}}\ge65 .
\end{equation}
The inequalities~\eqref{eq:t3-P} and~\eqref{eq:t3-R0}, like the inequalities~\eqref{eq:t3-R1}--\eqref{eq:t3-R3} of Section~\ref{sec:t3-reserves}, concern only the parameters of the intervals. They are verified together with the certificates (Proposition~\ref{prop:t3-certificates}).

\smallskip\noindent\emph{Exact evaluation.} With three exceptions, all quantities introduced below are rational numbers given by explicit formulas; the exceptions are the numbers $\vartheta_1$, $\vartheta_2$ and $\beta$ of Section~\ref{sec:t3-reserves}, which involve logarithms. Each quantity serves only as an upper bound or only as a lower bound, and the statements below are monotone in the corresponding sense. Accordingly, the certificates are evaluated in integer arithmetic: every quantity is replaced by an integer multiple of $10^{-9}$ (of $10^{-12}$ for the moment bounds of Section~\ref{sec:t3-moments}), rounded up if it serves as an upper bound and rounded down if it serves as a lower bound. Appendix~\ref{app:intermediate} describes the conventions and lists the data.

\subsection{Reserves and prime counts}\label{sec:t3-reserves}

Let $\pi(x)$ denote the number of primes not exceeding $x$. We use two classical elementary bounds, which go back to Chebyshev~\cite{Chebyshev1852}; we include the short proofs for the convenience of the reader.

\begin{lemma}[Chebyshev bounds]\label{lem:chebyshev}
The prime counting function satisfies the following bounds.
\begin{enumerate}[label=\textup{(\alph*)}, leftmargin=2em]
\item For every integer $x\ge2$,\quad $\displaystyle\pi(x)\ \ge\ \frac{x\log2-\log(x+1)}{\log x}$.
\item For every real $x>1$,\quad $\displaystyle\pi(x)\ \le\ \frac{4x\log2}{\log x}+\sqrt x$.
\end{enumerate}
\end{lemma}

\begin{proof}
(a) Let $b=\binom{x}{\tfl{x/2}}$. This is the largest of the $x+1$ binomial coefficients $\binom xj$, which add up to $2^x$; hence $b\ge2^x/(x+1)$. By Legendre's formula the exponent of a prime $p$ in $b$ is $\sum_{j\ge1}\bigl(\tfl{x/p^j}-\tfl{\tfl{x/2}/p^j}-\tfl{\tcl{x/2}/p^j}\bigr)$. Every summand is $0$ or $1$, and it is $0$ when $p^j>x$. So the exact power of $p$ dividing $b$ is at most $x$, and only primes $p\le x$ divide $b$. Hence $2^x/(x+1)\le b\le x^{\pi(x)}$, and taking logarithms gives~(a).

(b) We first show $\prod_{p\le k}p\le4^k$ for every integer $k\ge1$, by induction on $k$. This is clear for $k\le2$, and for even $k>2$ the product is the same as for $k-1$. Let $k=2j+1\ge3$. Every prime $p$ with $j+2\le p\le2j+1$ divides $\binom{2j+1}{j}$, and $\binom{2j+1}{j}=\binom{2j+1}{j+1}\le\frac12\cdot2^{2j+1}=4^j$. With the induction hypothesis for $j+1$ we get $\prod_{p\le k}p\le4^{j+1}\cdot4^j=4^k$. Now let $x>1$. Every prime $p$ with $\sqrt x<p\le x$ satisfies $\log p>\frac12\log x$, so
\[
\bigl(\pi(x)-\pi(\sqrt x)\bigr)\tfrac12\log x\ \le\sum_{p\le x}\log p\ \le\ \tfl{x}\log4\ \le\ 2x\log2 ,
\]
and $\pi(\sqrt x)\le\sqrt x$.
\end{proof}

Define the \emph{wild} sets
\begin{align*}
\cO^{\mathrm w}&=\{q\le N: q \text{ prime},\ 32q>N\},\\
\cE^{\mathrm w}&=\{2p\le N: p \text{ prime},\ p>\sqrt N\},\qquad
\cE^{\mathrm{hi}}=\{2p\le N: p \text{ prime},\ 32p>N\}.
\end{align*}
The reserves $\cW_O$ and $\cW_E$ of Corollary~\ref{cor:flow-mod30} will be subsets of $\cO^{\mathrm w}$ and $\cE^{\mathrm w}$. Put
\begin{gather*}
\vartheta_1=\frac{\log2-\log(h_{\mathrm{lo}}+1)/h_{\mathrm{lo}}}{\log\tfl{\Nhi/2}},\qquad
\vartheta_2=\frac{2\bigl(\log2-\log(\Nlo+1)/\Nlo\bigr)}{\log\Nhi},\\
\beta=\frac{\log2}{4\log\tfl{\Nlo/32}}+\frac1{\tfl{\sqrt{8\Nlo}}} .
\end{gather*}
In each of the fifteen intervals the following three inequalities hold (Table~\ref{tab:primes}):
\begin{align}
\omega+\frac1\slo+\frac2{\Nlo-1}+\frac1{2\slo h_{\mathrm{lo}}}&\le\vartheta_1, \label{eq:t3-R1}\\
\omega+\beta&\le\vartheta_2, \label{eq:t3-R2}\\
\frac2\slo+\frac8{\Nlo-1}+\beta&\le\vartheta_1 . \label{eq:t3-R3}
\end{align}

\begin{lemma}[Reserves]\label{lem:t3-reserves}
We have $\cE^{\mathrm{hi}}\subseteq\cE^{\mathrm w}$ and
\[
65\le W\le\frac N{10},\qquad m+2\le W,\qquad W\le|\cO^{\mathrm w}|,\qquad W\le|\cE^{\mathrm w}|,\qquad m+2\le|\cE^{\mathrm{hi}}| .
\]
\end{lemma}

\begin{proof}
The inclusion holds because $N/32\ge\sqrt N$. By~\eqref{eq:t3-R0}, $W\ge\tfl{\omega h_{\mathrm{lo}}}\ge65$ and $W\le\omega N/2\le N/10$. Since $\slo\le\sqrt N$ and $m\le\sqrt N$, we have $\omega N\ge\omega\slo m\ge5m$, hence $W>\omega h-1\ge\omega(N-1)/2-1\ge\frac52m-1.1\ge m+2$.

\smallskip\noindent\emph{The set $\cE^{\mathrm w}$.} Its elements correspond to the primes $p$ with $\tfl{\sqrt N}<p\le h$, so $|\cE^{\mathrm w}|=\pi(h)-\pi(\tfl{\sqrt N})$. The function $x\mapsto\log(x+1)/x$ is decreasing for $x\ge1$ and takes the value $\log2$ at $x=1$. Hence the numerators in the definitions of $\vartheta_1$ and $\vartheta_2$ are positive, and since $h_{\mathrm{lo}}\le h\le\tfl{\Nhi/2}$, Lemma~\ref{lem:chebyshev}(a) gives
\[
\pi(h)\ \ge\ h\,\frac{\log2-\log(h+1)/h}{\log h}\ \ge\ \vartheta_1h .
\]
Among the positive integers up to $x$, only $2$ and the odd numbers from $3$ on can be prime, so $\pi(x)\le x/2+1$. Since $\slo\tfl{\sqrt N}\le N\le2h+1$ and $2h\ge N-1\ge\Nlo-1$,
\[
\pi(\tfl{\sqrt N})\ \le\ \frac{\tfl{\sqrt N}}2+1\ \le\ \frac h\slo+\frac1{2\slo}+1\ \le\ \Bigl(\frac1\slo+\frac1{2\slo h_{\mathrm{lo}}}+\frac2{\Nlo-1}\Bigr)h .
\]
By~\eqref{eq:t3-R1}, $|\cE^{\mathrm w}|\ge\omega h\ge W$.

\smallskip\noindent\emph{The set $\cO^{\mathrm w}$.} Here $|\cO^{\mathrm w}|=\pi(N)-\pi(N/32)$, and Lemma~\ref{lem:chebyshev}(a) gives, as before, $\pi(N)\ge N(\log2-\log(N+1)/N)/\!\log N\ge\vartheta_2N/2$. By Lemma~\ref{lem:chebyshev}(b) with $x=N/32$,
\begin{equation}\label{eq:t3-pi32}
\pi(N/32)\ \le\ \frac{N\log2}{8\log(N/32)}+\sqrt{\frac N{32}}\ =\ \frac N2\Bigl(\frac{\log2}{4\log(N/32)}+\frac1{\sqrt{8N}}\Bigr)\ \le\ \beta\,\frac N2 .
\end{equation}
By~\eqref{eq:t3-R2}, $|\cO^{\mathrm w}|\ge(\vartheta_2-\beta)N/2\ge\omega N/2\ge W$.

\smallskip\noindent\emph{The set $\cE^{\mathrm{hi}}$.} By~\eqref{eq:t3-pi32} and~\eqref{eq:t3-R3}, and since $N/2\le h+\frac12$ and $\beta<1$ (in fact $\beta<0.03$, because $\Nlo\ge25{,}000$),
\[
|\cE^{\mathrm{hi}}|=\pi(h)-\pi(N/32)\ \ge\ (\vartheta_1-\beta)h-\frac\beta2\ \ge\ \frac{2h}\slo+\frac{8h}{\Nlo-1}-\frac12\ \ge\ \frac{N-1}{\sqrt N}+4-\frac12\ >\ m+2 ,
\]
because $(N-1)/\sqrt N>\sqrt N-1\ge m-1$.
\end{proof}

By Lemma~\ref{lem:t3-reserves} we can fix, once and for all,
\begin{itemize}[leftmargin=2em]
\item a set $\cW_O\subseteq\cO^{\mathrm w}$ with $|\cW_O|=W$;
\item a set $\cE_{\mathrm{bd}}\subseteq\cE^{\mathrm{hi}}$ with $|\cE_{\mathrm{bd}}|=m+2$, and a set $\cW_E$ with $\cE_{\mathrm{bd}}\subseteq\cW_E\subseteq\cE^{\mathrm w}$ and $|\cW_E|=W$.
\end{itemize}
By Corollary~\ref{cor:flow-mod30}, all elements of $\cW_O\cup\cW_E$ have mask $(0,0)$; so $\cW_O$ and $\cW_E$ are reserves in the sense of Section~\ref{sec:flow-hall}, and the sets $\cO'(A)$ and $\cE'(D)$ are defined as there. No element of $\cW_E$ is divisible by $7$.

\subsection{The bijection \texorpdfstring{$\sigma$}{sigma}}\label{sec:t3-bijection}

For $x\in\N$ define the \emph{weight}
\[
\WQ(x)=\sum_{q\in\cQ,\ q\mid x}\frac1q .
\]
For a mask $D$ let $\cE'_7(D)$ be the set of multiples of $7$ in $\cE'(D)$ and $\cE'_{\bar7}(D)=\cE'(D)\setminus\cE'_7(D)$. The bijection $\sigma$ places the even labels in column-major order as shown in Figure~\ref{fig:strips}(a): one strip for each mask and, between the strips of the masks $(0,1)$ and $(0,0)$, a \emph{safe strip} carrying the labels of $\cW_E$. Within the strip of $D$, the multiples of $7$ come first. Two further precautions concern the vertices of $U$ that have neighbors in two different strips: the first and the last column of the safe strip carry labels from $\cE_{\mathrm{bd}}$, and the last columns of the strips of $(0,0)$ and $(1,0)$ carry labels of smallest weight.

\begin{lemma}[The bijection $\sigma$]\label{lem:t3-sigma}
There exist integers $0\le c_1\le c_2\le c_3\le c_4\le N$ satisfying~\eqref{eq:cut-sizes} with the following properties. For the four masks put
\[
[c_D^-,c_D^+)=[0,c_1),\ [c_2,c_3),\ [c_3,c_4),\ [c_4,N)\qquad\text{for } D=(0,1),\ (0,0),\ (1,0),\ (1,1)
\]
respectively, and $V_D=V_{[c_D^-,c_D^+)}$. Then there are integers $d_D$ with
\begin{equation}\label{eq:t3-cuts}
c_1+2m\le c_2,\qquad c_D^-+m\le d_D,\qquad d_D+2m\le c_D^+\qquad(D\in\cM),
\end{equation}
and a bijection $\sigma\colon V\to\cE_N$ such that:
\begin{enumerate}[label=\textup{($\sigma$\arabic*)}, leftmargin=2.6em]
\item $\sigma$ maps $V_{[c_1,c_2)}$ onto $\cW_E$, and it maps $V_{[c_1,c_1+m)}\cup V_{[c_2-m,c_2)}$ into $\cE_{\mathrm{bd}}$;
\item for every mask $D$, $\sigma$ maps $V_{[c_D^-,d_D)}$ onto $\cE'_7(D)$ and $V_{[d_D,c_D^+)}$ onto $\cE'_{\bar7}(D)$; in particular $\sigma(V_D)=\cE'(D)$;
\item for $D\in\{(0,0),(1,0)\}$ the set $R_D=\sigma(V_{[c_D^+-m,c_D^+)})\subseteq\cE'_{\bar7}(D)$ satisfies $\WQ(e')\le\WQ(e)$ for all $e'\in R_D$ and all $e\in\cE'_{\bar7}(D)\setminus R_D$.
\end{enumerate}
In particular $c_2+m\le c_3$ and $c_3+m\le c_4$, so the cuts $c_1,\dots,c_4$ and $\sigma$ satisfy all the requirements of Corollary~\ref{cor:flow-mod30}.
\end{lemma}

\begin{proof}
The function $c\mapsto|V_{[0,c)}|$ is non-decreasing on $\{0,\dots,N\}$, increases by at most one in each step, and takes the values $0$ and $|V|=|\cE_N|$. Since $\cE_N$ is the disjoint union of $\cW_E$ and the four sets $\cE'(D)$, there are cuts $c_1\le c_2\le c_3\le c_4$ satisfying~\eqref{eq:cut-sizes}, and for every $D$ there is $d_D\in[c_D^-,c_D^+]$ with $|V_{[c_D^-,d_D)}|=|\cE'_7(D)|$; then $|V_{[d_D,c_D^+)}|=|\cE'_{\bar7}(D)|$.

By Lemma~\ref{lem:col-slices}(b), $|V_{[a,b)}|\le\tfl{(b-a)/2}+1$. Hence $|V_{[a,b)}|\ge m+1$ implies $b-a\ge2m$, and $|V_{[a,b)}|\ge(m+3)/2$ implies $b-a\ge m$. We check the three inequalities~\eqref{eq:t3-cuts}. First, $|V_{[c_1,c_2)}|=W\ge m+2$ by Lemma~\ref{lem:t3-reserves}. Second, among any $210$ consecutive integers exactly $c(D)$ are even, have mask $D$ and are divisible by $7$, and none of these lies in $\cW_E$; thus
\[
|\cE'_7(D)|\ \ge\ \Bigl\lfloor\frac N{210}\Bigr\rfloor\ \ge\ \frac{\sqrt N+3}2\ \ge\ \frac{m+3}2,
\]
where the middle inequality holds because $N\ge25{,}000$. Third, among any $210$ consecutive integers exactly $6c(D)$ are even, have mask $D$ and are not divisible by $7$, so $|\cE'_{\bar7}(D)|\ge6c(D)\tfl{N/210}-W\mathbf 1_{D=(0,0)}$. For $D\ne(0,0)$ this is at least $6(N/210-1)\ge\sqrt N+1\ge m+1$, and for $D=(0,0)$, using $W\le N/10$, it is at least $48(N/210-1)-N/10=9N/70-48\ge m+1$.

It remains to define $\sigma$. The sets $V_{[c_1,c_1+m)}$ and $V_{[c_2-m,c_2)}$ are disjoint because $c_1+2m\le c_2$, and each has at most $\tfl{m/2}+1$ elements; so their union has at most $m+2=|\cE_{\mathrm{bd}}|$ elements, and there is a bijection $V_{[c_1,c_2)}\to\cW_E$ with~($\sigma$1). For $D\in\{(0,1),(1,1)\}$ choose arbitrary bijections as required in~($\sigma$2). For $D\in\{(0,0),(1,0)\}$ we have $d_D\le c_D^+-m$, so $z:=|V_{[c_D^+-m,c_D^+)}|\le|\cE'_{\bar7}(D)|$. Let $R_D$ consist of $z$ elements of $\cE'_{\bar7}(D)$ of smallest weight, that is, of the first $z$ elements when $\cE'_{\bar7}(D)$ is listed in order of non-decreasing weight. Map $V_{[c_D^+-m,c_D^+)}$ onto $R_D$, map $V_{[d_D,c_D^+-m)}$ onto $\cE'_{\bar7}(D)\setminus R_D$, and $V_{[c_D^-,d_D)}$ onto $\cE'_7(D)$. The last assertion of the lemma follows from~\eqref{eq:t3-cuts}.
\end{proof}

From now on $\sigma$, the cuts $c_1,\dots,c_4$, the integers $d_D$ and the sets $R_D$ are fixed as in Lemma~\ref{lem:t3-sigma}, and $U_D$ $(D\in\cM)$ are the sets of Corollary~\ref{cor:flow-mod30}:
\[
U_{(0,1)}=U_{[0,c_1)},\qquad U_{(0,0)}=U_{[c_2,c_3-m)},\qquad U_{(1,0)}=U_{[c_3,c_4-m)},\qquad U_{(1,1)}=U_{[c_4,N)} .
\]
We also need the following subsets. Let
\[
U_D^{\circ}=\{u\in U_D:\col(u)\ge d_D+m\}
\]
and define the \emph{border sets}
\begin{align*}
B_{(0,1)}&=V_{[c_1,c_1+m)}, & B_{(0,0)}&=V_{[c_2-m,c_2)}, & B_{(1,0)}&=B_{(1,1)}=\emptyset,\\
L_{(1,0)}&=V_{[c_3-m,c_3)}, & L_{(1,1)}&=V_{[c_4-m,c_4)}, & L_{(0,1)}&=L_{(0,0)}=\emptyset .
\end{align*}
For $D\in\{(1,0),(1,1)\}$ let $D^-$ denote the mask of the strip that precedes the strip of $D$, that is, $(1,0)^-=(0,0)$ and $(1,1)^-=(1,0)$. By~($\sigma$1) and~($\sigma$3),
\begin{equation}\label{eq:t3-border-labels}
\sigma(B_D)\subseteq\cE_{\mathrm{bd}}\subseteq\cE^{\mathrm{hi}},\qquad \sigma(L_D)=R_{D^-}\subseteq\cE'_{\bar7}(D^-) .
\end{equation}
If $A\perp D$ and $D\in\{(1,0),(1,1)\}$, then also $A\perp D^-$: this is clear for $D^-=(0,0)$, and $A\perp(1,1)$ forces $A=(0,0)$.

\begin{lemma}[Neighborhoods]\label{lem:t3-nbrs}
Let $D$ be a mask and $u\in U_D$.
\begin{enumerate}[label=\textup{(\alph*)}, leftmargin=2em]
\item $N_G(u)\subseteq V_D\cup B_D\cup L_D$, and at most two neighbors of $u$ lie in $B_D\cup L_D$.
\item If $u$ has a neighbor in $L_D$, then $\col(u)<c_D^-+m$.
\item If $u\in U_D^\circ$, then $u$ has no neighbor in $L_D$, and no label $\sigma(v)$ with $v\in N_G(u)$ is divisible by $7$.
\end{enumerate}
\end{lemma}

\begin{proof}
(a) By Lemma~\ref{lem:col-slices}(a), $|\col(v)-\col(u)|\le m$ for $v\in N_G(u)$. For $D=(0,1)$ we have $\col(u)<c_1$, so $\col(v)<c_1+m$ and $v\in V_{[0,c_1)}\cup V_{[c_1,c_1+m)}$. For $D=(0,0)$ we have $c_2\le\col(u)<c_3-m$, so $c_2-m\le\col(v)<c_3$. The cases $D=(1,0)$ and $D=(1,1)$ are analogous. In each case the neighbors outside $V_D$ lie on the other side of a single cut ($c_1$, $c_2$, $c_3$, $c_4$, respectively), so there are at most two of them by Lemma~\ref{lem:col-slices}(c).

(b) If $v\in L_D$, then $\col(v)<c_D^-$ and $\col(u)\le\col(v)+m$.

(c) Let $u\in U_D^\circ$ and $v\in N_G(u)$. Then $\col(v)\ge\col(u)-m\ge d_D\ge c_D^-+m$, so $v\notin L_D$, and by~(a) either $v\in V_{[d_D,c_D^+)}$ or $v\in B_D$. In the first case $7\nmid\sigma(v)$ by~($\sigma$2), in the second case by~\eqref{eq:t3-border-labels}.
\end{proof}

\subsection{Classes, scales and common factors}\label{sec:t3-common}

We call the eight sets $\cO_N(M)$ and $\cE_N(M)$ $(M\in\cM)$ of Section~\ref{sec:flow-hall} \emph{classes}; a class is \emph{odd} or \emph{even}, and it has a mask. Let $\cC$ be a class with mask $M$. A pair $(\rho,K)$ of positive real numbers is a \emph{scale} for $\cC$ if
\[
\frac{c(M)N}{30}\ \le\ \rho K .
\]
In the applications $K$ is the cardinality of a set that is somewhat smaller than $\cC$, and the factor $\rho>1$ makes up for the difference. The conditions that define $\cC$, together with divisibility by an integer $d$ coprime to $30$, single out exactly $c(M)$ residues modulo $30d$. Hence, for every scale $(\rho,K)$ of $\cC$,
\begin{equation}\label{eq:t3-crt}
|\{x\in\cC: d\mid x\}|\ \le\ \frac{c(M)N}{30d}+c(M)\ \le\ \rho K\Bigl(\frac1d+\frac{30}{\Nlo}\Bigr)\qquad(\gcd(d,30)=1).
\end{equation}
We shall use three kinds of scales. Define, for a mask $M$,
\begin{align*}
\chi(M)&=\tfrac{15}8\,\omega\,\mathbf 1_{M=(0,0)}+\frac{30}{\Nlo}, &
\chi_U(M)&=\begin{cases}\dfrac{60}{c(M)\Nlo}&\text{if } M\in\{(0,1),(1,1)\},\\[2ex]\dfrac1{c(M)}\Bigl(\dfrac{15}\slo+\dfrac{90}{\Nlo}\Bigr)&\text{if } M\in\{(0,0),(1,0)\},\end{cases}\\[1ex]
\rho(M)&=\frac1{1-\chi(M)}, & \rho_U(M)&=\frac1{1-\chi(M)-\chi_U(M)} ,
\end{align*}
and for $\rho>0$
\[
\varphi(\rho)=\rho\Bigl(\frac17+\frac{30}{\Nlo}\Bigr),\qquad
\eta(\rho)=\rho\Bigl(\frac{b_\infty}{1009}+\frac{30\,(b_{\cQ}+b_\infty)}{\Nlo}\Bigr).
\]
Since $\omega\le0.1999$ by~\eqref{eq:t3-R0}, and $\Nlo\ge25{,}000$ and $\slo\ge158$, we have $\chi(M)<0.377$ and $\chi_U(M)<0.025$. So $\chi(M)+\chi_U(M)<\frac12$ and these numbers are well defined; moreover $\rho(M)<1.61$ and $\varphi(\rho(M))<0.24$. Finally, for $D\in\{(1,0),(1,1)\}$ let
\[
\lambda(D)=\frac{\rho_U(D)}{c(D)}\Bigl(\frac{15}\slo+\frac{60}{\Nlo}\Bigr),
\]
and for every mask $D$ let
\[
\kappa(D)=1-\varphi(\rho_U(D))-\frac{\rho_U(D)}{c(D)}\Bigl(\frac{15}\slo+\frac{90}{\Nlo}\Bigr).
\]

\begin{lemma}[Scales]\label{lem:t3-scales}
Let $M$ and $D$ be masks.
\begin{enumerate}[label=\textup{(\alph*)}, leftmargin=2em]
\item $(\rho(M),|\cO'(M)|)$ is a scale for $\cO_N(M)$, and $(\rho(M),|\cE'(M)|)$ and $(\rho_U(M),|U_M|)$ are scales for $\cE_N(M)$.
\item If $(\rho,K)$ is a scale for a class $\cC$, then $|\{x\in\cC:7\mid x\}|\le\varphi(\rho)K$, and for every prime $p>N/32$ we have $|\{x\in\cC:p\mid x\}|\le62\rho K/\Nlo$.
\item $|U_D^\circ|\ge\kappa(D)\,|U_D|$.
\item If $D\in\{(1,0),(1,1)\}$, then $|\{u\in U_D:\col(u)<c_D^-+m\}|\le\lambda(D)|U_D|$ and $|R_{D^-}|\le\lambda(D)|U_D|$.
\end{enumerate}
\end{lemma}

\begin{proof}
(a) By~\eqref{eq:general-crt} and the identity that precedes it, $|\cO'(M)|\ge c(M)N/30-W\mathbf 1_{M=(0,0)}-c(M)$, and the same holds for $|\cE'(M)|$. Here $W\le\omega N/2=\frac{15}8\omega\cdot\frac{8N}{30}$ and $c(M)=\frac{c(M)N}{30}\cdot\frac{30}N$, so both cardinalities are at least $(1-\chi(M))c(M)N/30$. By~\eqref{eq:strip-deficit}, $|U_M|\ge|\cE'(M)|-\Delta_M$, where $\Delta_M=2$ if $M\in\{(0,1),(1,1)\}$ and $\Delta_M=\tfl{m/2}+3$ otherwise. In the first case $\Delta_M=\frac{c(M)N}{30}\cdot\frac{60}{c(M)N}$, and in the second case, by~\eqref{eq:t3-m},
\begin{equation}\label{eq:t3-half-column}
\Delta_M\le\frac m2+3=\frac{c(M)N}{30}\cdot\frac1{c(M)}\Bigl(\frac{15m}N+\frac{90}N\Bigr)\le\frac{c(M)N}{30}\,\chi_U(M) .
\end{equation}
Hence $|U_M|\ge(1-\chi(M)-\chi_U(M))c(M)N/30$.

(b) The first bound is~\eqref{eq:t3-crt} with $d=7$. For the second, \eqref{eq:t3-crt} with $d=p$ gives at most $\frac{c(M)N}{30}\bigl(\frac1p+\frac{30}N\bigr)<\frac{c(M)N}{30}\cdot\frac{62}N$ elements.

(c) The set $U_D\setminus U_D^\circ$ is contained in $U_{[c_D^-,d_D)}\cup U_{[d_D,d_D+m)}$. By Lemma~\ref{lem:col-slices}(b) and~($\sigma$2) it has at most $(|\cE'_7(D)|+2)+(\tfl{m/2}+1)$ elements. By~(a) and~(b), $|\cE'_7(D)|\le\varphi(\rho_U(D))|U_D|$. Moreover, for every mask $D$,
\[
\frac m2+3\ =\ \frac{c(D)N}{30}\cdot\frac1{c(D)}\Bigl(\frac{15m}N+\frac{90}N\Bigr)\ \le\ \frac{\rho_U(D)}{c(D)}\Bigl(\frac{15}\slo+\frac{90}{\Nlo}\Bigr)|U_D| ,
\]
by~\eqref{eq:t3-m} and because $(\rho_U(D),|U_D|)$ is a scale for $\cE_N(D)$.

(d) Both sets have at most $\tfl{m/2}+1$ elements by Lemma~\ref{lem:col-slices}(b), and $\frac m2+2\le\lambda(D)|U_D|$ by the computation in the proof of~(c), with $60$ in place of $90$.
\end{proof}

The next lemma is the basic estimate for common factors. It explains the role of the weight $\WQ$: the primes of $\cQ$ dividing $x$ are accounted for exactly, by $\WQ(x)$, and the larger primes by a crude bound.

\begin{lemma}[Common factors]\label{lem:t3-conflict}
Let $\cC$ be a class with mask $M$ and scale $(\rho,K)$, and let $X\subseteq\cC$. Let $x\in[1,N]$ be an integer whose parity differs from that of the elements of $\cC$ and whose mask is compatible with $M$. Assume that $7\nmid x$, or that no element of $X$ is divisible by $7$. Then
\[
|\{y\in X:\gcd(x,y)>1\}|\ \le\ \bigl(\rho\,\WQ(x)+\eta(\rho)\bigr)K .
\]
\end{lemma}

\begin{proof}
Let $y\in X$ with $\gcd(x,y)>1$, and let $p$ be a common prime factor. Then $p\ne2$ because the parities differ, $p\notin\{3,5\}$ because the masks are compatible, and $p\ne7$ by assumption. So $p\ge11$, and either $p\in\cQ$ or $p\ge1009$. By~\eqref{eq:t3-crt}, for each prime $p\ge11$ at most $\rho K(1/p+30/\Nlo)$ elements of $X$ are divisible by $p$. By~\eqref{eq:t3-P}, at most $b_{\cQ}$ primes of $\cQ$ and at most $b_\infty$ primes $p\ge1009$ divide $x$. Summing over the prime factors $p\ge11$ of $x$ gives at most
\[
\rho K\Bigl(\sum_{q\in\cQ,\ q\mid x}\frac1q+\frac{b_\infty}{1009}+\frac{30(b_{\cQ}+b_\infty)}{\Nlo}\Bigr)=\bigl(\rho\,\WQ(x)+\eta(\rho)\bigr)K
\]
such elements $y$.
\end{proof}

\subsection{Moments of the weight}\label{sec:t3-moments}

To control how often the weight is large we bound its moments over a class. Let $k\ge1$. For a tuple $\tau=(q_1,\dots,q_k)\in\cQ^k$ let $\operatorname{supp}\tau=\{q_1,\dots,q_k\}$ be the set of primes that occur in it, and put
\[
q_\tau=\prod_{i=1}^kq_i,\qquad P_\tau=\prod_{p\in\operatorname{supp}\tau}p,\qquad Q_\tau=\prod_{p\in\operatorname{supp}\tau}\tfl{\sqrt p}.
\]
Expanding the $k$th power of the sum that defines $\WQ(x)$, we obtain for every finite set $X\subseteq\N$
\begin{equation}\label{eq:t3-expand}
\sum_{x\in X}\WQ(x)^k=\sum_{\tau\in\cQ^k}\frac1{q_\tau}\,\bigl|\{x\in X:P_\tau\mid x\}\bigr| ,
\end{equation}
because $x$ is divisible by all of $q_1,\dots,q_k$ if and only if $P_\tau\mid x$. Consider the five sums
\begin{gather*}
\Lambda_{\le2}(k)=\sum_{|\operatorname{supp}\tau|\le2}\frac1{q_\tau P_\tau},\qquad
\Lambda_{\ge3}(k)=\sum_{|\operatorname{supp}\tau|\ge3}\frac1{q_\tau P_\tau},\qquad
\Lambda(k)=\Lambda_{\le2}(k)+\Lambda_{\ge3}(k),\\
\Gamma_{\le2}(k)=\sum_{|\operatorname{supp}\tau|\le2}\frac1{q_\tau},\qquad
\Theta(k)=\sum_{\tau}\frac1{q_\tau Q_\tau},
\end{gather*}
where $\tau$ ranges over $\cQ^k$. Note that $\Lambda(k)$ is the $k$th moment of $\WQ$ in the model in which the events $q\mid x$ $(q\in\cQ)$ are independent and have probability $1/q$.

\begin{lemma}[Moment table]\label{lem:t3-table}
For $k\in\{2,3,4,5,6,8\}$ the numbers $\Lambda(k)$, $\Lambda_{\le2}(k)$, $\Lambda_{\ge3}(k)$, $\Gamma_{\le2}(k)$ and $\Theta(k)$ are at most $10^{-12}$ times the corresponding entries of Table~\ref{tab:moments}.
\end{lemma}

\begin{proof}
For a finite set $\cP$ of primes, $k\ge0$ and $j\ge0$ let $\Lambda_j(\cP;k)=\sum1/(q_\tau P_\tau)$, where the sum is over the tuples $\tau\in\cP^k$ with $|\operatorname{supp}\tau|=j$; thus $\Lambda_0(\cP;k)=\mathbf 1_{k=0}$. Let $q\notin\cP$ be a prime. Classifying the tuples in $(\cP\cup\{q\})^k$ by the set of positions at which $q$ occurs, of cardinality $i\ge0$, we obtain for $j\ge1$
\begin{equation}\label{eq:t3-rec}
\Lambda_j(\cP\cup\{q\};k)=\Lambda_j(\cP;k)+\sum_{i=1}^k\binom ki\frac1{q^{\,i+1}}\,\Lambda_{j-1}(\cP;k-i) ,
\end{equation}
since the $i$ occurrences of $q$ contribute the factor $q^{i}$ to $q_\tau$ and the factor $q$ to $P_\tau$. The analogous recursions hold for the sums of $1/q_\tau$ (with $q^{-i}$ in place of $q^{-i-1}$) and for the sums of $1/(q_\tau Q_\tau)$ over all tuples (with $q^{-i}\tfl{\sqrt q}^{-1}$). Starting from $\cP=\emptyset$ and adding the $164$ primes of $\cQ$ one at a time, in decreasing order, these recursions compute all five quantities for $k\le8$, keeping track of $j\in\{0,1,2\}$ and of the sum over $j\ge3$. The entries of Table~\ref{tab:moments} were obtained in this way in integer arithmetic in units of $10^{-18}$, with every division rounded up, and the results were rounded up to multiples of $10^{-12}$. Hence they are upper bounds.
\end{proof}

\begin{table}[ht]
\centering
\caption{Upper bounds for the moment sums of Section~\ref{sec:t3-moments}, in units of $10^{-12}$.}
\label{tab:moments}
\small
\setlength{\tabcolsep}{5pt}
\begin{tabular}{@{}rrrrrr@{}}
\toprule
$k$ & $\Lambda(k)$ & $\Lambda_{\le2}(k)$ & $\Lambda_{\ge3}(k)$ & $\Gamma_{\le2}(k)$ & $\Theta(k)$ \\
\midrule
$2$ & $2{,}615{,}546{,}220$ & $2{,}615{,}546{,}220$ & $0$ & $1{,}044{,}258{,}458{,}790$ & $33{,}756{,}654{,}912$ \\
$3$ & $284{,}585{,}437$ & $266{,}263{,}095$ & $18{,}322{,}343$ & $90{,}192{,}847{,}371$ & $7{,}710{,}471{,}085$ \\
$4$ & $36{,}423{,}857$ & $30{,}238{,}219$ & $6{,}185{,}639$ & $9{,}422{,}307{,}328$ & $1{,}934{,}185{,}401$ \\
$5$ & $5{,}310{,}655$ & $3{,}721{,}962$ & $1{,}588{,}694$ & $1{,}078{,}988{,}607$ & $522{,}688{,}451$ \\
$6$ & $862{,}352$ & $487{,}914$ & $374{,}439$ & $130{,}638{,}560$ & $150{,}182{,}395$ \\
$8$ & $29{,}255$ & $9{,}635$ & $19{,}620$ & $2{,}179{,}920$ & $14{,}378{,}376$ \\
\bottomrule
\end{tabular}
\end{table}

Since each entry of the table is rounded up separately, the entries in the columns $\Lambda_{\le2}(k)$ and $\Lambda_{\ge3}(k)$ may add up to one unit more than the entry in the column $\Lambda(k)$. From now on $\Lambda(k)$, $\Lambda_{\le2}(k)$, $\Lambda_{\ge3}(k)$, $\Gamma_{\le2}(k)$, $\Theta(k)$ denote the upper bounds of Table~\ref{tab:moments}, and $k$ always ranges over $\{2,3,4,5,6,8\}$. For a class $\cC$ with mask $M$ let $g(\cC)=3^{M_3}5^{M_5}$ if $\cC$ is odd and $g(\cC)=2\cdot3^{M_3}5^{M_5}$ if $\cC$ is even, so that every element of $\cC$ is a multiple of $g(\cC)$, and define for $\rho>0$
\[
\xi_k(\cC;\rho)=\rho\,\min\Bigl\{\Lambda_{\le2}(k)+\frac{30}{\Nlo}\,\Gamma_{\le2}(k)+\frac{30}{g(\cC)\,c(M)}\,\Lambda_{\ge3}(k),\ \ \Lambda(k)+\frac{30}\slo\,\Theta(k)\Bigr\}.
\]

\begin{lemma}[Moments]\label{lem:t3-moments}
Let $\cC$ be a class with scale $(\rho,K)$ and let $X\subseteq\cC$. Then
\[
\sum_{x\in X}\WQ(x)^k\ \le\ \xi_k(\cC;\rho)\,K .
\]
\end{lemma}

\begin{proof}
We may assume $X=\cC$. Let $M$ be the mask of $\cC$, and let $\tau\in\cQ^k$. The integer $P_\tau$ is coprime to $30$. By~\eqref{eq:t3-expand} it suffices to bound $|\{x\in\cC:P_\tau\mid x\}|$, which we do in two ways.

\emph{First bound.} If $|\operatorname{supp}\tau|\le2$ we use~\eqref{eq:t3-crt}: the number is at most $\frac{c(M)N}{30P_\tau}+c(M)$. If $|\operatorname{supp}\tau|\ge3$, we use that every $x\in\cC$ is a multiple of $g(\cC)$, which is coprime to $P_\tau$; so the number is at most $N/(g(\cC)P_\tau)$. Summing over $\tau$ with the weights $1/q_\tau$ and using $c(M)N/30\le\rho K$ and $N\ge\Nlo$ gives
\begin{align*}
\sum_{x\in\cC}\WQ(x)^k&\le\frac{c(M)N}{30}\Lambda_{\le2}(k)+c(M)\,\Gamma_{\le2}(k)+\frac N{g(\cC)}\Lambda_{\ge3}(k)\\
&\le\rho K\Bigl(\Lambda_{\le2}(k)+\frac{30}{\Nlo}\Gamma_{\le2}(k)+\frac{30}{g(\cC)\,c(M)}\Lambda_{\ge3}(k)\Bigr).
\end{align*}

\emph{Second bound.} If $P_\tau>N$, no element of $\cC$ is divisible by $P_\tau$. If $P_\tau\le N$, then $1\le\sqrt{N/P_\tau}\le\sqrt N/Q_\tau$, and~\eqref{eq:t3-crt} gives at most $\frac{c(M)N}{30P_\tau}+c(M)\sqrt N/Q_\tau$. Summing over $\tau$ and using $\sqrt N\ge\slo$,
\[
\sum_{x\in\cC}\WQ(x)^k\le\frac{c(M)N}{30}\Lambda(k)+c(M)\sqrt N\,\Theta(k)\le\rho K\Bigl(\Lambda(k)+\frac{30}{\slo}\Theta(k)\Bigr).\qedhere
\]
\end{proof}

The first bound is the better one for small $N$: its error term $(30/\Nlo)\,\Gamma_{\le2}(k)$ is of order $1/N$, whereas the error term $(30/\slo)\,\Theta(k)$ of the second bound is of order $1/\sqrt N$. For large $N$ both error terms are negligible, and then the second bound is the better one when $k\ge3$, because in the first bound $\Lambda_{\ge3}(k)$ carries the factor $30/(g(\cC)\,c(M))$, which lies between $1$ and $\frac{15}4$. In the certificates of Section~\ref{sec:t3-proof} the minimum is attained by the first bound in the intervals $1$ to $10$ and, for $k\ge3$ and most classes, by the second bound in the intervals $12$ to $15$.

\subsection{Labels of large weight}\label{sec:t3-cover}

For small $N$ the moment bounds are wasteful for large values of the weight, and we count the labels of large weight directly. For $q_1<q_2$ in $\cQ$ with $q_1q_2\le\Nhi$, let $\ell(q_1,q_2)\ge2$ be the largest integer $\ell$ such that $\cQ$ has at least $\ell-2$ elements larger than $q_2$ and the product of $q_1$, $q_2$ and the $\ell-2$ smallest of them is at most $\Nhi$. If the two smallest prime factors in $\cQ$ of an integer $y\le\Nhi$ are $q_1<q_2$, then $y$ has at most $\ell(q_1,q_2)$ prime factors in $\cQ$.

Let $t\ge0.13$ be a real number. We define a finite set $\cD_t$ of integers as follows. Call a pair $q_1<q_2$ of elements of $\cQ$ \emph{active} if $q_1q_2\le\Nhi$ and
\[
\frac1{q_1}+\frac{\ell(q_1,q_2)-1}{q_2}\ \ge\ t .
\]
For an active pair let $\cD'=\{q_1q_2\}$ and, if $1/q_1+1/q_2<t$ and $\ell(q_1,q_2)\ge3$, let
\[
\cD''=\Bigl\{q_1q_2q_3:\ q_3\in\cQ,\ q_3>q_2,\ q_1q_2q_3\le\Nhi,\ \frac1{q_1}+\frac1{q_2}+\frac{\ell(q_1,q_2)-2}{q_3}\ge t\Bigr\}.
\]
The \emph{cost} of a finite set $\cD$ of integers is $\sum_{d\in\cD}(1/d+30/\Nlo)$. The active pair contributes to $\cD_t$ the set $\cD''$ if $\cD''$ is defined and has smaller cost than $\cD'$, and the set $\cD'$ otherwise. Finally, $\cD_t$ is the union of these contributions over all active pairs, and $\delta(t)$ denotes its cost. The contributions of different pairs are disjoint, so $\delta(t)$ is the sum of their costs.

\begin{lemma}[Cover]\label{lem:t3-cover}
Let $t\ge0.13$. Every integer $y\in[1,\Nhi]$ with $\WQ(y)\ge t$ is divisible by an element of $\cD_t$. Consequently, if $\cC$ is a class with scale $(\rho,K)$, then
\[
|\{y\in\cC:\WQ(y)\ge t\}|\ \le\ \rho\,\delta(t)\,K .
\]
\end{lemma}

\begin{proof}
Let $q_1<q_2<\dots<q_j$ be the prime factors of $y$ in $\cQ$. Since $1/q_1\le1/11<0.13$, we have $j\ge2$. Moreover $q_1\cdots q_j\le y\le\Nhi$, hence $j\le\ell:=\ell(q_1,q_2)$, and
\[
t\le\WQ(y)=\sum_{i=1}^j\frac1{q_i}\le\frac1{q_1}+\frac{j-1}{q_2}\le\frac1{q_1}+\frac{\ell-1}{q_2} .
\]
So the pair $(q_1,q_2)$ is active. If it contributes $\cD'$, we are done, because $q_1q_2\mid y$. Otherwise $1/q_1+1/q_2<t$, which forces $j\ge3$, and $t\le1/q_1+1/q_2+(j-2)/q_3\le1/q_1+1/q_2+(\ell-2)/q_3$ together with $q_1q_2q_3\le y\le\Nhi$ shows that $q_1q_2q_3\in\cD''\subseteq\cD_t$. The second assertion follows from the first and from~\eqref{eq:t3-crt}, applied to each $d\in\cD_t$.
\end{proof}

The conditions that define the active pairs and the sets $\cD''$ are monotone: if one of them fails for some $q_2$ (respectively $q_3$), it fails for all larger ones. This makes the computation of $\delta(t)$ fast. Cover thresholds are used in the first five intervals only; they are listed in Table~\ref{tab:cover} together with the values of $\delta(t)$.

\subsection{Three bounds for one strip}\label{sec:t3-hits}

Fix compatible masks $A\perp D$. For $T\subseteq\cO'(A)$ we consider two situations, indexed by $i\in\{1,2\}$:
\begin{align*}
T^{(1)}&=T, & U^{(1)}&=U_D^\circ;\\
T^{(2)}&=\{y\in T:7\nmid y\}, & U^{(2)}&=U_D .
\end{align*}
In both situations the prime $7$ plays no role: in the first, no label on a neighbor of a vertex of $U^{(1)}$ is divisible by $7$ (Lemma~\ref{lem:t3-nbrs}(c)), and in the second, no element of $T^{(2)}$ is. Put
\begin{align*}
\psi_X&=4\,\eta(\rho(A))+\mathbf 1_{D_3=0}\,\frac{124\,\rho(A)}{\Nlo}, &
\psi_Y&=4\,\eta(\rho_U(D))+\mathbf 1_{D_3=0}\,\frac{120\,\rho_U(D)}{c(D)\,\Nlo},
\end{align*}
and for the two situations
\begin{align*}
\kappa_1&=\kappa(D), & \psi_{Y,1}&=\psi_Y, & \xi_{k,1}&=\xi_k(\cE_N(D);\rho_U(D)),\\
\kappa_2&=1, & \psi_{Y,2}&=\psi_Y+\mathbf 1_{D_3=1}\lambda(D), & \xi_{k,2}&=\xi_{k,1}+\mathbf 1_{D_3=1}\,\frac{\lambda(D)\,\xi_k(\cE_N(D^-);\rho(D^-))}{1-\varphi(\rho(D^-))} .
\end{align*}
Recall that $D_3=0$ means $D\in\{(0,1),(0,0)\}$, the two strips adjacent to the safe strip, and $D_3=1$ means $D\in\{(1,0),(1,1)\}$, the two strips that have a predecessor $D^-$.

\begin{proposition}[Bounds X, Y and C]\label{prop:t3-hits}
Let $A\perp D$, let $i\in\{1,2\}$, let $T\subseteq\cO'(A)$, and let $a>0$ be a real number with $|T^{(i)}|\ge a\,|\cO'(A)|$.
\begin{enumerate}[leftmargin=2.4em]
\item[\textup{(X)}] If $a>\psi_X$, then for every $k$
\[
|N_\sigma(T)\cap U_D|\ \ge\ \Bigl(\kappa_i-\frac{4^k\,\xi_{k,i}\,\rho(A)^k}{(a-\psi_X)^k}\Bigr)|U_D| .
\]
\item[\textup{(Y)}] If $r>0$ and $\xi_k(\cO_N(A);\rho(A))\le a\,r^k$ for some $k$, then
\[
|N_\sigma(T)\cap U_D|\ \ge\ \bigl(\kappa_i-\psi_{Y,i}-4\rho_U(D)\,r\bigr)|U_D| .
\]
\item[\textup{(C)}] If $t\ge0.13$ and $\rho(A)\,\delta(t)<a$, then
\[
|N_\sigma(T)\cap U_D|\ \ge\ \bigl(\kappa_i-\psi_{Y,i}-4\rho_U(D)\,t\bigr)|U_D| .
\]
\end{enumerate}
\end{proposition}

\begin{proof}
Since $N_\sigma(T)\supseteq N_\sigma(T^{(i)})$ and $|U^{(i)}|\ge\kappa_i|U_D|$ by Lemma~\ref{lem:t3-scales}(c), it suffices to bound the number of vertices of $U^{(i)}$ that do not belong to $N_\sigma(T^{(i)})$. We use the scales of Lemma~\ref{lem:t3-scales}(a) and write $\rho_O=\rho(A)$, $\rho_U=\rho_U(D)$. By Lemma~\ref{lem:t3-nbrs} and~\eqref{eq:t3-border-labels}, the neighbors $v$ of a vertex $u\in U^{(i)}$ are of three types:
\begin{itemize}[leftmargin=2em]
\item $v\in V_D$, and then $\sigma(v)\in\cE'(D)$;
\item $v\in B_D$, and then $\sigma(v)=2p$ for a prime $p>N/32$; this occurs only if $D_3=0$, and for at most two neighbors of $u$;
\item $v\in L_D$, and then $\sigma(v)\in R_{D^-}$ has mask $D^-\perp A$; this occurs only if $D_3=1$, $i=2$ and $\col(u)<c_D^-+m$.
\end{itemize}
For neighbors of the first and the third type, Lemma~\ref{lem:t3-conflict} is applicable to $x=\sigma(v)$ and subsets of $T^{(i)}$, and to $x\in T^{(i)}$ and sets of such labels, by the remark on the prime $7$ made above.

\smallskip\noindent(X) Let $u\in U^{(i)}\setminus N_\sigma(T^{(i)})$. Then every $y\in T^{(i)}$ has a common factor with $\sigma(v)$ for some $v\in N_G(u)$. For $v\in V_D\cup L_D$, Lemma~\ref{lem:t3-conflict} with $\cC=\cO_N(A)$ and $X=T^{(i)}$ shows that at most $(\rho_O\WQ(\sigma(v))+\eta(\rho_O))|\cO'(A)|$ elements $y\in T^{(i)}$ have a common factor with $\sigma(v)$. For $v\in B_D$, an odd $y$ has a common factor with $\sigma(v)=2p$ only if $p\mid y$, which happens for at most $62\rho_O|\cO'(A)|/\Nlo$ elements by Lemma~\ref{lem:t3-scales}(b). As $u$ has at most four neighbors, we get
\[
a\,|\cO'(A)|\le|T^{(i)}|\le\bigl(\rho_O\,Z(u)+\psi_X\bigr)|\cO'(A)|,\qquad\text{where } Z(u)=\sum_{v\in N_G(u)\cap(V_D\cup L_D)}\WQ(\sigma(v)) .
\]
Thus $Z(u)\ge\zeta:=(a-\psi_X)/\rho_O>0$. By convexity, $Z(u)^k\le4^{k-1}\sum_v\WQ(\sigma(v))^k$, the sum being over the same at most four vertices $v$. Every $v\in V$ is adjacent to at most four vertices $u$, so by Markov's inequality
\[
\bigl|U^{(i)}\setminus N_\sigma(T^{(i)})\bigr|\ \le\ \frac1{\zeta^k}\sum_{u\in U^{(i)}}Z(u)^k\ \le\ \frac{4^k}{\zeta^k}\Bigl(\sum_{e\in\cE'(D)}\WQ(e)^k+\sum_{e\in R}\WQ(e)^k\Bigr),
\]
where $R=R_{D^-}$ if $i=2$ and $D_3=1$, and $R=\emptyset$ otherwise. By Lemma~\ref{lem:t3-moments} with the scale $(\rho_U,|U_D|)$, the first sum is at most $\xi_{k,1}|U_D|$. For the second sum, recall from~($\sigma$3) that $R_{D^-}$ consists of elements of smallest weight in $\cE'_{\bar7}(D^-)$; hence the average of $\WQ^k$ over $R_{D^-}$ does not exceed its average over $\cE'_{\bar7}(D^-)$. By Lemma~\ref{lem:t3-scales}(b) with the scale $(\rho(D^-),|\cE'(D^-)|)$ we have $|\cE'_{\bar7}(D^-)|\ge(1-\varphi(\rho(D^-)))|\cE'(D^-)|$, and by Lemma~\ref{lem:t3-moments} with the same scale and Lemma~\ref{lem:t3-scales}(d),
\[
\sum_{e\in R_{D^-}}\WQ(e)^k\ \le\ \frac{|R_{D^-}|}{|\cE'_{\bar7}(D^-)|}\sum_{e\in\cE'(D^-)}\WQ(e)^k\ \le\ \frac{\lambda(D)\,\xi_k(\cE_N(D^-);\rho(D^-))}{1-\varphi(\rho(D^-))}\,|U_D| .
\]
Altogether $|U^{(i)}\setminus N_\sigma(T^{(i)})|\le4^k\xi_{k,i}\zeta^{-k}|U_D|$, which is~(X).

\smallskip\noindent(Y) We first show that $T^{(i)}$ contains an element $y$ with $\WQ(y)\le r$. Otherwise, by Lemma~\ref{lem:t3-moments} with the scale $(\rho_O,|\cO'(A)|)$,
\[
|T^{(i)}|\,r^k<\sum_{y\in T^{(i)}}\WQ(y)^k\le\xi_k(\cO_N(A);\rho_O)\,|\cO'(A)|\le a\,r^k\,|\cO'(A)|\le|T^{(i)}|\,r^k,
\]
a contradiction; note that $T^{(i)}\ne\emptyset$ because $a>0$. Fix such a $y$. A vertex $u\in U^{(i)}$ that is not in $N_\sigma(\{y\})$ has a neighbor $v$ such that $y$ and $\sigma(v)$ have a common factor, and we count these vertices $u$ according to the type of $v$. Let $F\subseteq\cE'(D)$ be the set of labels of the vertices of $V_D$ that are adjacent to a vertex of $U^{(i)}$. By Lemma~\ref{lem:t3-conflict} with $\cC=\cE_N(D)$, $X=F$, $x=y$ and the scale $(\rho_U,|U_D|)$, at most $(\rho_U\WQ(y)+\eta(\rho_U))|U_D|$ elements of $F$ have a common factor with $y$; each of them is the label of a single vertex, which has at most four neighbors. Next, $y\le N$ is divisible by at most one prime $p>N/32$, since $(N/32)^2>N$; so at most one vertex $v\in B_D$ carries a label that is not coprime to $y$, it has at most four neighbors, and $4\le120\rho_U|U_D|/(c(D)N)$ because $(\rho_U,|U_D|)$ is a scale for $\cE_N(D)$. Finally, the vertices $u\in U^{(i)}$ that have a neighbor in $L_D$ satisfy $\col(u)<c_D^-+m$, and there are at most $\lambda(D)|U_D|$ of them by Lemma~\ref{lem:t3-scales}(d). In total,
\[
\bigl|U^{(i)}\setminus N_\sigma(\{y\})\bigr|\ \le\ \bigl(4\rho_U\,r+\psi_{Y,i}\bigr)|U_D| .
\]

\smallskip\noindent(C) By Lemma~\ref{lem:t3-cover} with the scale $(\rho_O,|\cO'(A)|)$, fewer than $a|\cO'(A)|\le|T^{(i)}|$ elements $y\in\cO'(A)$ satisfy $\WQ(y)\ge t$. So $T^{(i)}$ contains an element $y$ with $\WQ(y)<t$, and we conclude as in~(Y) with $r=t$.
\end{proof}

\subsection{Chains of levels}\label{sec:t3-chain}

A \emph{step} for the pair $(A,D)$ consists of one of the two situations $i\in\{1,2\}$ of Section~\ref{sec:t3-hits}, which we call the \emph{kind} of the step, and one of the bounds of Proposition~\ref{prop:t3-hits} together with its parameters: $\mathrm X_k$, $\mathrm Y_{k,r}$ or $\mathrm C_t$. The \emph{value} $H(a)\in[0,1]$ of a step at a level $a\in(0,1]$ is defined as follows. Put $a'=a$ if $i=1$ and $a'=a-\varphi(\rho(A))$ if $i=2$. If $a'>0$ and the hypothesis of the respective bound holds with $a'$ in place of $a$ (that is, $a'>\psi_X$, or $\xi_k(\cO_N(A);\rho(A))\le a'r^k$, or $\rho(A)\delta(t)<a'$), then $H(a)$ is the factor of $|U_D|$ on the right-hand side of that bound, evaluated at $a'$, or $0$ if this factor is negative. In all other cases $H(a)=0$.

\begin{lemma}\label{lem:t3-step}
Let $H$ be the value function of a step for the pair $(A,D)$, let $a\in(0,1]$, and let $T\subseteq\cO'(A)$ with $|T|\ge a\,|\cO'(A)|$. Then $|N_\sigma(T)\cap U_D|\ge H(a)\,|U_D|$.
\end{lemma}

\begin{proof}
We may assume $H(a)>0$. If $i=1$, then $T^{(1)}=T$ and the claim is Proposition~\ref{prop:t3-hits}. If $i=2$, then by Lemma~\ref{lem:t3-scales}(b) at most $\varphi(\rho(A))|\cO'(A)|$ elements of $\cO'(A)$ are divisible by $7$, so $|T^{(2)}|\ge a'|\cO'(A)|$ with $a'>0$, and the claim is again Proposition~\ref{prop:t3-hits}.
\end{proof}

\begin{proposition}[Chain of levels]\label{prop:t3-chain}
Let $A\perp D$, let $\varepsilon\in(0,1]$, and let $H_1,\dots,H_J$ be the value functions of a sequence of steps for $(A,D)$. Let $a_0,a_1,\dots,a_J\in(0,1]$ be real numbers with
\[
a_0\le\varepsilon,\qquad a_j\le H_j(a_{j-1})+\varepsilon\quad(1\le j\le J),\qquad a_J=1 .
\]
Then every $T\subseteq\cO'(A)$ satisfies
\begin{equation}\label{eq:t3-goal}
|N_\sigma(T)\cap U_D|\ \ge\ \Bigl(\frac{|T|}{|\cO'(A)|}-\varepsilon\Bigr)|U_D| .
\end{equation}
\end{proposition}

\begin{proof}
We show by induction on $j$ that~\eqref{eq:t3-goal} holds for all $T\subseteq\cO'(A)$ with $|T|\le a_j|\cO'(A)|$; for $j=J$ this is the assertion. For $j=0$ the right-hand side of~\eqref{eq:t3-goal} is not positive. Let $j\ge1$ and $|T|\le a_j|\cO'(A)|$. If $|T|\le a_{j-1}|\cO'(A)|$, we use the induction hypothesis. Otherwise $|T|\ge a_{j-1}|\cO'(A)|$, and Lemma~\ref{lem:t3-step} gives
\[
|N_\sigma(T)\cap U_D|\ \ge\ H_j(a_{j-1})\,|U_D|\ \ge\ (a_j-\varepsilon)\,|U_D|\ \ge\ \Bigl(\frac{|T|}{|\cO'(A)|}-\varepsilon\Bigr)|U_D| .\qedhere
\]
\end{proof}

In the certificates, $a_0=\varepsilon$ and $a_j=\min(1,H_j(a_{j-1})+\varepsilon)$, where the value $H_j(a_{j-1})$ is replaced by a lower bound that is a multiple of $10^{-9}$. The mechanism is best understood from an example; Table~\ref{tab:example} shows a complete chain of eleven steps. For small sets $T$ one uses the bound~(Y): a set of density $a$ must contain a label of weight at most $r\approx(\xi_k/a)^{1/k}$, and a single such label can be placed on all but a fraction of about $4r$ of the vertices. For large sets one uses the bound~(X): a vertex that cannot receive any label of $T$ must have neighbors whose labels have large total weight, and such vertices are rare. Steps of the second kind discard the multiples of $7$ in $T$, so they are available only at levels $a>\varphi(\rho(A))\approx\frac17$; below that level only steps of the first kind apply. Steps of the first kind lose nothing in the level, but they use only the part $U_D^\circ$ of the strip, so their value never exceeds $\kappa_1<\frac67$; hence every chain ends with steps of the second kind. The loss $\varepsilon$ is essentially the level at which the first step becomes effective.

\subsection{Proof of Theorem~\ref{thm:intermediate}}\label{sec:t3-proof}

A \emph{certificate} for an interval consists of a number $\varepsilon(A,D)\in(0,1]$ and a finite sequence of steps for each of the nine compatible pairs $(A,D)$. It is \emph{valid} if for every pair there are numbers $a_0,\dots,a_J$ as in Proposition~\ref{prop:t3-chain}, and if
\begin{multline}\label{eq:t3-budget}
\Bigl(\frac15-\omega\Bigr)\varepsilon_{00,00}+\frac15\bigl(\varepsilon_{00,10}+\varepsilon_{10,00}\bigr)
+\frac1{15}\bigl(\varepsilon_{00,01}+\varepsilon_{00,11}+\varepsilon_{10,01}+\varepsilon_{01,00}+\varepsilon_{01,10}+\varepsilon_{11,00}\bigr)\\
+\frac4\slo+\frac{104}{\Nlo}\ \le\ \omega ,
\end{multline}
where we write $\varepsilon_{A_3A_5,D_3D_5}$ for $\varepsilon(A,D)$.

\begin{proposition}\label{prop:t3-certificates}
For each of the fifteen intervals of Table~\ref{tab:intervals} there is a valid certificate, and the conditions~\eqref{eq:t3-P}, \eqref{eq:t3-R0}, \eqref{eq:t3-R1}, \eqref{eq:t3-R2} and~\eqref{eq:t3-R3} hold.
\end{proposition}

\begin{proof}
The certificates are contained in the file \file{data/intermediate_certificates.json} of the ancillary material; the numbers $\varepsilon(A,D)$ are listed in Table~\ref{tab:eps}. The fifteen certificates comprise $1{,}831$ steps. Their validity and the five conditions are verified by direct computation, as described in Section~\ref{sec:t3-params} and Appendix~\ref{app:intermediate}. This computation has been carried out by two separate implementations of the same specification: inside the kernel of Lean (Section~\ref{sec:lean}), and by the script \file{checkers/check_intermediate.py}, which uses only integer arithmetic and runs in less than a second.
\end{proof}

\begin{proof}[Proof of Theorem~\ref{thm:intermediate}]
Let $3\le m\le n$ with $25{,}000\le N=mn\le2^{84}$, and choose an interval of Table~\ref{tab:intervals} that contains $N$. We verify the hypotheses of Corollary~\ref{cor:flow-mod30} for $W=\tfl{\omega h}$. By Lemma~\ref{lem:t3-reserves}, $65\le W\le N/10$, and the sets $\cW_O$, $\cW_E$ fixed after that lemma have the required form. Lemma~\ref{lem:t3-sigma} provides the cuts and the bijection $\sigma$. By Propositions~\ref{prop:t3-certificates} and~\ref{prop:t3-chain}, the inequality~\eqref{eq:general-strip-hall} holds for all $A\perp D$ and all $T_A\subseteq\cO'(A)$, with the numbers $\varepsilon(A,D)$ of the certificate.

It remains to derive the budget inequality~\eqref{eq:budget-mod30}. For $\cP_0=\{3,5\}$ we have $\mu(A,D)=\frac15$ for the three pairs $((0,0),(0,0))$, $((0,0),(1,0))$, $((1,0),(0,0))$ and $\mu(A,D)=\frac1{15}$ for the six other compatible pairs. By~\eqref{eq:t3-R0}, $W>\omega h-1\ge\omega N/2-2$. Therefore $\widetilde\mu((0,0),(0,0))=\frac N{10}-W\le\frac N2\bigl(\frac15-\omega\bigr)+2$, and since $\varepsilon(A,D)\le1$, the inequality~\eqref{eq:t3-budget} gives
\[
\sum_{A\perp D}\varepsilon(A,D)\,\widetilde\mu(A,D)+2m+48\ \le\ \frac N2\Bigl(\omega-\frac4\slo-\frac{104}{\Nlo}\Bigr)+2+2m+48\ \le\ \frac{\omega N}2-2\ <\ W .
\]
Here the second inequality uses $\frac N2\cdot\frac4\slo\ge2m$, which holds by~\eqref{eq:t3-m}, and $\frac N2\cdot\frac{104}{\Nlo}\ge52$. Corollary~\ref{cor:flow-mod30} now shows that $\grid mn$ has a prime labeling.
\end{proof}

\begin{remark}\label{rem:t3-range}
The two ends of the range $[25{,}000,2^{84}]$ are dictated by the method. At the lower end, the budget inequality~\eqref{eq:t3-budget} is nearly tight in the first interval (Table~\ref{tab:intervals}): there the terms $4/\slo+104/\Nlo$ alone amount to $0.0295$ of the available $\omega=0.0655$, and~\eqref{eq:t3-R1} does not allow $\omega$ to be increased by more than $0.0005$. At the upper end, the lower bound of Lemma~\ref{lem:chebyshev}(a) only yields $|\cE^{\mathrm w}|\gtrsim\frac N2\cdot\frac{\log2}{\log(N/2)}$, so that the reserve density must satisfy $\omega<1/83$ at $N=2^{84}$, while the budget inequality requires $\omega>0.0107$ there. Sharper explicit estimates for $\pi(x)$, such as those of Rosser and Schoenfeld~\cite{RosserSchoenfeld1962}, would extend the range, but this is not needed: for $N\ge10^{25}$ a different argument applies (Section~\ref{sec:asymptotic}), and $10^{25}<2^{84}$.
\end{remark}

\section{Large grids}\label{sec:asymptotic}

In this section we prove the following theorem and complete the proof of Theorem~\ref{thm:main}.

\begin{theorem}[Large grids]\label{thm:asymptotic}
If $3\le m\le n$ and $mn\ge10^{25}$, then $\grid mn$ has a prime labeling.
\end{theorem}

Throughout the section $3\le m\le n$ and $N=mn\ge10^{25}$; in particular $m\le\sqrt N$ and $\log N\ge25\log10>57.56$. We apply Corollary~\ref{cor:flow-mod210}. Thus $\cP_0=\{3,5,7\}$, masks are triples $M\in\{0,1\}^3$, there are eight of them, $c(M)\le c(0)=48$, and two integers of opposite parity with compatible masks can only have common prime factors $q\ge11$.

\smallskip\noindent\emph{Outline.} The even labels of each mask $D$ are placed on a diagonal strip $V_D$ by a bijection $\sigma_D\colon V_D\to\cE'(D)$, and we have to show that $\sigma_D$ can be chosen such that~\eqref{eq:general-strip-hall} holds with $\varepsilon(A,D)=W/N$. For a single odd label $y$, the number of vertices of $U_D$ that accept $y$ is governed by the quantity $\Phi(y)=\prod_{q\mid y,\,q\ge11}(1-1/q)$: under a random bijection, a vertex accepts $y$ with probability about $\Phi(y)^4$ (Lemma~\ref{lem:t2-random}), and this is established with explicit constants by a truncated sieve (Lemma~\ref{lem:t2-sieve}). Labels with small $\Phi(y)$ are rare, because the sixteenth moment of $1/\Phi$ is bounded (Lemma~\ref{lem:t2-moment}). Consequently a set $T$ of odd labels of density $\alpha<\frac12$ contains many labels that are accepted, on average over the bijection, by more than $(\alpha-W/N)\,|U_D|$ vertices; a second-moment argument and a union bound over a geometric sequence of densities show that for a suitable bijection one of them is accepted by at least $(\alpha-W/N)\,|U_D|$ vertices, for all such $T$ simultaneously (Lemma~\ref{lem:t2-exists}). For $\alpha\ge\frac12$ one label is not enough, and we argue from the side of the vertices instead; this part is deterministic and holds for every bijection (Lemma~\ref{lem:t2-dense}).

\subsection{Reserves and strips}\label{sec:t2-reserves}

Let
\[
W=\Bigl\lfloor\frac N{30\,\tfl{\log_2N}}\Bigr\rfloor,\qquad\varepsilon=\frac WN,
\]
and define the wild sets
\[
\cO^{\mathrm w}=\{1\}\cup\{q\le N:q\text{ prime},\ 8q>N\},\qquad
\cE^{\mathrm w}=\{2p\le N:p\text{ prime},\ p>\sqrt N\}.
\]

\begin{lemma}[Reserves]\label{lem:t2-reserves}
We have
\[
\frac N{45\log N}\le W\le\frac N{40\log N},\qquad 80m+4000\le W\le\frac N{14},\qquad W\le|\cO^{\mathrm w}|,\qquad W\le|\cE^{\mathrm w}| .
\]
\end{lemma}

\begin{proof}
We shall use that $\log z\le8z^{1/8}$ for $z>0$, which follows from $\log t<t$ applied to $t=z^{1/8}$. In particular $\sqrt N\log N\le8N^{5/8}\le10^{-8}N$, since $N^{3/8}\ge10^{9}$.

Let $k=\tfl{\log_2N}$, so that $k\log2\le\log N<(k+1)\log2$. With $0.693<\log2<0.6932$ we get $30k>43.27\log N-30\ge40\log N$ and $30k\le43.3\log N$. Hence $W\le N/(30k)\le N/(40\log N)\le N/14$ and
\[
W\ \ge\ \frac N{43.3\log N}-1\ \ge\ \frac N{45\log N}\ \ge\ \frac{N^{7/8}}{360}\ \ge\ 80\sqrt N+4000\ \ge\ 80m+4000 ,
\]
where the second inequality holds because $(\frac1{43.3}-\frac1{45})N\ge\log N$, the third because $\log N\le8N^{1/8}$, and the fourth because $N^{3/8}\ge10^9$.

For the last two inequalities we use Lemma~\ref{lem:chebyshev}. Part~(a) of that lemma gives $\pi(z)\ge0.69\,z/\!\log z$ for all integers $z\ge10^{24}$, because $\log(z+1)\le0.003z$. The elements of $\cE^{\mathrm w}$ correspond to the primes $p$ with $\sqrt N<p\le N/2$. Since $\tfl{N/2}\ge(N-1)/2\ge10^{24}$ and $\sqrt N\log N\le10^{-8}N$,
\[
|\cE^{\mathrm w}|\ \ge\ \pi(\tfl{N/2})-\sqrt N\ \ge\ \frac{0.69\,(N-1)}{2\log N}-\sqrt N\ \ge\ \frac{0.3\,N}{\log N} .
\]
Since $\log(N/8)\ge\log N-2.08\ge0.963\log N$, Lemma~\ref{lem:chebyshev}(b) gives $\pi(N/8)\le\frac{N\log2}{2\log(N/8)}+\sqrt N\le\frac{0.36\,N}{\log N}+\sqrt N$, and therefore, using $\sqrt N\log N\le10^{-8}N$ once more,
\[
|\cO^{\mathrm w}|\ \ge\ \pi(N)-\pi(N/8)\ \ge\ \frac{(0.69-0.36)\,N}{\log N}-\sqrt N\ \ge\ \frac{0.3\,N}{\log N} .
\]
Finally $0.3\,N/\!\log N>N/(40\log N)\ge W$.
\end{proof}

By Lemma~\ref{lem:t2-reserves} we can fix sets $\cW_O\subseteq\cO^{\mathrm w}$ and $\cW_E\subseteq\cE^{\mathrm w}$ of cardinality $W$, and $W$ is admissible in Corollary~\ref{cor:flow-mod210}. As in Section~\ref{sec:intermediate}, we call the sixteen sets $\cO_N(M)$ and $\cE_N(M)$ $(M\in\cM)$ of Section~\ref{sec:flow-hall} \emph{classes}. For a class $\cC$ with mask $M$ we write $n_{\cC}=c(M)N/210$. If $d$ is a positive integer coprime to $210$, the elements of $\cC$ that are divisible by $d$ are the integers in $[1,N]$ in $c(M)$ residue classes modulo $210d$, so
\begin{equation}\label{eq:t2-crt}
\Bigl|\,|\{x\in\cC:d\mid x\}|-\frac{n_{\cC}}d\Bigr|\ \le\ c(M)\ \le\ 48\qquad(\gcd(d,210)=1).
\end{equation}
A \emph{reduced class} is one of the sets $\cO'(A)=\cO_N(A)\setminus\cW_O$ and $\cE'(D)=\cE_N(D)\setminus\cW_E$. A reduced class $\cC'$ differs from its class $\cC$ only if the mask is $0$, and then by $W$ elements. By~\eqref{eq:t2-crt} with $d=1$, and since $n_{\cC}\ge N/210$, and $n_{\cC}=48N/210$ and $W\le N/(40\cdot57)$ if the mask is $0$,
\begin{equation}\label{eq:t2-reduced}
\frac{n_{\cC}}{1.003}\ \le\ |\cC'|\ \le\ |\cC|\ \le\ n_{\cC}+48 .
\end{equation}

Fix an order of the eight masks and cut $V$ in the diagonal order into the consecutive strips $V_{\mathrm{safe}}=V_{\diagup}[0,W)$ and $V_D$ $(D\in\cM)$ with $|V_D|=|\cE'(D)|$, as in Corollary~\ref{cor:flow-mod210}, and let $U_D=\Int(V_D)$. By~\eqref{eq:t2-reduced} we have $|V_D|\ge N/(210\cdot1.003)\ge N/211$, and Lemma~\ref{lem:diag-slices} gives $|V_D|-4m\le|U_D|\le|V_D|+m$. Since $4m\le4\sqrt N\le10^{-6}N$, we obtain
\begin{equation}\label{eq:t2-sizes}
|V_D|\ \ge\ \frac N{211},\qquad |U_D|\ \ge\ \frac N{220},\qquad |V_D|\ \le\ 1.001\,|U_D|\qquad(D\in\cM).
\end{equation}
For a bijection $\sigma_D\colon V_D\to\cE'(D)$ and $T\subseteq\cO_N$ we write $N_{\sigma_D}(T)$ for the set of all $u\in U_D$ for which some $y\in T$ is coprime to $\sigma_D(v)$ for all $v\in N_G(u)$. This makes sense because $N_G(u)\subseteq V_D$ for $u\in U_D$, and $N_{\sigma_D}(T)=N_\sigma(T)\cap U_D$ for every bijection $\sigma\colon V\to\cE_N$ that extends $\sigma_D$.

\subsection{A truncated sieve}\label{sec:t2-sieve}

For a finite set $Q$ of primes and for a positive integer $x$ let
\[
\Phi(Q)=\prod_{q\in Q}\Bigl(1-\frac1q\Bigr),\qquad Q(x)=\{q\ge11:q\text{ prime},\ q\mid x\},\qquad\Phi(x)=\Phi(Q(x)).
\]
We also fix the following numbers, which depend only on $N$:
\[
x_N=\tfrac{11}{10}\log N+2,\qquad s_N=\tfrac13\log x_N,\qquad\gamma_N=e^{-\frac{11}{10}s_N}=x_N^{-11/30},\qquad r_N=\tfl{3s_N}+2 .
\]

\begin{lemma}\label{lem:t2-small-primes}
Let $Q$ be a finite set of primes $q\ge11$ with $\prod_{q\in Q}q\le N^4$. Then
\[
|Q|\le1.67\log N,\qquad\sum_{q\in Q}\frac1q\le s_N,\qquad\Phi(Q)\ge\gamma_N .
\]
This applies to $Q=Q(x)$ for every positive integer $x\le N^4$.
\end{lemma}

\begin{proof}
First, $11^{|Q|}\le N^4$ gives $|Q|\le4\log N/\!\log11\le1.67\log N$. Every prime $q\ge5$ is congruent to $\pm1$ modulo $6$. Hence, if $q_1<q_2<\dots$ are the elements of $Q$, then $q_i$ is at least the $i$th term of the sequence $11,13,17,19,23,25,\dots$ of all integers $b\ge11$ with $b\equiv\pm1\pmod6$, and with $J=\tcl{|Q|/2}$
\[
\sum_{q\in Q}\frac1q\ \le\ \sum_{j=1}^{J}\Bigl(\frac1{6j+5}+\frac1{6j+7}\Bigr).
\]
The function $1/z$ is convex, so $\frac1b\le\frac16\int_{b-3}^{b+3}\frac{dz}z$ for $b>3$. Therefore
\[
\sum_{j=1}^{J}\Bigl(\frac1{6j+5}+\frac1{6j+7}\Bigr)\ \le\ \frac16\Bigl(\int_8^{6J+8}\frac{dz}z+\int_{10}^{6J+10}\frac{dz}z\Bigr)\ \le\ \frac13\log\frac{6J+10}8 .
\]
Since $6J+10\le3|Q|+13\le5.01\log N+13$ and $\frac18(5.01\log N+13)<\frac{11}{10}\log N+2=x_N$, the right-hand side is less than $\frac13\log x_N=s_N$. Finally, $-\log(1-z)\le z/(1-z)\le\frac{11}{10}z$ for $0\le z\le\frac1{11}$, so $\Phi(Q)\ge\exp(-\frac{11}{10}\sum_{q\in Q}1/q)\ge\gamma_N$. The last assertion holds because $\prod_{q\in Q(x)}q\le x$.
\end{proof}

The next lemma collects the numerical inequalities that are needed for the sieve.

\begin{lemma}\label{lem:t2-numerics}
For $N\ge10^{25}$ the following inequalities hold.
\begin{enumerate}[label=\textup{(\roman*)}, leftmargin=2.4em, itemsep=5pt, topsep=5pt]
\item $2^{1-2r_N}\le0.00741\,\gamma_N$.
\item $\displaystyle96\,r_N\Bigl(\frac{1.67\,e\log N}{2r_N-1}\Bigr)^{2r_N-1}\le0.002\,\gamma_N\,\frac N{210}$.
\item $\displaystyle\frac N{40\log N}\le0.01545\,\gamma_N\,\frac{48N}{210}$.
\item $\displaystyle3\le0.001\,\gamma_N\,\frac N{211}$.
\item $2r_N-1\le2\log x_N+3\le1.67\log N$.
\end{enumerate}
\end{lemma}

\begin{proof}
Put $u=\log x_N$, so that $s_N=u/3$, $\gamma_N=e^{-11u/30}$ and $\log N=(e^u-2)/1.1$. Since $\log N\ge25\log10$, we have $u\ge u_0:=\log(27.5\log10+2)$, and $4.1793<u_0<4.1794$. By the definition of $r_N$,
\begin{equation}\label{eq:t2-r}
2u+2=6s_N+2<2r_N\le6s_N+4=2u+4 .
\end{equation}
We also note that $x_N\le1.14\log N$, because $0.04\log N\ge2$.

(i) By~\eqref{eq:t2-r}, $2^{1-2r_N}<\frac12\,2^{-6s_N}=\frac12e^{-(6\log2)s_N}$. As $6\log2-\frac{11}{10}>3.058$ and $s_N\ge u_0/3>1.393$, we get $2^{1-2r_N}/\gamma_N\le\frac12e^{-3.058\cdot1.393}<0.0071$.

(iii) and (iv). Since $x_N\le1.14\log N$ and $(\log N)^{19/30}\ge57^{19/30}>12$, we have $1/\gamma_N=x_N^{11/30}\le1.05\,(\log N)^{11/30}\le0.09\log N$. This gives~(iii), because $0.01545\cdot\frac{48}{210}\cdot40>0.14$, and~(iv), because $N/\!\log N\ge10^{23}$ and $0.09\cdot3\cdot211\cdot1000<10^5$.

(v) The first inequality is contained in~\eqref{eq:t2-r}. Since $\log z\le z/e$ for all $z>0$, we have $u\le x_N/e\le0.42\log N$, and therefore $2u+3\le0.84\log N+3\le1.67\log N$.

(ii) Let $t=2r_N-1$ and $a=1.67\,e\log N$. By~\eqref{eq:t2-r} and~(v), $2u+1<t\le2u+3\le a/e$. The function $z\mapsto(a/z)^z$ is increasing for $0<z\le a/e$; moreover $\log N<x_N/1.1$ and $2u+3\ge2u_0+3>11.35$. Hence
\[
\Bigl(\frac at\Bigr)^t\ \le\ \Bigl(\frac a{2u+3}\Bigr)^{2u+3}\ \le\ \Bigl(\frac{1.67\,e}{1.1\cdot11.35}\,x_N\Bigr)^{2u+3}\ \le\ \bigl(0.364\,e^u\bigr)^{2u+3}\ \le\ e^{(2u+3)(u-1.01)} .
\]
Since $96\,r_N=48(t+1)\le48(2u+4)$ and $48\cdot210\cdot500=5.04\cdot10^6$, inequality~(ii) follows from $F(u)\ge0$, where
\[
F(u)=\frac{e^u-2}{1.1}-(2u+3)(u-1.01)-\log(2u+4)-\frac{11}{30}u-\log(5.04\cdot10^6) .
\]
We have $F'(u)=e^u/1.1-4u-\frac{11}{30}-0.98-1/(u+2)$ and $F''(u)=e^u/1.1-4+(u+2)^{-2}$. For $u\ge4$ this gives $F''(u)>0$ and $F'(u)\ge F'(4)>49-18>0$, so $F$ is increasing on $[4,\infty)$. Finally, $(e^{u_0}-2)/1.1=25\log10>57.56$ and $u_0<4.1794$ give
\[
F(u_0)\ >\ 57.56-36.01-2.515-1.533-15.433\ >\ 2 .\qedhere
\]
\end{proof}

\begin{lemma}[Truncated sieve]\label{lem:t2-sieve}
Let $Q$ be a finite set of primes $q\ge11$ with $\prod_{q\in Q}q\le N^4$, and let $\cC'$ be a reduced class. Then
\[
\bigl|\{y\in\cC':q\nmid y\text{ for all }q\in Q\}\bigr|\ \ge\ 0.975\,\Phi(Q)\,|\cC'| .
\]
\end{lemma}

\begin{proof}
Let $\cC$ be the class of $\cC'$. Put $t=2r_N-1$, let $\cF$ be the family of all subsets $S\subseteq Q$ with $|S|\le t$, and write $d_S=\prod_{q\in S}q$. For an integer $y$ let $\nu(y)$ be the number of $q\in Q$ that divide $y$. Then
\[
\sum_{S\in\cF}(-1)^{|S|}\,\mathbf 1_{d_S\mid y}=\sum_{j=0}^{t}(-1)^j\binom{\nu(y)}j=\begin{cases}1&\text{if }\nu(y)=0,\\ (-1)^t\binom{\nu(y)-1}{t}\le0&\text{if }\nu(y)\ge1,\end{cases}
\]
because $t$ is odd. Summing over $y\in\cC$ and using~\eqref{eq:t2-crt} we obtain
\begin{equation}\label{eq:t2-bonferroni}
\bigl|\{y\in\cC:\nu(y)=0\}\bigr|\ \ge\ \sum_{S\in\cF}(-1)^{|S|}\,\bigl|\{y\in\cC:d_S\mid y\}\bigr|\ \ge\ n_{\cC}\sum_{S\in\cF}\frac{(-1)^{|S|}}{d_S}-48\,|\cF| .
\end{equation}
We estimate the two terms on the right, using Lemma~\ref{lem:t2-small-primes}.

For the first term, note that
\[
\sum_{S\subseteq Q}\frac{(-1)^{|S|}}{d_S}=\Phi(Q)\qquad\text{and}\qquad\sum_{S\subseteq Q,\,|S|=j}\frac1{d_S}\ \le\ \frac1{j!}\Bigl(\sum_{q\in Q}\frac1q\Bigr)^j\ \le\ \frac{s_N^j}{j!}\quad(j\ge0).
\]
For $j>t$ we have $j\ge2r_N>6s_N$, hence $j!\ge(j/e)^j\ge(2s_N)^j$ and $s_N^j/j!\le2^{-j}$. By Lemma~\ref{lem:t2-numerics}(i),
\[
\sum_{S\in\cF}\frac{(-1)^{|S|}}{d_S}\ \ge\ \Phi(Q)-\sum_{j\ge2r_N}2^{-j}\ =\ \Phi(Q)-2^{1-2r_N}\ \ge\ (1-0.00741)\,\Phi(Q) .
\]

For the second term, let $a'=1.67\log N\ge|Q|$. Then $|\cF|=\sum_{j=0}^t\binom{|Q|}j\le\sum_{j=0}^t(a')^j/j!$. The terms of the last sum do not decrease as $j$ increases, because $t\le a'$ by Lemma~\ref{lem:t2-numerics}(v); so $|\cF|\le(t+1)(a')^t/t!\le(t+1)(ea'/t)^t$. As $48(t+1)=96\,r_N$, Lemma~\ref{lem:t2-numerics}(ii) gives $48\,|\cF|\le0.002\,\gamma_N\,N/210\le0.002\,\Phi(Q)\,n_{\cC}$.

Thus the left-hand side of~\eqref{eq:t2-bonferroni} is at least $(1-0.00741-0.002)\,\Phi(Q)\,n_{\cC}$. If $\cC'\ne\cC$, then $n_{\cC}=48N/210$ and $|\cC\setminus\cC'|=W\le N/(40\log N)\le0.01545\,\Phi(Q)\,n_{\cC}$ by Lemma~\ref{lem:t2-numerics}(iii). In all cases
\[
\bigl|\{y\in\cC':\nu(y)=0\}\bigr|\ \ge\ 0.97514\,\Phi(Q)\,n_{\cC}\ \ge\ 0.975\,\Phi(Q)\,(n_{\cC}+48)\ \ge\ 0.975\,\Phi(Q)\,|\cC'| ,
\]
where the second inequality holds because $0.00014\,n_{\cC}\ge0.00014\,N/210>0.975\cdot48$, and the third by~\eqref{eq:t2-reduced}.
\end{proof}

\subsection{A sixteenth moment}\label{sec:t2-moment}

For a positive integer $x$ let
\[
h(x)=\Phi(x)^{-16}=\prod_{q\in Q(x)}\bigl(1+g(q)\bigr),\qquad\text{where}\quad g(q)=\Bigl(1-\frac1q\Bigr)^{-16}-1>0 .
\]

\begin{lemma}[Sixteenth moment]\label{lem:t2-moment}
For every reduced class $\cC'$ we have $\sum_{x\in\cC'}h(x)\le2.52\,|\cC'|$.
\end{lemma}

\begin{proof}
We first show that
\begin{equation}\label{eq:t2-euler}
\prod_{q\ge11}\Bigl(1+\frac{g(q)}q\Bigr)\le2.5\qquad\text{and}\qquad\prod_{q\ge11}\Bigl(1+\frac{g(q)}{\sqrt q}\Bigr)\le10^3 ,
\end{equation}
where the products are over all primes $q\ge11$. For $q\ge101$, Bernoulli's inequality gives $(1-1/q)^{16}\ge1-16/q\ge\frac{85}{101}$, hence $g(q)\le\frac{16}q\cdot\frac{101}{85}\le\frac{20}q$. Every prime $q\ge101$ is odd, and for odd $j\ge101$ we have $j^{-2}\le\frac12\bigl(\frac1{j-2}-\frac1j\bigr)$ and $j^{-3/2}\le\frac12\int_{j-2}^jz^{-3/2}\,dz$. Therefore
\[
\sum_{q\ge101}\frac{g(q)}q\le20\sum_{\substack{j\ge101\\ j\text{ odd}}}\frac1{j^2}\le\frac{10}{99},\qquad
\sum_{q\ge101}\frac{g(q)}{\sqrt q}\le20\sum_{\substack{j\ge101\\ j\text{ odd}}}\frac1{j^{3/2}}\le\frac{20}{\sqrt{99}}<2.02 .
\]
For the $21$ primes $q$ with $11\le q\le97$, the numbers $g(q)$ are rational, and a computation in exact rational arithmetic, which is repeated by the program \file{check_large.py} of Section~\ref{sec:lean-python}, gives
\[
\prod_{11\le q\le97}\Bigl(1+\frac{g(q)}q\Bigr)=2.2298\ldots<2.23,\qquad\prod_{11\le q\le97}\Bigl(1+\frac{g(q)}{\tfl{\sqrt q}}\Bigr)=24.035\ldots<26 .
\]
In the second product we have replaced $\sqrt q$ by the smaller number $\tfl{\sqrt q}$, so that all factors are rational; this can only increase the product. Since $1+z\le e^z$, the two products in~\eqref{eq:t2-euler} are at most $2.23\,e^{10/99}<2.47$ and $26\,e^{2.02}<200$.

Now let $\cC$ be the class of $\cC'$. Let $\cD$ be the set of all squarefree positive integers all of whose prime factors are at least $11$, and put $g(d)=\prod_{q\mid d}g(q)$ for $d\in\cD$. Expanding the product that defines $h$ gives $h(x)=\sum_{d\in\cD,\,d\mid x}g(d)$. By~\eqref{eq:t2-crt}, and since $48\le48\sqrt{N/d}$ for $d\le N$,
\[
\sum_{x\in\cC}h(x)=\sum_{d\in\cD,\,d\le N}g(d)\,\bigl|\{x\in\cC:d\mid x\}\bigr|\ \le\ n_{\cC}\sum_{d\in\cD}\frac{g(d)}d+48\sqrt N\sum_{d\in\cD}\frac{g(d)}{\sqrt d} .
\]
The two sums over $\cD$ are the products in~\eqref{eq:t2-euler}. Since $48\cdot10^3\sqrt N\le0.01\,N/210\le0.01\,n_{\cC}$, we obtain $\sum_{x\in\cC}h(x)\le2.51\,n_{\cC}$, and by~\eqref{eq:t2-reduced}, $\sum_{x\in\cC'}h(x)\le2.51\cdot1.003\,|\cC'|\le2.52\,|\cC'|$.
\end{proof}

\subsection{Dense sets}\label{sec:t2-dense}

\begin{lemma}[Dense sets]\label{lem:t2-dense}
Let $A\perp D$, let $\sigma_D\colon V_D\to\cE'(D)$ be an arbitrary bijection, and let $T\subseteq\cO'(A)$ with $\alpha=|T|/|\cO'(A)|\ge\frac12$. Then $|N_{\sigma_D}(T)|\ge\alpha\,|U_D|$.
\end{lemma}

\begin{proof}
Let $R=U_D\setminus N_{\sigma_D}(T)$. If $R=\emptyset$, there is nothing to prove; so let $u\in R$. Put $Q_u=\bigcup_{v\in N_G(u)}Q(\sigma_D(v))$. The product of the elements of $Q_u$ divides $\prod_{v\in N_G(u)}\sigma_D(v)\le N^4$. If $y\in\cO'(A)$ is not divisible by any $q\in Q_u$, then $y$ is coprime to $\sigma_D(v)$ for all $v\in N_G(u)$, because $y$ is odd and $A\perp D$; hence $y\notin T$, since $u\notin N_{\sigma_D}(T)$. By Lemma~\ref{lem:t2-sieve},
\[
(1-\alpha)\,|\cO'(A)|\ \ge\ 0.975\,\Phi(Q_u)\,|\cO'(A)|\ \ge\ 0.975\prod_{v\in N_G(u)}\Phi(\sigma_D(v))\cdot|\cO'(A)| .
\]
In particular $\alpha<1$, and $\prod_{v\in N_G(u)}\Phi(\sigma_D(v))^{-4}\ge\bigl(0.975/(1-\alpha)\bigr)^4$. By the inequality of the arithmetic and geometric means, applied to the at most four numbers $\Phi(\sigma_D(v))^{-16}=h(\sigma_D(v))\ge1$ and, if $u$ has fewer than four neighbors, to additional numbers equal to $1$,
\[
\Bigl(\frac{0.975}{1-\alpha}\Bigr)^4\ \le\ 1+\frac14\sum_{v\in N_G(u)}\bigl(h(\sigma_D(v))-1\bigr)\qquad(u\in R).
\]
The right-hand side is at least $1$ for every $u\in U_D$. We sum over $u\in U_D$ and use that every $v\in V_D$ has at most four neighbors, that $\sigma_D$ is a bijection onto $\cE'(D)$, Lemma~\ref{lem:t2-moment}, and~\eqref{eq:t2-sizes}:
\[
|R|\Bigl(\frac{0.975}{1-\alpha}\Bigr)^4\ \le\ |U_D|+\sum_{e\in\cE'(D)}\bigl(h(e)-1\bigr)\ \le\ |U_D|+1.52\,|V_D|\ \le\ 2.53\,|U_D| .
\]
Since $(1-\alpha)^3\le\frac18$ and $2.53<8\cdot0.975^4$, this yields $|R|\le(1-\alpha)|U_D|$, that is, $|N_{\sigma_D}(T)|\ge\alpha|U_D|$.
\end{proof}

\subsection{Random bijections}\label{sec:t2-random}

Fix a mask $D$ and let $\boldsymbol\sigma$ be a bijection $V_D\to\cE'(D)$ chosen uniformly at random. For an odd integer $y$ whose mask is compatible with $D$ let
\[
Z(y,\boldsymbol\sigma)=\bigl|N_{\boldsymbol\sigma}(\{y\})\bigr|=\bigl|\{u\in U_D:\gcd(y,\boldsymbol\sigma(v))=1\text{ for all }v\in N_G(u)\}\bigr|
\]
and $\bar Z(y)=\E\,Z(y,\boldsymbol\sigma)$. We write $(a)_b=a(a-1)\cdots(a-b+1)$.

\begin{lemma}[Mean and variance]\label{lem:t2-random}
Let $A\perp D$ and $y\in\cO'(A)$. Then
\[
\bar Z(y)\ \ge\ 0.974^4\,\Phi(y)^4\,|U_D|\qquad\text{and}\qquad\Var Z(y,\boldsymbol\sigma)\ \le\ 16\,\bar Z(y) .
\]
\end{lemma}

\begin{proof}
Let $\cE^{*}=\{e\in\cE'(D):\gcd(y,e)=1\}$, and put $K=|V_D|=|\cE'(D)|$ and $K^{*}=|\cE^{*}|$. An element of $\cE'(D)$ that is not divisible by any prime of $Q(y)$ is coprime to $y$, so Lemma~\ref{lem:t2-sieve} gives $K^{*}\ge0.975\,\Phi(y)K$. By Lemma~\ref{lem:t2-small-primes}, \eqref{eq:t2-sizes} and Lemma~\ref{lem:t2-numerics}(iv), $0.001\,\Phi(y)K\ge0.001\,\gamma_NN/211\ge3$, so that $K^{*}-3\ge0.974\,\Phi(y)K$.

For $u\in U_D$ let $I_u$ be the indicator of the event that $\boldsymbol\sigma(v)\in\cE^{*}$ for all $v\in N_G(u)$, so that $Z(y,\boldsymbol\sigma)=\sum_{u\in U_D}I_u$. If $u$ has $b\le4$ neighbors, then
\[
\E\,I_u=\frac{(K^{*})_b}{(K)_b}\ \ge\ \frac{(K^{*})_4}{(K)_4}\ \ge\ \Bigl(\frac{K^{*}-3}K\Bigr)^4\ \ge\ 0.974^4\,\Phi(y)^4 ,
\]
and the first assertion follows by summing over $u$.

For the variance, let $u_1,u_2\in U_D$ have $b_1$ and $b_2$ neighbors. If $N_G(u_1)\cap N_G(u_2)=\emptyset$, then
\[
\E\,I_{u_1}I_{u_2}=\frac{(K^{*})_{b_1+b_2}}{(K)_{b_1+b_2}}=\frac{(K^{*})_{b_1}}{(K)_{b_1}}\prod_{j=0}^{b_2-1}\frac{K^{*}-b_1-j}{K-b_1-j}\ \le\ \frac{(K^{*})_{b_1}}{(K)_{b_1}}\cdot\frac{(K^{*})_{b_2}}{(K)_{b_2}}=\E\,I_{u_1}\,\E\,I_{u_2} ,
\]
because $K^{*}\le K$; so the covariance of $I_{u_1}$ and $I_{u_2}$ is at most $0$. If the two neighborhoods intersect, the covariance is at most $\E\,I_{u_1}I_{u_2}\le\E\,I_{u_1}$, and by~\eqref{eq:two-hop} this happens for at most $16$ vertices $u_2$ for each $u_1$. Hence $\Var Z(y,\boldsymbol\sigma)\le16\sum_{u_1\in U_D}\E\,I_{u_1}=16\,\bar Z(y)$.
\end{proof}

\begin{lemma}[Existence of a good bijection]\label{lem:t2-exists}
For every mask $D$ there is a bijection ${\sigma_D\colon V_D\to\cE'(D)}$ such that for all $A\perp D$ and all $T\subseteq\cO'(A)$
\begin{equation}\label{eq:t2-goal}
|N_{\sigma_D}(T)|\ \ge\ \Bigl(\frac{|T|}{|\cO'(A)|}-\varepsilon\Bigr)|U_D| .
\end{equation}
\end{lemma}

\begin{proof}
Recall that $\varepsilon=W/N$, so $\frac1{45\log N}\le\varepsilon<1$ by Lemma~\ref{lem:t2-reserves}. Let $J\ge0$ be the largest integer with $\varepsilon<(\frac9{10})^J$, and let
\[
\cL=\bigl\{\tfrac12\varepsilon\bigr\}\cup\bigl\{\tfrac12(\tfrac9{10})^j:0\le j\le J\bigr\}.
\]
Since $(\frac{100}{81})^J=(\frac9{10})^{-2J}<\varepsilon^{-2}$,
\begin{equation}\label{eq:t2-net}
\sum_{t\in\cL}\frac1{t^2}=\frac4{\varepsilon^2}+4\sum_{j=0}^J\Bigl(\frac{100}{81}\Bigr)^j\ \le\ \frac4{\varepsilon^2}+4\cdot\frac{100}{19}\Bigl(\frac{100}{81}\Bigr)^J\ \le\ \frac{26}{\varepsilon^2} .
\end{equation}
For $A\perp D$, $t\in\cL$ and a bijection $\sigma_D$, call $y\in\cO'(A)$ \emph{$t$-bad} for $\sigma_D$ if $\bar Z(y)\ge\frac{10}9t|U_D|$ and $Z(y,\sigma_D)<\frac9{10}\bar Z(y)$. Let $\cB(A,t)$ be the set of all bijections $\sigma_D$ for which more than $\frac t{100}|\cO'(A)|$ elements of $\cO'(A)$ are $t$-bad.

\smallskip\noindent\emph{Step 1: some bijection lies in no set $\cB(A,t)$.} Let $y\in\cO'(A)$ with $\bar Z(y)\ge\frac{10}9t|U_D|$. By Chebyshev's inequality and Lemma~\ref{lem:t2-random}, the probability that $y$ is $t$-bad for the random bijection $\boldsymbol\sigma$ is at most
\[
\frac{\Var Z(y,\boldsymbol\sigma)}{(\bar Z(y)/10)^2}\ \le\ \frac{1600}{\bar Z(y)}\ \le\ \frac{1440}{t\,|U_D|} .
\]
So the expected number of $t$-bad elements of $\cO'(A)$ is at most $1440\,|\cO'(A)|/(t|U_D|)$, and by Markov's inequality $\Prob(\boldsymbol\sigma\in\cB(A,t))\le144{,}000/(t^2|U_D|)$. There are at most eight masks $A$, so by~\eqref{eq:t2-net} and~\eqref{eq:t2-sizes} the probability that $\boldsymbol\sigma$ lies in some $\cB(A,t)$ is at most
\[
8\cdot\frac{144{,}000}{|U_D|}\cdot\frac{26}{\varepsilon^2}\ \le\ \frac{3\cdot10^7\cdot220\cdot(45\log N)^2}N\ <\ \frac{10^{15}\,N^{1/4}}N\ <\ 1 ,
\]
where we used $(\log N)^2\le64N^{1/4}$, which is the square of the inequality at the beginning of the proof of Lemma~\ref{lem:t2-reserves}, and $N^{3/4}>10^{15}$. Fix a bijection $\sigma_D$ that lies in no $\cB(A,t)$.

\smallskip\noindent\emph{Step 2: $\sigma_D$ satisfies~\eqref{eq:t2-goal}.} Let $A\perp D$, $T\subseteq\cO'(A)$ and $\alpha=|T|/|\cO'(A)|$. If $\alpha\le\varepsilon$ there is nothing to prove, and if $\alpha\ge\frac12$ the claim follows from Lemma~\ref{lem:t2-dense}. Let $\varepsilon<\alpha<\frac12$. We choose $t\in\cL$ with
\begin{equation}\label{eq:t2-choice}
\alpha-\varepsilon\le t\qquad\text{and}\qquad\alpha>\tfrac45t .
\end{equation}
If $\alpha-\varepsilon\le\frac12\varepsilon$, take $t=\frac12\varepsilon$; then $\alpha>\varepsilon=2t$. Otherwise let $j\in\{0,\dots,J\}$ be the largest index with $\alpha-\varepsilon\le\frac12(\frac9{10})^j$ and take $t=\frac12(\frac9{10})^j$. Then $\frac9{10}t<\alpha-\varepsilon$: for $j<J$ this holds by the maximality of $j$, and for $j=J$ because $\frac9{10}t=\frac12(\frac9{10})^{J+1}\le\frac12\varepsilon$ by the maximality of $J$. In both cases~\eqref{eq:t2-choice} holds.

Suppose that~\eqref{eq:t2-goal} fails, so that $|N_{\sigma_D}(T)|<(\alpha-\varepsilon)|U_D|\le t|U_D|$. Let $T_{\mathrm{hi}}$ be the set of all ${y\in T}$ with $\bar Z(y)\ge\frac{10}9t|U_D|$, and let $T_{\mathrm{lo}}=T\setminus T_{\mathrm{hi}}$. Every $y\in T_{\mathrm{hi}}$ satisfies $Z(y,\sigma_D)\le|N_{\sigma_D}(T)|<t|U_D|\le\frac9{10}\bar Z(y)$, so it is $t$-bad for $\sigma_D$; as $\sigma_D\notin\cB(A,t)$, we get $|T_{\mathrm{hi}}|\le\frac t{100}|\cO'(A)|$. Every $y\in T_{\mathrm{lo}}$ satisfies $0.974^4\,\Phi(y)^4<\frac{10}9t$ by Lemma~\ref{lem:t2-random}, that is, $h(y)=\Phi(y)^{-16}>0.974^{16}(\frac9{10})^4t^{-4}$. By Lemma~\ref{lem:t2-moment} and $t\le\frac12$,
\[
|T_{\mathrm{lo}}|\ \le\ \frac{2.52\,(10/9)^4\,t^4}{0.974^{16}}\,|\cO'(A)|\ \le\ \frac{2.52\,(10/9)^4}{8\cdot0.974^{16}}\,t\,|\cO'(A)|\ <\ 0.74\,t\,|\cO'(A)| .
\]
Thus $|T|=|T_{\mathrm{lo}}|+|T_{\mathrm{hi}}|<\frac34t\,|\cO'(A)|<\alpha|\cO'(A)|=|T|$ by~\eqref{eq:t2-choice}, a contradiction.
\end{proof}

\subsection{Proof of Theorems~\ref{thm:asymptotic} and~\ref{thm:main}}\label{sec:t2-proof}

\begin{proof}[Proof of Theorem~\ref{thm:asymptotic}]
By Lemma~\ref{lem:t2-reserves}, the integer $W$ and the sets $\cW_O$, $\cW_E$ chosen in Section~\ref{sec:t2-reserves} satisfy the hypotheses of Corollary~\ref{cor:flow-mod210}. Let $\sigma\colon V\to\cE_N$ be the bijection that maps $V_{\mathrm{safe}}$ onto $\cW_E$ in an arbitrary way and agrees on each strip $V_D$ with the bijection $\sigma_D$ of Lemma~\ref{lem:t2-exists}. Since $N_\sigma(T)\cap U_D=N_{\sigma_D}(T)$, the inequality~\eqref{eq:general-strip-hall} holds with $\varepsilon(A,D)=W/N$ for all $A\perp D$ and all $T_A\subseteq\cO'(A)$, and Corollary~\ref{cor:flow-mod210} shows that $\grid mn$ has a prime labeling.
\end{proof}

\begin{proof}[Proof of Theorem~\ref{thm:main}]
The map $(i,j)\mapsto(j,i)$ is an isomorphism between $\grid mn$ and $\grid nm$, so we may assume $m\le n$. For $m=1$ the labeling $f(0,j)=j+1$ is prime, because consecutive integers are coprime. For $m=2$ the claim is Theorem~\ref{thm:ladders}. For $3\le m\le n$ it follows from Theorem~\ref{thm:small} if $mn<25{,}000$, from Theorem~\ref{thm:intermediate} if $25{,}000\le mn\le2^{84}$, and from Theorem~\ref{thm:asymptotic} if $mn\ge10^{25}$. These cases cover all pairs, since $10^{25}<2^{84}$.
\end{proof}

\begin{remark}\label{rem:t2-threshold}
Most steps of the proof of Theorem~\ref{thm:asymptotic} use much less than the hypothesis $N\ge10^{25}$, but Lemma~\ref{lem:t2-numerics} leaves little room: for $N=10^{23}$ the bound $\frac12e^{-(6\log2-11/10)s_N}$ on which the proof of~(i) rests is larger than $0.00741$, and inequality~(ii), which bounds the number of terms of the truncated sieve, is false. A substantially smaller threshold would therefore require other constants in Lemmas~\ref{lem:t2-sieve} and~\ref{lem:t2-moment}. Since Theorem~\ref{thm:intermediate} covers all $N$ with $25{,}000\le N\le2^{84}$, and $2^{84}>10^{25}$, there was no reason to look for them.
\end{remark}

\section{The formal proof}\label{sec:lean}

The proof of Theorem~\ref{thm:main} has been formalized in Lean~4~\cite{deMouraUllrich2021} on the basis of the library Mathlib~\cite{Mathlib2020}. In this section we say precisely what has been verified, how the formal proof is related to the text, and how the verification can be repeated. The files are contained in the directory \file{lean/} of the ancillary material that accompanies the arXiv version of this paper.

\subsection{The statement}\label{sec:lean-statement}

The formal statement is the content of the file \file{OMAStatements/S_grid_prime_labeling.lean}. Apart from comments and the command \lean{import Mathlib}, this file consists of the following definition and theorem, which belong to the namespace \lean{OMA.S\_grid\_prime\_labeling} (we have changed only the line breaks).

{\small
\begin{verbatim}
def gridAdj (m n : ℕ) (p q : Fin m × Fin n) : Prop :=
  (p.1 = q.1 ∧ ((p.2 : ℕ) + 1 = (q.2 : ℕ) ∨ (q.2 : ℕ) + 1 = (p.2 : ℕ))) ∨
    (p.2 = q.2 ∧ ((p.1 : ℕ) + 1 = (q.1 : ℕ) ∨ (q.1 : ℕ) + 1 = (p.1 : ℕ)))

theorem main :
    ∀ m n : ℕ, ∃ f : Fin m × Fin n ≃ Fin (m * n),
      ∀ p q : Fin m × Fin n, gridAdj m n p q →
        Nat.Coprime ((f p : ℕ) + 1) ((f q : ℕ) + 1) := by
  sorry
\end{verbatim}
}

\noindent Here \lean{Fin k} is the type of the natural numbers smaller than $k$, so that \lean{Fin m × Fin n} is the vertex set $V_{m,n}$ of $\grid mn$, and \lean{gridAdj m n p q} expresses that the vertices $p$ and $q$ are adjacent. The symbol \lean{≃} denotes a bijection, given as a map together with a two-sided inverse. The label of the vertex $p$ is $f(p)+1\in\{1,\dots,mn\}$. Hence \lean{main} is the assertion of Theorem~\ref{thm:main}, together with the trivial cases $m=0$ and $n=0$, in which the grid has no vertices. Besides \lean{gridAdj}, the statement involves only notions of Lean's core library and of Mathlib (\lean{Fin}, \lean{Equiv} and \lean{Nat.Coprime}), so that it is easy to convince oneself that it says what it should.

In the statement file the theorem carries the placeholder proof \lean{sorry}; this file only fixes the statement. The statement file was not written by the author: it was published on 28~November 2026 in a public collection of formal statements of open problems, and it is reproduced in the ancillary material without any change (see the file \file{lean/NOTICE}). The proof is contained in the file \file{GridPrimeLabeling.lean}, which imports the statement file and ends with a declaration of the form
{\small
\begin{verbatim}
theorem OMA.solution : type_of% @OMA.S_grid_prime_labeling.main := ...
\end{verbatim}
}
\noindent The type of \lean{OMA.solution} is thus, by construction, the type of \lean{main}.

\subsection{What has been checked}\label{sec:lean-checked}

The files were checked with Lean~\LeanVersion{} and Mathlib at the commit \lean{\MathlibRevShort} (see Section~\ref{sec:lean-repro} for the full identifier). A third file, \file{Check.lean}, imports the proof and verifies the following.
\begin{enumerate}[label=\textup{(\arabic*)}, leftmargin=2.4em]
\item The theorem \lean{OMA.solution} has the type of \lean{main}, with all names resolved from the root namespace. This excludes the possibility that the proof file replaces the statement by a declaration of its own.
\item The theorem \lean{OMA.solution} proves the statement displayed above with \lean{gridAdj~m~n~p~q} replaced by its definition, so that the statement is checked in a form that refers to no file of the project.
\item The command \lean{\#print axioms OMA.solution} produces the output
{\small
\begin{verbatim}
'OMA.solution' depends on axioms: [propext, Classical.choice, Quot.sound]
\end{verbatim}
}
\end{enumerate}
The three axioms in~(3) are propositional extensionality, the axiom of choice and the soundness of quotients; they are the standard axioms of classical reasoning in Lean, on which most of Mathlib depends. The list shows in particular that the proof is complete: a proof that used \lean{sorry}, directly or through the placeholder in the statement file, would depend on the axiom \lean{sorryAx}. It also shows that the proof does not depend on \lean{Lean.ofReduceBool} or \lean{Lean.trustCompiler}, the axioms through which the result of a compiled program can enter a Lean proof.

The last point concerns the finite verifications. In the formal proof they are instances of the tactic \lean{decide +kernel}, which proves a decidable proposition by letting the kernel evaluate its decision procedure to \lean{true}; the proof file contains \DecideKernelCount{} of them. They include the verification of the $91{,}088$ small grids (Theorem~\ref{thm:small}), which is split into $31$ evaluations according to the value of $m$ and rests on a table of primes not exceeding $52{,}001$, every entry of which is certified to be prime in the same way; the fifteen evaluations that check the certificates of Proposition~\ref{prop:t3-certificates}, together with the moment table of Lemma~\ref{lem:t3-table} and the list of the primes between $11$ and $997$; the facts about residues modulo $35$ that are used for ladders; and a few numerical inequalities of Section~\ref{sec:asymptotic}. All these computations are therefore performed by the kernel itself, with its built-in arithmetic for natural numbers. To accept the theorem one has to trust the Lean kernel, and one has to read the statement of Section~\ref{sec:lean-statement}; no other program and no part of the proof file needs to be trusted or read.

\subsection{The formal proof and the text}\label{sec:lean-map}

The proof file has \ProofLines{} lines (\ProofBytes{} bytes). It was prepared to be checked, not to be read: it is the result of merging and compacting the development, most of its auxiliary declarations carry short generated names, and its proofs are not formatted for human readers. It should be regarded as a certificate, and the present paper as the exposition of the proof. The two are organized in the same way, and Table~\ref{tab:lean-map} lists the declarations of the proof file that correspond to the main statements of the paper.

\begin{table}[ht]
\centering
\caption{Statements of the paper and the corresponding declarations of the file \lean{GridPrimeLabeling.lean}. The declarations in the second row and those in the row of Proposition~\ref{prop:t3-certificates} are private to the file.}
\label{tab:lean-map}
\renewcommand{\arraystretch}{1.12}
\small
\begin{tabular}{@{}>{\raggedright\arraybackslash}p{0.40\textwidth}>{\raggedright\arraybackslash}p{0.55\textwidth}@{}}
\toprule
In the paper & In the formal proof\\
\midrule
Theorem~\ref{thm:main} & \lean{OMA.solution}\\
The cases $m\le1$; symmetry in $m$ and $n$ & \lean{gridPrime\_zero\_left}, \lean{gridPrime\_one\_left}, \lean{gridPrime\_symm}, \lean{gridPrime\_le}\\
Theorem~\ref{thm:ladders} (ladders) & \lean{GridPrimeT1.tier1\_main}\\
Theorem~\ref{thm:small} (small grids) & \lean{GridPrimeT4.tier4\_main}\\
Lemma~\ref{lem:hall} and inequality~\eqref{eq:two-hop} & \lean{Sh.grid\_labeling\_of\_hall}, \lean{Sh.two\_hop\_card\_le\_sixteen}\\
Lemma~\ref{lem:col-slices}(a)--(c) & \lean{Tier3.gridAdj\_colIdx\_diff\_le}, \lean{Tier3.card\_U\_slice\_sub\_V\_slice}, \lean{Tier3.nbrs\_cross\_le\_two}\\
Corollary~\ref{cor:flow-mod30} & \lean{Tier3.global\_flow\_hall\_reduction4}\\
Corollary~\ref{cor:flow-mod210} & \lean{GridPrimeT2.b9}\\
Lemma~\ref{lem:t3-reserves} and the conditions \eqref{eq:t3-R1}--\eqref{eq:t3-R3} & \lean{Tier3.checkPrimeBounds}, \lean{Tier3.prime\_bounds\_sound}\\
Lemma~\ref{lem:t3-cover} & \lean{Tier3.exactCoverR3\_sound}\\
Proposition~\ref{prop:t3-certificates} & \lean{Tier3.r1}, \dots, \lean{Tier3.r15} (the data) and \lean{Tier3.r1\_ok}, \dots, \lean{Tier3.r15\_ok}\\
Theorem~\ref{thm:intermediate} (intermediate grids) & \lean{Tier3.tier3\_main}\\
Theorem~\ref{thm:asymptotic} (large grids) & \lean{GridPrimeT2.tier2\_main}\\
\bottomrule
\end{tabular}
\end{table}

The theorems of Table~\ref{tab:lean-map} have the same statements in the paper and in the formal proof. Below this level the correspondence is close but not literal, and the following differences should be noted.
\begin{itemize}[leftmargin=2em]
\item Theorem~\ref{thm:flow-hall} is not formalized in the generality in which it is stated here. The formal proof contains the two instances that are used, Corollaries~\ref{cor:flow-mod30} and~\ref{cor:flow-mod210}, each with its own proof.
\item The two bounds for $\pi(x)$ of Lemma~\ref{lem:chebyshev} are not proved in the proof file; they are the theorems \lean{Chebyshev.pi\_ge} and \lean{Chebyshev.pi\_le\_log4\_mul\_div} of Mathlib. Likewise, Hall's theorem and the bounds $0.6931471803<\log2<0.6931471808$ are taken from Mathlib.
\item In Section~\ref{sec:intermediate} the paper and the formal proof use the same certificates and the same integer arithmetic. The file \file{data/intermediate_certificates.json} was extracted from the proof file by the script \file{tools/extract_intermediate.py}, and the rounding conventions of Appendix~\ref{app:intermediate} are those of the formal proof.
\item In Section~\ref{sec:small}, the proof of Theorem~\ref{thm:small} assigns the pairs $(m,n)$ to the rules of Proposition~\ref{prop:rules} in the same way as the formal proof. The file \file{data/small_grid_certificates.json} was extracted from the proof file by the script \file{tools/extract_small.py}.
\item The proofs in Section~\ref{sec:asymptotic} were written for this paper. They follow the formal proof step by step, but some numerical constants in intermediate estimates are different, and the two arguments should be compared only through Theorem~\ref{thm:asymptotic}.
\end{itemize}

\subsection{Independent verification of the finite computations}\label{sec:lean-python}

The finite verifications on which the proofs of this paper rely can also be repeated without Lean. The directory \file{checkers/} of the ancillary material contains four Python programs, which use only the standard library and implement the definitions of the paper directly.
\begin{itemize}[leftmargin=2em]
\item \file{check_ladders.py} constructs the list $L(n)$ of Section~\ref{sec:ladder-construction} from its definition. It verifies the facts about residues modulo~$35$ that are used in Section~\ref{sec:ladder-construction} and in the proof of Proposition~\ref{prop:ladder-valid}, Lemma~\ref{lem:seams} for $k<5000$, Lemma~\ref{lem:chains} for $c<84{,}000$ and $t\le4$, and Lemma~\ref{lem:blocks} for $s<400$; for the last lemma it checks both the conditions listed in Appendix~\ref{app:ladders} and the assertions themselves. It reads Tables~\ref{tab:SA} and~\ref{tab:SB} from the source of this paper and confirms that they define the blocks with which it works. Finally, it tests directly that $L(n)$ is a valid cross list for all $n\le3000$ and for $378$ further values of $n\le139{,}762$, chosen close to the values at which the chains of Section~\ref{sec:ladder-construction} become longer.
\item \file{check_small.py} constructs, for each of the $91{,}086$ pairs of Theorem~\ref{thm:small} other than $(4,5)$ and $(11,11)$, the Hamiltonian path given by the rules of Proposition~\ref{prop:rules} or by Table~\ref{tab:paths}, and checks that it is a permutation with the required prime sums. It checks the two labelings of Table~\ref{tab:grids} edge by edge, and it verifies the assertions of Remark~\ref{rem:exceptions} by exhaustive search.
\item \file{check_intermediate.py} evaluates the fifteen certificates of Proposition~\ref{prop:t3-certificates} as described in Appendix~\ref{app:intermediate}.
\item \file{check_large.py} recomputes the numerical inequalities that are used in Section~\ref{sec:asymptotic}, most of them at the threshold $N=10^{25}$, in decimal arithmetic with $60$ digits, and the two finite products in the proof of Lemma~\ref{lem:t2-moment} in exact rational arithmetic.
\end{itemize}
Together these programs run in \PythonCheckTime{} on a laptop. Tables~\ref{tab:period} and~\ref{tab:small-counts} and the tables of Appendices~\ref{app:ladders} and~\ref{app:small} were generated by the first two of them. Table~\ref{tab:intervals} and the tables of Appendix~\ref{app:intermediate} were generated from the certificate file by the script \file{tools/tables_intermediate.py}, and the third program recomputes Table~\ref{tab:moments} and compares it with the printed values.

\subsection{Repeating the verification}\label{sec:lean-repro}

The directory \file{lean/} is a self-contained project for Lake, the build system of Lean. It contains the statement file and the proof file, whose sizes and SHA-256 checksums are given in Table~\ref{tab:lean-files}, the file \file{Check.lean}, and the files \file{LICENSE} and \file{NOTICE}, which record the origin and the license of the statement file. Its file \file{lean-toolchain} selects Lean~\LeanVersion, and \file{lakefile.toml} and \file{lake-manifest.json} fix Mathlib at the commit
\begin{center}
\lean{\MathlibRev}
\end{center}
together with the versions of the libraries on which Mathlib depends.

\begin{table}[!ht]
\centering
\caption{The statement file and the proof file.}
\label{tab:lean-files}
\footnotesize
\begin{tabular}{@{}lrl@{}}
\toprule
File & Bytes & SHA-256 checksum\\
\midrule
\file{OMAStatements/S_grid_prime_labeling.lean} & \StatementBytes & \lean{\StatementSHAa}\\
 & & \lean{\StatementSHAb}\\
\file{GridPrimeLabeling.lean} & \ProofBytes & \lean{\ProofSHAa}\\
 & & \lean{\ProofSHAb}\\
\bottomrule
\end{tabular}
\end{table}

\pagebreak
In the directory \file{lean/}, the commands
{\small
\begin{verbatim}
lake exe cache get
lake build
\end{verbatim}
}
\noindent first download a compiled copy of Mathlib and then check the statement file, the proof file and \file{Check.lean}; the output contains the line displayed in Section~\ref{sec:lean-checked} and ends with the message \lean{Build completed successfully}. With Mathlib already compiled, one run of \lean{lake build} on a laptop with an \CheckMachine{} processor and $\CheckMemoryGB$~GB of memory took \CheckSeconds{} seconds, of which \CheckProofSeconds{} seconds were spent on the proof file, and no process used more than \CheckMemGB~GB of memory (maximum resident set size); in other runs these figures varied by up to fifteen percent.

\section{Concluding remarks}\label{sec:concluding}

\smallskip\noindent\emph{Finding the labelings.} For $N\ge25{,}000$ the proof of Theorem~\ref{thm:main} is not constructive as it stands, because the odd labels are obtained from Hall's theorem. It nevertheless leads to an efficient procedure. For $25{,}000\le N\le2^{84}$ the bijection $\sigma$ of Lemma~\ref{lem:t3-sigma} is explicit. For $N\ge10^{25}$ the bijections $\sigma_D$ are chosen at random, and the first bound in the last display of Step~1 of the proof of Lemma~\ref{lem:t2-exists}, added over the eight masks $D$, shows that a random choice fails with probability less than $10^{-7}$. In both cases the odd labels can then be placed by any polynomial-time algorithm for bipartite matching.

\smallskip\noindent\emph{Snake labelings.} The labelings of Theorem~\ref{thm:snake} are completely explicit, and the proof of Theorem~\ref{thm:small} shows that for $N<25{,}000$ all grids with $3\le m\le n$ except $\grid45$ and $\grid{11}{11}$ have a labeling of this form, in at least one of the two orientations.

\begin{question}\label{q:snake}
Let $3\le m\le n$ and $(m,n)\notin\{(4,5),(11,11)\}$. Does the graph $\Gamma_m$ have a Hamiltonian path on $\{0,\dots,n-1\}$, or the graph $\Gamma_n$ a Hamiltonian path on $\{0,\dots,m-1\}$?
\end{question}

A positive answer would give a second, constructive proof of Theorem~\ref{thm:main} for $m\ge3$, but it seems to be out of reach. Already a single edge of $\Gamma_m$ on $\{0,\dots,n-1\}$ requires a prime $p\equiv1\pmod m$ with $p<2mn$, and for $n$ close to $m$ the existence of such a prime is beyond what is known unconditionally about primes in arithmetic progressions. This is the reason why we use Hall's theorem for large $N$: it requires information about the primes only on average.

\smallskip\noindent\emph{Other graphs.} The proof of Theorem~\ref{thm:flow-hall} uses only that $\grid mn$ is bipartite with color classes of cardinalities $\tcl{N/2}$ and $\tfl{N/2}$ and that its maximum degree is at most four, and the arguments of Sections~\ref{sec:intermediate} and~\ref{sec:asymptotic} use in addition that the grid can be cut into strips with small boundaries. The method should therefore apply to other bipartite graphs of bounded degree that have a simple geometric structure, such as the cylinders $P_m\mathbin{\square}C_{2n}$, the tori $C_{2m}\mathbin{\square}C_{2n}$ and grids of higher dimension. Cylinders and tori have bounded genus, so all sufficiently large ones are prime by the theorem of Haxell, Pikhurko and Taraz quoted in the introduction; the problem is again to obtain a statement for all of them. Odd cycles must be excluded here: if $n$ is odd and $m\ge2$, then $P_m\mathbin{\square}C_n$ has no independent set with $\tfl{mn/2}$ vertices, since each of its $m$ disjoint copies of $C_n$ contains at most $(n-1)/2$ pairwise non-adjacent vertices; so the even labels cannot be placed, and the graph is not prime.

\smallskip\noindent\emph{A uniform argument.} The intermediate range ends at $2^{84}$ only because of the weak bounds for $\pi(x)$ on which we rely (Remark~\ref{rem:t3-range}), and the two methods overlap comfortably. It would nevertheless be desirable to have a single argument for all $N\ge25{,}000$. One possibility is to make the deterministic method of Section~\ref{sec:intermediate} uniform in $N$, which would remove the probabilistic part of the proof; this requires asymptotic versions of the moment bounds of Section~\ref{sec:t3-moments} in place of the tables computed for each interval, and a rule that produces the chains of levels.

\section*{Acknowledgments}
The first step of the formal proof, the reduction of the formal statement to the case of ladders and the case $3\le m\le n$, follows a reduction formalized by the GitHub user \lean{shunendo181-boop}.

\appendix
\section{The transition blocks of Section~\ref{sec:ladders}}\label{app:ladders}
\enlargethispage{\baselineskip}

This appendix lists the instances of Lemma~\ref{lem:offsets} that are used in the proof of Lemma~\ref{lem:blocks}. Throughout, $c$ is the center of the block: $c=210s-105$ in Table~\ref{tab:adjA} and $c=210s$ in Table~\ref{tab:adjB}; in both cases $105\mid c$.

\smallskip\noindent\emph{Pairs.} Besides dominoes, which consist of consecutive integers, the following pairs $(c+a,c+b)$ occur in the blocks:
\begin{itemize}[leftmargin=2em]
\item in $\mathcal S_A$: $(c-2,c+1)$, $(c+6,c+11)$, $(c+10,c+7)$, $(c,c+11)$$^{\dagger}$, $(c+6,c+1)$, $(c+6,c-1)$%
 ;
\item in $\mathcal S_B$: $(c-11,c-6)$, $(c-7,c-10)$, $(c-1,c+2)$, $(c-11,c)$$^{\dagger}$, $(c-1,c-6)$, $(c+1,c-6)$%
 .
\end{itemize}
In each of them $a-b$ is odd, $|a-b|\le11$, and no prime $p\le7$ divides both $a$ and $b$. The pairs marked $\dagger$ have $|a-b|=11$; they occur only in rows A8, A9, B7 and B8, where $11\nmid c$. By Lemma~\ref{lem:offsets} the two entries of every pair are coprime.

\smallskip\noindent\emph{Consecutive pairs.} Tables~\ref{tab:adjA} and~\ref{tab:adjB} list all consecutive pairs $(c+a,c+b)\to(c+a',c+b')$ that occur in the blocks (chains and the pair $(1,2)$ excepted), including the regular domino before and after the block as described in Lemma~\ref{lem:blocks}(b),(c). The second column gives the two sets of offsets $\{a,b'\}$ and $\{b,a'\}$ to which Lemma~\ref{lem:offsets} is applied; in every case the difference is odd and at most $11$, and no prime $p\le7$ divides both offsets. A difference of $11$, marked $\dagger$, occurs in four entries of the tables:
\begin{itemize}[leftmargin=2em]
\item $\{0,11\}$ in row A7 and $\{0,-11\}$ in rows B4 and B6, where $11\nmid c$;
\item $\{-5,6\}$ in row A9, where $11\mid c-1$ and hence $c-5\equiv7\pmod{11}$;
\item $\{5,-6\}$ in row B8, where $11\mid c+1$ and hence $c+5\equiv4\pmod{11}$.
\end{itemize}
So Lemma~\ref{lem:offsets} applies to every entry of the two tables. The tables and the two lists of pairs are produced by the script \file{checkers/check_ladders.py} of the ancillary files, which also verifies the conditions stated in this appendix, including the three congruences.

\begin{table}[H]
\centering
\caption{Consecutive pairs in and around $\mathcal S_A(N,s)$, $c=210s-105$.}
\label{tab:adjA}
\renewcommand{\arraystretch}{1.08}
\small
\begin{tabular}{@{}lll@{}}
\toprule
Consecutive pairs & Offsets to compare & Rows\\
\midrule
$(c-6,c-5)\to(c-2,c-1)$ & $\{-6,-1\}$, $\{-5,-2\}$ & A1, A3, A5, A7, A8 \\
$(c-6,c-5)\to(c-2,c+1)$ & $\{-6,1\}$, $\{-5,-2\}$ & A2, A4, A6 \\
$(c-2,c-1)\to(c,c+1)$ & $\{-2,1\}$, $\{-1,0\}$ & A3, A5, A7 \\
$(c-2,c+1)\to(c+6,c+7)$ & $\{-2,7\}$, $\{1,6\}$ & A4, A6 \\
$(c+6,c+7)\to(c+10,c+11)$ & $\{6,11\}$, $\{7,10\}$ & A6 \\
$(c+10,c+11)\to(c+12,c+13)$ & $\{10,13\}$, $\{11,12\}$ & A6 \\
$(c,c+1)\to(c+6,c+11)$ & $\{0,11\}^{\dagger}$, $\{1,6\}$ & A7 \\
$(c+6,c+11)\to(c+10,c+7)$ & $\{6,7\}$, $\{11,10\}$ & A7 \\
$(c+10,c+7)\to(c+12,c+13)$ & $\{10,13\}$, $\{7,12\}$ & A7, A8, A9 \\
$(c,c+11)\to(c+6,c+1)$ & $\{0,1\}$, $\{11,6\}$ & A8 \\
$(c+6,c+1)\to(c+10,c+7)$ & $\{6,7\}$, $\{1,10\}$ & A8 \\
$(c-6,c-5)\to(c+6,c-1)$ & $\{-6,-1\}$, $\{-5,6\}^{\dagger}$ & A9 \\
$(c+6,c-1)\to(c,c+11)$ & $\{6,11\}$, $\{-1,0\}$ & A9 \\
$(c-2,c+1)\to(c+10,c+7)$ & $\{-2,7\}$, $\{1,10\}$ & A9 \\
 
\bottomrule
\end{tabular}
\end{table}

\begin{table}[H]
\centering
\caption{Consecutive pairs in and around $\mathcal S_B(N,s)$, $c=210s$.}
\label{tab:adjB}
\renewcommand{\arraystretch}{1.08}
\small
\begin{tabular}{@{}lll@{}}
\toprule
Consecutive pairs & Offsets to compare & Rows\\
\midrule
$(c-11,c-10)\to(c-13,c-12)$ & $\{-11,-12\}$, $\{-10,-13\}$ & B1, B2, B3, B5 \\
$(c-7,c-6)\to(c-11,c-10)$ & $\{-7,-10\}$, $\{-6,-11\}$ & B2, B3, B5 \\
$(c-1,c)\to(c-11,c-6)$ & $\{-1,-6\}$, $\{0,-11\}^{\dagger}$ & B4, B6 \\
$(c-11,c-6)\to(c-7,c-10)$ & $\{-11,-10\}$, $\{-6,-7\}$ & B4, B6 \\
$(c-7,c-10)\to(c-13,c-12)$ & $\{-7,-12\}$, $\{-10,-13\}$ & B4, B6, B7, B8 \\
$(c+5,c+6)\to(c-1,c+2)$ & $\{5,2\}$, $\{6,-1\}$ & B5 \\
$(c-1,c+2)\to(c-7,c-6)$ & $\{-1,-6\}$, $\{2,-7\}$ & B5 \\
$(c+5,c+6)\to(c+1,c+2)$ & $\{5,2\}$, $\{6,1\}$ & B6, B7 \\
$(c+1,c+2)\to(c-1,c)$ & $\{1,0\}$, $\{2,-1\}$ & B6 \\
$(c-11,c)\to(c-1,c-6)$ & $\{-11,-6\}$, $\{0,-1\}$ & B7 \\
$(c-1,c-6)\to(c-7,c-10)$ & $\{-1,-10\}$, $\{-6,-7\}$ & B7 \\
$(c+5,c+6)\to(c+1,c-6)$ & $\{5,-6\}^{\dagger}$, $\{6,1\}$ & B8 \\
$(c+1,c-6)\to(c-11,c)$ & $\{1,0\}$, $\{-6,-11\}$ & B8 \\
$(c-1,c+2)\to(c-7,c-10)$ & $\{-1,-10\}$, $\{2,-7\}$ & B8 \\
 
\bottomrule
\end{tabular}
\end{table}

\section{Explicit paths and labelings for Section~\ref{sec:small}}\label{app:small}

Table~\ref{tab:grids} gives the prime labelings of $\grid45$ and $\grid{11}{11}$ that are used in the proof of Theorem~\ref{thm:small}; they are not of the form of Theorem~\ref{thm:snake}. Table~\ref{tab:paths} lists the $37$ Hamiltonian paths used in that proof. For a pair $(m,n)$ without mark, the entry is a Hamiltonian path $(v_0,\dots,v_{n-1})$ of $\Gamma_m$ on $\{0,\dots,n-1\}$. For a pair marked ${}^{\top}$, the entry is a Hamiltonian path $(v_0,\dots,v_{m-1})$ of $\Gamma_n$ on $\{0,\dots,m-1\}$, which is used for the transposed grid. The same data are contained, in machine-readable form, in the file \file{data/small_grid_certificates.json}, and they are verified by the script \file{checkers/check_small.py}.

\begin{table}[H]
\centering
\caption{Prime labelings of $\grid45$ and $\grid{11}{11}$.}
\label{tab:grids}
\small
\setlength{\tabcolsep}{4.5pt}
\begin{tabular}{@{}rrrrr@{}}
\toprule
$15$ & $16$ & $5$ & $12$ & $19$ \\
$2$ & $17$ & $6$ & $13$ & $10$ \\
$9$ & $20$ & $11$ & $4$ & $7$ \\
$14$ & $3$ & $8$ & $1$ & $18$ \\
 
\bottomrule
\end{tabular}
\qquad
\begin{tabular}{@{}rrrrrrrrrrr@{}}
\toprule
$105$ & $22$ & $69$ & $68$ & $89$ & $110$ & $71$ & $48$ & $97$ & $112$ & $101$ \\
$92$ & $83$ & $40$ & $49$ & $102$ & $91$ & $108$ & $19$ & $60$ & $113$ & $120$ \\
$35$ & $66$ & $67$ & $18$ & $121$ & $90$ & $73$ & $30$ & $53$ & $78$ & $77$ \\
$44$ & $13$ & $82$ & $31$ & $98$ & $107$ & $70$ & $109$ & $2$ & $115$ & $76$ \\
$45$ & $74$ & $57$ & $16$ & $99$ & $34$ & $111$ & $116$ & $95$ & $42$ & $41$ \\
$14$ & $81$ & $100$ & $51$ & $10$ & $79$ & $26$ & $17$ & $118$ & $37$ & $12$ \\
$27$ & $8$ & $21$ & $62$ & $103$ & $72$ & $11$ & $54$ & $43$ & $114$ & $1$ \\
$38$ & $39$ & $32$ & $55$ & $84$ & $29$ & $86$ & $47$ & $80$ & $61$ & $6$ \\
$117$ & $20$ & $63$ & $58$ & $25$ & $96$ & $23$ & $36$ & $119$ & $104$ & $59$ \\
$28$ & $87$ & $46$ & $7$ & $24$ & $85$ & $56$ & $65$ & $88$ & $93$ & $50$ \\
$15$ & $4$ & $3$ & $64$ & $5$ & $52$ & $75$ & $94$ & $9$ & $106$ & $33$ \\
 
\bottomrule
\end{tabular}
\end{table}

{\footnotesize
\setlength{\LTleft}{0pt}\setlength{\LTright}{\fill}
\begin{longtable}{@{}l>{\raggedright\arraybackslash}p{0.86\textwidth}@{}}
\caption{Explicit Hamiltonian paths.}\label{tab:paths}\\
\toprule
$(m,n)$ & Path\\
\midrule
\endfirsthead
\toprule
$(m,n)$ & Path\\
\midrule
\endhead
\bottomrule
\endfoot
$(7,14)$ & 0, 9, 6, 11, 4, 13, 2, 1, 8, 7, 10, 5, 12, 3 \\
$(7,16)$$^{\top}$ & 3, 2, 4, 1, 5, 0, 6 \\
$(7,26)$ & 0, 17, 10, 19, 20, 7, 22, 5, 12, 21, 8, 9, 18, 11, 6, 3, 24, 15, 2, 25, 14, 1, 4, 13, 16, 23 \\
$(8,14)$ & 0, 13, 10, 1, 12, 11, 2, 8, 3, 5, 6, 4, 7, 9 \\
$(11,13)$$^{\top}$ & 0, 9, 2, 7, 4, 5, 6, 3, 8, 1, 10 \\
$(11,16)$$^{\top}$ & 0, 6, 8, 3, 2, 9, 5, 1, 10, 4, 7 \\
$(11,17)$$^{\top}$ & 0, 5, 2, 3, 10, 7, 6, 1, 4, 9, 8 \\
$(11,22)$ & 0, 7, 10, 19, 12, 5, 2, 3, 4, 1, 6, 11, 18, 13, 16, 15, 14, 17, 20, 9, 8, 21 \\
$(13,13)$ & 10, 1, 8, 3, 6, 5, 4, 7, 2, 9, 0, 11, 12 \\
$(13,14)$ & 12, 11, 0, 9, 2, 7, 4, 5, 6, 3, 8, 1, 10, 13 \\
$(13,16)$$^{\top}$ & 0, 6, 5, 1, 10, 4, 7, 8, 3, 11, 9, 2, 12 \\
$(13,17)$$^{\top}$ & 0, 7, 10, 3, 2, 5, 8, 9, 4, 1, 6, 11, 12 \\
$(13,22)$ & 0, 11, 12, 21, 18, 15, 8, 1, 10, 13, 20, 3, 2, 9, 14, 19, 4, 5, 6, 17, 16, 7 \\
$(14,14)$ & 8, 5, 9, 4, 10, 3, 11, 2, 12, 7, 0, 1, 6, 13 \\
$(16,19)$ & 0, 15, 5, 1, 10, 16, 4, 11, 13, 7, 14, 6, 8, 12, 2, 3, 17, 9, 18 \\
$(19,19)$ & 0, 9, 2, 7, 14, 15, 6, 3, 8, 1, 10, 13, 16, 5, 4, 17, 12, 11, 18 \\
$(19,28)$ & 0, 23, 10, 1, 22, 11, 12, 27, 2, 21, 18, 3, 26, 7, 16, 13, 8, 25, 4, 17, 6, 5, 24, 15, 14, 9, 20, 19 \\
$(19,31)$ & 0, 23, 16, 13, 26, 7, 22, 17, 4, 25, 14, 19, 2, 21, 8, 1, 10, 29, 28, 11, 12, 27, 30, 9, 20, 3, 6, 5, 18, 15, 24 \\
$(19,37)$ & 0, 33, 24, 15, 14, 25, 32, 31, 26, 7, 2, 9, 30, 27, 36, 21, 12, 11, 18, 3, 8, 13, 20, 19, 10, 1, 22, 35, 28, 29, 4, 17, 6, 5, 16, 23, 34 \\
$(19,38)$ & 0, 33, 24, 15, 14, 25, 32, 31, 8, 1, 22, 35, 28, 11, 18, 21, 36, 3, 30, 9, 12, 27, 2, 37, 20, 19, 10, 13, 26, 7, 4, 29, 34, 5, 6, 17, 16, 23 \\
$(22,24)$ & 0, 3, 5, 15, 2, 12, 17, 1, 13, 14, 4, 16, 22, 10, 7, 20, 18, 11, 19, 8, 6, 9, 21, 23 \\
$(28,28)$ & 0, 24, 26, 19, 7, 14, 9, 12, 2, 21, 17, 16, 5, 4, 22, 11, 10, 13, 1, 25, 23, 27, 8, 3, 6, 15, 18, 20 \\
$(28,31)$ & 0, 24, 26, 30, 15, 9, 12, 14, 19, 29, 21, 2, 7, 16, 17, 28, 5, 4, 22, 11, 10, 13, 1, 23, 25, 20, 3, 6, 8, 18, 27 \\
$(31,31)$ & 0, 9, 2, 7, 4, 5, 6, 3, 8, 1, 10, 11, 24, 17, 18, 27, 14, 21, 20, 15, 30, 29, 12, 23, 28, 13, 22, 19, 16, 25, 26 \\
$(31,62)$ & 0, 51, 50, 9, 12, 47, 54, 21, 60, 57, 24, 11, 30, 59, 42, 17, 58, 23, 18, 27, 48, 33, 14, 45, 36, 39, 2, 49, 52, 29, 22, 53, 6, 5, 16, 35, 10, 25, 26, 15, 20, 61, 56, 19, 28, 31, 4, 37, 8, 3, 32, 55, 34, 13, 38, 7, 40, 41, 46, 1, 44, 43 \\
$(32,32)$ & 0, 19, 24, 25, 10, 28, 30, 13, 7, 3, 4, 16, 21, 22, 27, 31, 6, 1, 18, 17, 20, 15, 2, 5, 14, 23, 29, 8, 9, 11, 12, 26 \\
$(32,52)$ & 0, 28, 10, 42, 40, 24, 25, 27, 38, 45, 37, 43, 22, 13, 30, 7, 21, 41, 39, 19, 9, 26, 44, 36, 49, 16, 1, 4, 31, 6, 46, 12, 11, 51, 34, 18, 17, 48, 32, 3, 14, 29, 20, 23, 35, 8, 5, 15, 2, 33, 47, 50 \\
$(35,35)$ & 0, 29, 12, 17, 24, 5, 20, 21, 8, 33, 32, 9, 16, 25, 4, 13, 28, 1, 18, 23, 6, 19, 22, 7, 34, 31, 10, 3, 26, 15, 2, 27, 14, 11, 30 \\
$(37,37)$ & 0, 5, 10, 23, 16, 17, 22, 11, 36, 3, 30, 9, 6, 33, 14, 1, 2, 31, 8, 7, 26, 13, 20, 19, 28, 25, 34, 35, 4, 29, 24, 15, 18, 21, 12, 27, 32 \\
$(38,38)$ & 0, 14, 2, 17, 11, 5, 35, 20, 8, 23, 26, 29, 32, 6, 10, 9, 19, 21, 7, 12, 34, 36, 4, 15, 1, 27, 13, 3, 25, 30, 28, 18, 31, 24, 16, 22, 33, 37 \\
$(38,53)$ & 0, 19, 51, 50, 20, 21, 40, 46, 7, 34, 42, 4, 12, 49, 52, 24, 37, 9, 22, 16, 39, 1, 15, 25, 3, 43, 6, 10, 18, 31, 28, 13, 27, 47, 33, 8, 30, 11, 48, 38, 36, 2, 29, 45, 41, 17, 23, 32, 14, 5, 26, 35, 44 \\
$(43,43)$ & 0, 35, 34, 29, 40, 5, 16, 23, 6, 39, 24, 11, 10, 41, 28, 17, 4, 19, 26, 25, 38, 13, 22, 1, 20, 31, 32, 7, 2, 37, 8, 15, 14, 21, 30, 9, 12, 33, 18, 3, 36, 27, 42 \\
$(47,47)$ & 0, 37, 42, 1, 36, 43, 46, 7, 6, 29, 24, 31, 12, 13, 30, 25, 18, 19, 34, 45, 44, 35, 8, 41, 38, 5, 14, 11, 26, 17, 32, 23, 2, 21, 28, 27, 22, 3, 20, 15, 40, 9, 4, 33, 10, 39, 16 \\
$(58,58)$ & 0, 35, 36, 39, 32, 9, 24, 30, 45, 54, 17, 12, 6, 29, 42, 26, 15, 18, 3, 21, 33, 57, 27, 51, 48, 20, 28, 50, 34, 56, 43, 41, 49, 5, 13, 11, 7, 47, 37, 19, 14, 4, 22, 2, 1, 53, 55, 23, 31, 25, 8, 40, 44, 10, 16, 38, 46, 52 \\
$(58,64)$ & 0, 54, 30, 24, 60, 44, 34, 26, 45, 9, 39, 51, 3, 15, 11, 18, 53, 42, 33, 57, 38, 22, 56, 48, 27, 6, 2, 52, 23, 12, 36, 32, 63, 21, 8, 46, 62, 37, 41, 58, 20, 4, 50, 10, 14, 61, 17, 7, 47, 31, 29, 19, 49, 59, 1, 25, 16, 40, 28, 5, 13, 35, 43, 55 \\
$(64,104)$ & 0, 9, 12, 54, 15, 33, 36, 30, 18, 23, 51, 83, 39, 93, 41, 57, 62, 72, 44, 75, 78, 69, 80, 42, 56, 28, 20, 96, 38, 81, 66, 3, 6, 26, 27, 95, 21, 48, 65, 102, 47, 45, 71, 87, 60, 74, 24, 53, 63, 84, 14, 99, 35, 49, 17, 4, 68, 90, 77, 70, 2, 7, 59, 25, 98, 46, 86, 67, 5, 79, 29, 13, 11, 37, 32, 52, 92, 40, 94, 55, 61, 88, 101, 31, 82, 10, 22, 64, 97, 89, 19, 103, 50, 73, 43, 34, 85, 91, 1, 8, 16, 58, 76, 100 \\
$(76,76)$ & 0, 30, 9, 11, 13, 7, 32, 63, 27, 65, 25, 2, 37, 70, 20, 4, 22, 35, 67, 28, 31, 29, 58, 64, 10, 52, 5, 55, 19, 40, 34, 61, 1, 26, 24, 50, 57, 59, 15, 72, 74, 33, 17, 73, 62, 49, 38, 12, 8, 16, 43, 44, 46, 68, 39, 23, 3, 71, 18, 6, 14, 45, 56, 51, 36, 21, 66, 41, 75, 60, 54, 47, 42, 48, 53, 69 \\
 
\end{longtable}
}

\section{Certificates for Section~\ref{sec:intermediate}}\label{app:intermediate}

This appendix documents the certificates of Proposition~\ref{prop:t3-certificates} and the way in which they are evaluated. The file \file{data/intermediate_certificates.json} contains the complete data. All tables of this appendix, and Table~\ref{tab:intervals}, are generated from that file by the script \file{tools/tables_intermediate.py}, which calls the checker \file{checkers/check_intermediate.py} for every number it prints.

\subsection{The data}\label{app:int-data}

All numbers in the file are non-negative integers. For each interval the file contains a record with the fields \code{index}, the number of the interval, \code{N_lo}, \code{N_hi}, \code{w_num} $=10^4\omega$, \code{sq_lo} $=\slo$, \code{sq8_lo} $=\tfl{\sqrt{8\Nlo}}$, \code{rq} $=b_{\cQ}$ and \code{r_tail} $=b_\infty+1$; five exponents \code{q_ub}, \code{q_lo}, \code{p_lb}, \code{q_N_ub}, \code{q_N_lo1}, which are the integers $e_1,\dots,e_5$ of Section~\ref{app:int-logs}; the list \code{cov_taus} of the cover thresholds $t$, in units of $10^{-9}$; and a list \code{pairs} of nine records, one for each compatible pair $(A,D)$, in the order of the columns of Table~\ref{tab:eps}. The record of a pair consists of \code{eps} $=10^9\varepsilon(A,D)$ and of the list \code{knots} of its steps. A step is given as a pair of a kind, \code{S} for the first kind and \code{A} for the second kind, and a bound: \code{["x",j]} stands for $\mathrm X_k$ and \code{["y",j,s]} for $\mathrm Y_{k,r}$ with $r=10^{-9}s$ and $s\ge1$, where $k$ is the entry with index $j\in\{0,\dots,5\}$ of the list $(2,3,4,5,6,8)$; and \code{["c",j]} stands for $\mathrm C_t$, where $t$ is the entry with index $j$ of \code{cov_taus}.

Table~\ref{tab:eps} lists the numbers $\varepsilon(A,D)$ and Table~\ref{tab:steps} the lengths of the chains. Of the $1{,}831$ steps, $905$ are of the first kind and $926$ of the second kind; $878$ use the bound~(X), $792$ the bound~(Y) and $161$ the bound~(C).

\begin{table}[H]
\centering
\caption{The numbers $10^9\,\varepsilon(A,D)$ for the fifteen intervals. The column $A_3A_5,D_3D_5$ belongs to the pair $A=(A_3,A_5)$, $D=(D_3,D_5)$.}
\label{tab:eps}
\footnotesize
\setlength{\tabcolsep}{3.6pt}
\begin{tabular}{@{}rrrrrrrrrr@{}}
\toprule
 & $00,00$ & $00,10$ & $00,01$ & $00,11$ & $10,00$ & $10,01$ & $01,00$ & $01,10$ & $11,00$ \\
\midrule
$1$ & $68670821$ & $38401866$ & $40766031$ & $84953062$ & $25810773$ & $12579069$ & $25810773$ & $11313096$ & $25810773$ \\
$2$ & $53006313$ & $36640181$ & $38882326$ & $65467756$ & $24148231$ & $12090983$ & $24148231$ & $10886021$ & $24148231$ \\
$3$ & $46699327$ & $34230256$ & $36335127$ & $47423829$ & $21013804$ & $11724918$ & $21013804$ & $10558088$ & $21013804$ \\
$4$ & $42039631$ & $30867040$ & $32834635$ & $29013838$ & $15362685$ & $11137690$ & $15362685$ & $10024244$ & $15362685$ \\
$5$ & $37029124$ & $27183516$ & $29036717$ & $24964249$ & $21311232$ & $12907002$ & $21311232$ & $12594322$ & $21311232$ \\
$6$ & $52922422$ & $27229274$ & $27351295$ & $31713563$ & $37845143$ & $17658213$ & $41742203$ & $20457081$ & $32971909$ \\
$7$ & $47019633$ & $25071018$ & $25132029$ & $27755491$ & $33376105$ & $16071933$ & $37372310$ & $18687770$ & $29029091$ \\
$8$ & $45097794$ & $24064341$ & $24087220$ & $25559104$ & $31995737$ & $15446574$ & $35961436$ & $18009024$ & $27801249$ \\
$9$ & $43442878$ & $23339839$ & $23347465$ & $24514296$ & $30745018$ & $15027126$ & $34756474$ & $17528565$ & $26710683$ \\
$10$ & $40743153$ & $22783116$ & $22790743$ & $23614387$ & $28754542$ & $14783083$ & $32537208$ & $17254017$ & $24979502$ \\
$11$ & $33566764$ & $22691600$ & $22691600$ & $23088170$ & $25086270$ & $15050004$ & $28380851$ & $17559071$ & $21791691$ \\
$12$ & $14988994$ & $13662010$ & $14325502$ & $11702040$ & $14333128$ & $9383632$ & $14333128$ & $9383632$ & $14333128$ \\
$13$ & $11663907$ & $11290217$ & $11290217$ & $11252085$ & $11290217$ & $8285438$ & $11290217$ & $8285438$ & $11290217$ \\
$14$ & $11297843$ & $11008042$ & $11008042$ & $11008042$ & $11008042$ & $8575239$ & $11008042$ & $8575239$ & $11008042$ \\
$15$ & $11366481$ & $11114811$ & $11114811$ & $11114811$ & $11114811$ & $8910798$ & $11114811$ & $8910798$ & $11114811$ \\
 
\bottomrule
\end{tabular}
\end{table}

\begin{table}[H]
\centering
\caption{The number of steps in the chain of each pair $(A,D)$.}
\label{tab:steps}
\footnotesize
\setlength{\tabcolsep}{7pt}
\begin{tabular}{@{}rrrrrrrrrr@{}}
\toprule
 & $00,00$ & $00,10$ & $00,01$ & $00,11$ & $10,00$ & $10,01$ & $01,00$ & $01,10$ & $11,00$ \\
\midrule
$1$ & $42$ & $20$ & $19$ & $37$ & $14$ & $13$ & $15$ & $13$ & $14$ \\
$2$ & $43$ & $18$ & $18$ & $39$ & $13$ & $12$ & $13$ & $13$ & $13$ \\
$3$ & $24$ & $17$ & $16$ & $40$ & $12$ & $11$ & $12$ & $11$ & $12$ \\
$4$ & $19$ & $14$ & $14$ & $19$ & $13$ & $11$ & $13$ & $11$ & $13$ \\
$5$ & $16$ & $13$ & $13$ & $15$ & $10$ & $9$ & $10$ & $10$ & $10$ \\
$6$ & $15$ & $14$ & $14$ & $14$ & $13$ & $11$ & $13$ & $11$ & $13$ \\
$7$ & $14$ & $13$ & $13$ & $13$ & $12$ & $11$ & $12$ & $11$ & $12$ \\
$8$ & $14$ & $13$ & $14$ & $12$ & $12$ & $11$ & $12$ & $11$ & $12$ \\
$9$ & $14$ & $13$ & $13$ & $12$ & $12$ & $10$ & $11$ & $10$ & $12$ \\
$10$ & $13$ & $13$ & $13$ & $12$ & $12$ & $11$ & $12$ & $10$ & $11$ \\
$11$ & $13$ & $12$ & $12$ & $12$ & $11$ & $11$ & $11$ & $11$ & $11$ \\
$12$ & $14$ & $11$ & $11$ & $11$ & $11$ & $12$ & $11$ & $11$ & $11$ \\
$13$ & $14$ & $11$ & $11$ & $11$ & $11$ & $12$ & $11$ & $12$ & $11$ \\
$14$ & $14$ & $11$ & $11$ & $11$ & $11$ & $12$ & $11$ & $12$ & $11$ \\
$15$ & $14$ & $11$ & $11$ & $11$ & $11$ & $12$ & $11$ & $13$ & $11$ \\
 
\bottomrule
\end{tabular}
\end{table}

\begin{table}[H]
\centering
\caption{Prime-count certificates. Lower bounds are rounded down and upper bounds are rounded up to six decimal places; the comparisons themselves are made in units of $10^{-9}$.}
\label{tab:primes}
\footnotesize
\setlength{\tabcolsep}{4.2pt}
\begin{tabular}{@{}rrrrrrcccccc@{}}
\toprule
 & $e_1$ & $e_2$ & $e_3$ & $e_4$ & $e_5$ & $\vartheta_1\ge$ & $\vartheta_2\ge$ & $\beta\le$ & \eqref{eq:t3-R1} & \eqref{eq:t3-R2} & \eqref{eq:t3-R3} \\
\midrule
$1$ & $111$ & $109$ & $76$ & $119$ & $117$ & $0.071993$ & $0.134375$ & $0.028553$ & $0.071910$ & $0.094053$ & $0.041532$ \\
$2$ & $112$ & $111$ & $78$ & $120$ & $119$ & $0.071359$ & $0.133263$ & $0.027738$ & $0.071323$ & $0.093038$ & $0.039923$ \\
$3$ & $116$ & $112$ & $79$ & $124$ & $120$ & $0.068905$ & $0.128971$ & $0.027297$ & $0.068881$ & $0.090497$ & $0.038783$ \\
$4$ & $122$ & $116$ & $83$ & $130$ & $124$ & $0.065532$ & $0.123035$ & $0.025747$ & $0.065517$ & $0.086547$ & $0.035267$ \\
$5$ & $129$ & $122$ & $89$ & $137$ & $130$ & $0.061990$ & $0.116763$ & $0.023764$ & $0.061990$ & $0.082064$ & $0.031197$ \\
$6$ & $138$ & $129$ & $96$ & $146$ & $137$ & $0.057957$ & $0.109575$ & $0.021779$ & $0.057889$ & $0.076979$ & $0.027184$ \\
$7$ & $152$ & $138$ & $105$ & $160$ & $146$ & $0.052625$ & $0.099993$ & $0.019694$ & $0.052535$ & $0.070394$ & $0.023377$ \\
$8$ & $161$ & $152$ & $119$ & $169$ & $160$ & $0.049687$ & $0.094672$ & $0.017161$ & $0.049603$ & $0.065761$ & $0.019169$ \\
$9$ & $168$ & $161$ & $128$ & $176$ & $169$ & $0.047618$ & $0.090908$ & $0.015870$ & $0.047592$ & $0.062770$ & $0.017254$ \\
$10$ & $184$ & $168$ & $135$ & $192$ & $176$ & $0.043477$ & $0.083332$ & $0.014992$ & $0.043401$ & $0.057892$ & $0.015994$ \\
$11$ & $248$ & $185$ & $152$ & $256$ & $193$ & $0.032257$ & $0.062499$ & $0.013245$ & $0.032245$ & $0.045245$ & $0.013733$ \\
$12$ & $344$ & $249$ & $216$ & $352$ & $257$ & $0.023255$ & $0.045454$ & $0.009265$ & $0.023216$ & $0.032465$ & $0.009296$ \\
$13$ & $472$ & $345$ & $312$ & $480$ & $353$ & $0.016949$ & $0.033333$ & $0.006411$ & $0.016901$ & $0.023311$ & $0.006411$ \\
$14$ & $584$ & $473$ & $440$ & $592$ & $481$ & $0.013698$ & $0.027027$ & $0.004546$ & $0.013601$ & $0.018146$ & $0.004546$ \\
$15$ & $664$ & $585$ & $552$ & $672$ & $593$ & $0.012048$ & $0.023809$ & $0.003624$ & $0.012001$ & $0.015624$ & $0.003624$ \\
 
\bottomrule
\end{tabular}
\end{table}

\subsection{Logarithms}\label{app:int-logs}

The numbers $\vartheta_1$, $\vartheta_2$ and $\beta$ of Section~\ref{sec:t3-reserves} are bounded as follows. We use
\[
0.6931471803<\log2<0.6931471808 .
\]
These bounds follow from the series $\log2=\sum_{k\ge1}1/(k2^k)$: its partial sum $S_{30}$ is a rational number with $0.6931471805<S_{30}<0.6931471806$, and $S_{30}<\log2<S_{30}+1/(31\cdot2^{30})<S_{30}+10^{-10}$.
For each interval, the certificate contains five positive integers $e_1,\dots,e_5$ with
\[
\tfl{\Nhi/2}^8\le2^{e_1},\quad (h_{\mathrm{lo}}+1)^8\le2^{e_2},\quad 2^{e_3}\le\tfl{\Nlo/32}^8,\quad \Nhi^8\le2^{e_4},\quad (\Nlo+1)^8\le2^{e_5} .
\]
These are inequalities between integers, and they are checked exactly. They give $\log\tfl{\Nhi/2}\le\frac{e_1}8\log2$, $\log(h_{\mathrm{lo}}+1)\le\frac{e_2}8\log2$, $\log\tfl{\Nlo/32}\ge\frac{e_3}8\log2$, $\log\Nhi\le\frac{e_4}8\log2$ and $\log(\Nlo+1)\le\frac{e_5}8\log2$, and hence lower bounds for $\vartheta_1$ and $\vartheta_2$ and an upper bound for $\beta$. Table~\ref{tab:primes} lists the exponents, these bounds, and the resulting upper bounds for the left-hand sides of~\eqref{eq:t3-R1}, \eqref{eq:t3-R2} and~\eqref{eq:t3-R3}, which have to be compared with the bounds for $\vartheta_1$, $\vartheta_2$ and $\vartheta_1$, respectively.

\subsection{Rounding}\label{app:int-rounding}

All other quantities of Section~\ref{sec:intermediate} are rational, and they are evaluated in the order in which they were defined. Each quantity $z$ is represented by an integer $\hat z$ such that $z\le10^{-9}\hat z$ if $z$ serves as an upper bound, and $z\ge10^{-9}\hat z$ if it serves as a lower bound; for the moment bounds $\xi_k$ the unit is $10^{-12}$. The numbers $\omega$, $\varepsilon(A,D)$, $r$ and $t$ are multiples of $10^{-9}$ and are represented exactly.
\begin{itemize}[leftmargin=2em]
\item \emph{Upper bounds:} $\chi$, $\chi_U$, $\rho$, $\rho_U$, $\varphi$, $\eta$, $\lambda$, $\psi_X$, $\psi_Y$, $\psi_{Y,i}$, $\xi_k$, $\xi_{k,i}$, the costs $\delta(t)$, and the left-hand side of~\eqref{eq:t3-budget}. They are computed from upper bounds, and every division is rounded up; for example $\hat\rho(M)=\tcl{10^{18}/(10^9-\hat\chi(M))}$.
\item \emph{Lower bounds:} $\kappa$, the numbers $a'$ and $\zeta=(a'-\psi_X)/\rho(A)$ in the bound~(X), the values $H_j(a_{j-1})$ and the levels $a_j$. They are computed from lower bounds of the terms that are added and upper bounds of the terms that are subtracted or divided by, and every division is rounded down; for example $\hat\zeta=\tfl{10^9(\hat a'-\hat\psi_X)/\hat\rho(A)}$. A lower bound that would be negative is replaced by $0$.
\item \emph{Hypotheses.} The hypotheses of the bounds (X), (Y) and (C) are tested with the represented numbers: $\hat a'>\hat\psi_X$; $\hat\xi_k\cdot10^{9k}\le1000\,\hat a'\,s^k$, where $r=10^{-9}s$; and $\tcl{\hat\rho(A)\hat\delta(t)/10^9}<\hat a'$. Each test implies the corresponding hypothesis for the true values. If a test fails, the value of the step is taken to be $0$.
\end{itemize}
With these conventions the numbers $10^{-9}\hat a_j$ satisfy the hypotheses of Proposition~\ref{prop:t3-chain}, and the certificate is accepted if $\hat a_J=10^9$ for all nine pairs and if the represented left-hand side of~\eqref{eq:t3-budget} is at most $10^9\omega$. The script \file{checkers/check_intermediate.py}, fewer than $300$ lines of Python without dependencies, is the precise specification of this evaluation. It rejects a file that does not have the format described in Section~\ref{app:int-data}, and it also recomputes Table~\ref{tab:moments}.

\subsection{Cover thresholds}\label{app:int-cover}

Table~\ref{tab:cover} lists the thresholds $t$ of the bound~(C) and the costs $\delta(t)$ of the sets $\cD_t$ of Section~\ref{sec:t3-cover}.

\begin{table}[H]
\centering
\caption{Cover thresholds $t$ and upper bounds for the costs $\delta(t)$, in the form $t$:\,$\delta(t)$, for the first five intervals.}
\label{tab:cover}
\footnotesize
\begin{tabular}{@{}r>{\raggedright\arraybackslash}p{0.9\textwidth}@{}}
\toprule
$1$ & $0.130$:\,$0.07717$, $0.132$:\,$0.07383$, $0.134$:\,$0.07017$, $0.140$:\,$0.05761$, $0.154$:\,$0.04081$, $0.156$:\,$0.03816$, $0.158$:\,$0.03565$, $0.162$:\,$0.03183$, $0.168$:\,$0.02845$, $0.170$:\,$0.02577$, $0.172$:\,$0.02308$, $0.176$:\,$0.02035$, $0.188$:\,$0.01255$, $0.190$:\,$0.01111$ \\
$2$ & $0.130$:\,$0.07437$, $0.132$:\,$0.07098$, $0.138$:\,$0.05938$, $0.140$:\,$0.05540$, $0.148$:\,$0.04481$, $0.150$:\,$0.04291$, $0.154$:\,$0.03915$, $0.160$:\,$0.03300$, $0.162$:\,$0.03066$, $0.170$:\,$0.02430$, $0.172$:\,$0.02190$, $0.188$:\,$0.01196$, $0.190$:\,$0.01067$ \\
$3$ & $0.130$:\,$0.07219$, $0.132$:\,$0.06868$, $0.134$:\,$0.06551$, $0.138$:\,$0.05754$, $0.144$:\,$0.04949$, $0.148$:\,$0.04354$, $0.150$:\,$0.04153$, $0.152$:\,$0.04051$, $0.160$:\,$0.03185$, $0.162$:\,$0.02973$, $0.164$:\,$0.02876$, $0.166$:\,$0.02768$, $0.172$:\,$0.02098$, $0.174$:\,$0.01987$, $0.188$:\,$0.01150$, $0.190$:\,$0.01032$ \\
$4$ & $0.130$:\,$0.06647$, $0.134$:\,$0.05968$, $0.138$:\,$0.05226$, $0.154$:\,$0.03429$, $0.160$:\,$0.02870$, $0.162$:\,$0.02639$, $0.164$:\,$0.02562$, $0.174$:\,$0.01693$, $0.176$:\,$0.01534$, $0.188$:\,$0.01036$, $0.190$:\,$0.00947$ \\
$5$ & $0.130$:\,$0.05991$, $0.152$:\,$0.03247$, $0.154$:\,$0.03000$, $0.162$:\,$0.02543$, $0.170$:\,$0.02376$, $0.178$:\,$0.02179$, $0.180$:\,$0.02130$, $0.182$:\,$0.02081$, $0.184$:\,$0.01964$, $0.202$:\,$0.01289$, $0.204$:\,$0.01235$ \\
 
\bottomrule
\end{tabular}
\end{table}

\subsection{An example}\label{app:int-example}

Table~\ref{tab:example} shows the chain for the twelfth interval, $[2^{32},2^{44}]$, and the pair $A=(0,1)$, $D=(1,0)$. Here $\omega=0.0232$, $\slo=2^{16}$, $b_{\cQ}=9$, $b_\infty=4$, and we write $\varepsilon$ for $\varepsilon(A,D)=0.009383632$. The constants of Section~\ref{sec:t3-hits} are, in the represented form,
\begin{gather*}
\rho(A)\le1.000000008,\qquad \rho_U(D)\le1.000057237,\qquad \varphi(\rho(A))\le0.142857151,\\
\psi_X\le0.015857652,\qquad \psi_{Y,1}\le0.015858560,\qquad \psi_{Y,2}\le0.015915788,\\
\kappa_1\ge0.857077443,\qquad \kappa_2=1 .
\end{gather*}

\begin{table}[H]
\centering
\caption{The chain of levels for the interval $[2^{32},2^{44}]$ and the pair $A=(0,1)$, $D=(1,0)$.}
\label{tab:example}
\footnotesize
\begin{tabular}{@{}rclcc@{}}
\toprule
$j$ & kind & bound & $a_{j-1}$ & $a_j$ \\
\midrule
$1$ & 1 & $\mathrm Y$, $k=8$, $r=0.210255130$ & $0.009383632$ & $0.009533857$ \\
$2$ & 1 & $\mathrm Y$, $k=8$, $r=0.209838123$ & $0.009533857$ & $0.011201980$ \\
$3$ & 1 & $\mathrm Y$, $k=8$, $r=0.205651141$ & $0.011201980$ & $0.027950867$ \\
$4$ & 1 & $\mathrm Y$, $k=6$, $r=0.179377099$ & $0.027950867$ & $0.133053050$ \\
$5$ & 1 & $\mathrm Y$, $k=3$, $r=0.129374005$ & $0.133053050$ & $0.333076875$ \\
$6$ & 2 & $\mathrm Y$, $k=3$, $r=0.114842715$ & $0.333076875$ & $0.534070690$ \\
$7$ & 1 & $\mathrm X$, $k=4$ & $0.534070690$ & $0.734012251$ \\
$8$ & 2 & $\mathrm X$, $k=4$ & $0.734012251$ & $0.922178467$ \\
$9$ & 2 & $\mathrm X$, $k=6$ & $0.922178467$ & $0.990122489$ \\
$10$ & 2 & $\mathrm X$, $k=8$ & $0.990122489$ & $0.999575765$ \\
$11$ & 2 & $\mathrm X$, $k=8$ & $0.999575765$ & $1.000000000$ \\
 
\bottomrule
\end{tabular}
\end{table}

We comment on three of the steps.

\smallskip\noindent\emph{Step $1$} is of the first kind and uses $\mathrm Y_{8,r}$ with $r=0.210255130$ at the level $a_0=\varepsilon$. Its hypothesis holds because $\xi_8(\cO_N(A);\rho(A))\le35{,}838\cdot10^{-12}$ and $a_0r^8>35{,}838\cdot10^{-12}$. Since $4\rho_U(D)\,r\le0.841068658$, the value of the step is at least $0.857077443-0.015858560-0.841068658=0.000150225$, and $a_1=0.000150225+\varepsilon=0.009533857$. Thus the inequality~\eqref{eq:t3-goal} is now known for all $T$ with $|T|\le a_1|\cO'(A)|$. The parameter $r$ has been chosen as small as the hypothesis permits.

\smallskip\noindent\emph{Step $6$} is of the second kind and uses $\mathrm Y_{3,r}$ with $r=0.114842715$ at the level $a_5=0.333076875$. Here $a'=a_5-\varphi(\rho(A))\ge0.190219724$, and the hypothesis holds because $\xi_3(\cO_N(A);\rho(A))\le288{,}115{,}017\cdot10^{-12}<a'r^3$. Since $4\rho_U(D)\,r\le0.459397154$, the value is at least $1-0.015915788-0.459397154=0.524687058$, and $a_6=0.534070690$.

\smallskip\noindent\emph{Step $7$} is of the first kind and uses $\mathrm X_4$ at the level $a_6$. Here $\zeta=(a_6-\psi_X)/\rho(A)\ge0.518213033$ and $\xi_{4,1}\le37{,}311{,}393\cdot10^{-12}$, so that $4^4\xi_{4,1}\zeta^{-4}\le0.132448824$. The value is at least $0.857077443-0.132448824=0.724628619$, and $a_7=0.734012251$.

\smallskip
In the last step the value is at least $0.991040303$, so that $H_{11}(a_{10})+\varepsilon>1$ and $a_{11}=1$. The pattern of this example is typical for the intervals $6$ to $15$: while the level is small, steps of the first and then of the second kind with the bound~(Y) and decreasing exponents $k$; then steps of the first and finally of the second kind with the bound~(X) and increasing exponents. In the first five intervals the chains begin with steps that use the bound~(C) in place of~(Y).

\bibliographystyle{amsplain}
\bibliography{references}

\end{document}